\documentclass[10pt,reqno]{amsart}
\usepackage{times}  
\usepackage{graphicx}

\usepackage{amsmath,amsfonts,bm, bbm, amsthm}

\def\eqref#1{equation~\ref{#1}}

\def\1{\bm{1}}

\DeclareMathAlphabet{\mathsfit}{\encodingdefault}{\sfdefault}{m}{sl}
\SetMathAlphabet{\mathsfit}{bold}{\encodingdefault}{\sfdefault}{bx}{n}

\newcommand{\R}{\mathbb{R}}

\usepackage{hyperref}
\usepackage{url}
\usepackage{booktabs}
\usepackage[margin=3cm]{geometry}

\newcommand{\F}{\mathcal{F}}
\newcommand{\Prob}{\mathcal{P}}
\newcommand{\N}{\mathcal{N}}

\newcommand{\dd}{\mathrm{d}}
\newcommand{\sech}{\operatorname{sech}}

\newtheorem{theorem}{Theorem}
\newtheorem{lemma}{Lemma}

\title[Soliton Energy-Guided FFM]{Energy-Guided Functional Flow Matching for Soliton Generation}

\author[Padilla-Loyola]{Alfredo Padilla-Loyola}
\address{Departamento de Ingenier\'ia Matem\'atica DIM-CMM UMI 2807-CNRS \\ Universidad de Chile, Santiago, Chile}
\email{alfredo.padilla@ug.uchile.cl,apadilla@dim.uchile.cl}

\author[Valenzuela]{Nicol\'as Valenzuela}
\address{Departamento de Ingenier\'ia Matem\'atica DIM-CMM UMI 2807-CNRS \\ Universidad de Chile, Santiago, Chile}
\email{nvalenzuela@dim.uchile.cl}

\author[M\'arquez]{\'Alvaro M\'arquez}
\address{Departamento de Ingenier\'ia Matem\'atica DIM-CMM UMI 2807-CNRS \\ Universidad de Chile, Santiago, Chile}
\email{amarquez@dim.uchile.cl}

\author[Mu\~noz]{Claudio Mu\~noz}
\address{CNRS and Departamento de Ingenier\'ia Matem\'atica DIM-CMM UMI 2807-CNRS \\ Universidad de Chile, Santiago, Chile}
\email{cmunoz@dim.uchile.cl}

\thanks{The authors were partially funded by Chilean research grants FONDECYT 1231250 and by Centro de Modelamiento Matem\'atico (CMM) BASAL fund FB210005 for center of excellence from ANID-Chile. N.V. and A. M. were supported by Beca Doctorado Nacional ANID 2023-21190604 and 2026-21260258 respectively.}

\begin{document}

\begin{abstract}
    We study energy-guided Functional Flow Matching for generating solutions of the Korteweg--de Vries equation. A Fourier Neural Operator parameterizes a velocity field that transports a Gaussian reference measure toward a distribution of soliton solutions. We consider both complete space--time trajectories and joint initial--final state representations. Under explicit measure-theoretic assumptions, we derive an exact guidance identity in function space and a tractable covariance-based approximation for sampling. On the reported two- and three-soliton forecasting benchmarks, FFM with initial-condition guidance achieves lower median trajectory errors and PDE residuals than our DiffusionPDE and FunDPS implementations. Additional invariant guidance reduces momentum and energy drift, while its effect on prediction error depends on the soliton regime. These results distinguish conservation from dynamical accuracy and support guided functional generation as a promising approach to dispersive PDEs.
\end{abstract}

\maketitle

\section{Introduction}

\noindent Generative models have emerged as powerful tools across multiple disciplines due to their ability to learn from complex and high-dimensional data distributions. Diffusion models \cite{ho2020denoising,song2021score,karras2022elucidating} have demonstrated remarkable success through an iterative denoising approach, with applications ranging from image and video synthesis to molecular design. Generative Adversarial Networks (GANs) \cite{goodfellow2014generative} and Variational Autoencoders (VAEs) \cite{kingma2013auto} provide complementary schemes based on adversarial learning and latent-variable modeling, respectively. GANs have been widely used for data augmentation and image super-resolution, while VAEs have proven effective for representation learning and anomaly detection. More recently, Flow Matching \cite{lipman2023flow,albergo2025stochastic} has emerged as an alternative formulation that learns a deterministic vector field transporting a simple reference distribution towards the target data distribution, offering a direct and efficient approach to generative modeling.

Despite the recent advances in generative models, most existing frameworks are formulated for fixed-grid data representations. Although this assumption is natural from a computational standpoint, many scientific settings involve objects that are inherently infinite-dimensional. In such settings, treating discretized observations as finite-dimensional vectors ties the formulation to the resolution at which the data is sampled, leaving the resulting models ill-posed under grid refinements. Recent developments have addressed this limitation by formulating generative models directly in infinite-dimensional settings. In this context, SDE-based diffusion models have been extended into infinite-dimensional function spaces \cite{pidstrigach2024infinite}. Forward and reverse diffusion processes were formulated in terms of Gaussian measures in Hilbert spaces \cite{pmlr-v206-kerrigan23a}, generalizing classical denoising diffusion probabilistic models (DDPMs). More recently, the Flow Matching framework was extended to real separable Hilbert spaces by formulating it in terms of paths of measures, giving rise to the Functional Flow Matching (FFM) method \cite{kerrigan2024functional}. For this framework, the associated vector field is parametrized by using Fourier Neural Operators (FNO) \cite{li2021fourier}, which allows the model to be evaluated across different discretizations of the same underlying function and hence makes the formulation mesh-independent, a natural fit for scientific problems with infinite-dimensional data.

Generative models have given rise to novel numerical schemes in the study of PDEs. Recent works have employed diffusion models for PDE solving under partial observations, for stabilizing neural solvers \cite{lippe2023pderefiner} and for discovering governing equations from observational data \cite{xu2025generative}. In particular,  DiffusionPDE \cite{huang2024diffusionpde} proposes a diffusion-based scheme to solve forward and inverse problems by learning the joint distribution of coefficients and solutions, guiding the denoising process with a modified version of the score function that incorporates observation consistency and PDE-residual terms. The method is evaluated on a variety of PDEs, including Darcy Flow, Poisson, Helmholtz, Burgers, and Navier-Stokes equations. However, DiffusionPDE is formulated for a fixed grid resolution rather than in function spaces where the PDE coefficients and solutions belong, tying both the model and its guidance mechanism to a single predefined discretization. FunDPS \cite{yao2026guided} addresses this gap with a diffusion framework that formulates the guidance mechanism directly in function spaces. FunDPS employs a U-shaped neural operator architecture trained under Gaussian Random Fields and provides a rigorous extension of Tweedie's formula to infinite-dimensions, achieving state-of-the-art results over fixed-resolution diffusion baselines. Nevertheless, Flow Matching has been reported to train more stably an to require fewer function evaluations at sampling time than diffusion models \cite{lipman2023flow}. This motivates the development of a functional and discretization-invariant Flow Matching framework, with guidance formulated directly in function, could provide an accurate and efficient approach for the approximation and generation of PDE solutions.

\subsection{Contributions}
Our contributions are threefold. First, from a theoretical perspective, we formulate energy-guidance within the FFM framework in a Hilbert-space setting and derive Wasserstein-2 distance bounds for the general unguided FFM scheme. We further develop a covariance-based approximation of the resulting guidance vector field. Second, we study trajectory and joint initial–final representations for KdV soliton generation. Third, we evaluate two guidance strategies within FFM: observation-guidance, which incorporates general observational data, and invariance-guidance, which penalizes drift of the conserved quantities of the KdV equation. We compare both approaches with a DiffusionPDE and FunDPS baselines, assessing prediction accuracy, PDE residuals, and conservation drift.

\section{Method}

\subsection{Korteweg--de Vries equation}
\label{sec:kdv}

We consider the Korteweg--de Vries equation (KdV) on the real line,
\begin{equation}
    \label{eq:kdv}
    \partial_{\tau} u + \partial_x \left(\partial_{xx} u - \mu u^2\right) = 0, \qquad (\tau,x)\in \R \times \R,
\end{equation}
which describes long-wavelength waves in dispersive media. For $\mu=-1$, \eqref{eq:kdv} admits the 1-soliton solutions with scaling/speed parameter $c>0$
\begin{equation}
    \label{eq:onesoliton}
    u_{c,x_0}(\tau,x) = \frac{3}{2} \, c \,  \sech^2 \left(\frac{1}{2} \sqrt{c} \, (x - c \tau - x_0) \right), \quad c>0,
\end{equation}
representing a localized wave with amplitude proportional to $c$ and propagation speed $c$. \\

\noindent \textbf{Integrability and $N$-soliton.} The KdV equation is completely integrable~\cite{ggkm1967}. With the Hirota substitution $u=6\,\partial_x^2\log f$, the KdV equation becomes a bilinear equation solved exactly by 
$$
f=1+\sum_{n=1}^N\sum_{{}_NC_n}\big(\prod_{k<l}^{(n)}A_{i_k i_l}\big) \exp(s_{i_1}+\dots+s_{i_n}),
$$
with $s_j=\sqrt{c_j}(x-c_j\tau - x_{0,j})$ and interaction coefficients $A_{ij}=\big(\tfrac{\sqrt{c_i}-\sqrt{c_j}}{\sqrt{c_i} + \sqrt{c_j}}\big)^2$~\cite{hirota1971exact}. These closed form expressions provide exact multi-soliton references for the evaluation of nonlinear interaction dynamics. For further details, see Appendix \ref{app:KdV}. \\

\noindent \textbf{Invariants.} The KdV dynamics conserves an infinite hierarchy of quantities. In particular, the first three invariants are
\begin{equation}
    \label{eq:invariants}
    M = \int u\,\dd x,\quad
    P= \int u^2\,\dd x,\quad
    H= \int \Big(\tfrac{1}{3}u^3-\tfrac{1}{2}(\partial_x u)^2\Big) \, \dd x,
\end{equation}
which correspond to mass, momentum, and energy, respectively. Unlike standard image or video domains, these conservation laws offer a quantitative measure of physical fidelity.

\subsection{Functional Flow Matching}
The FFM framework~\cite{kerrigan2024functional} constructs a path of probability measures $(\mu_t)_{t \in [0,1]}$ that interpolates between a reference Gaussian measure $\mu_0$ and the data distribution $\nu$, so that $\mu_1 \approx \nu$. This path of measures is generated by a time-dependent vector field $v: [0,1] \times \mathcal{F} \to \mathcal{F}$, in the sense that the pair $(v_t, \mu_t)$ satisfies the continuity equation in the weak form,
\begin{equation}
    \int_0^1 \int_{\mathcal{F}} \left(\partial_t \varphi(g,t) + \langle v_t(g), \nabla_g \varphi(g,t) \rangle\right) \, \dd\mu_t(g) \, \dd t = 0,
\end{equation}
for all smooth cylindrical test functions $\varphi$ with compact support. The vector field induces a flow $\phi$ via the abstract ODE
\begin{equation}
    \label{eq:ode}
    \partial_t \phi_t(g) = v_t(\phi_t(g)), \quad \phi_0(g) = g,
\end{equation}
and for all $t \in [0,1]$, the path of measures is defined by $\mu_t := [\phi_t]_{\#}\mu_0$. \\

\noindent\textbf{Conditional construction.}
Each data sample $f\sim\nu$ has an associated conditional path $(\mu_t^f)_{t\in[0,1]}$, with $\mu_0^f=\mu_0$ and $\mu_1^f$ a measure concentrated around $f$. These conditional paths defines the marginal measure $\mu_t(A)=\int_\F \mu_t^f(A)\,\dd\nu(f)$. If each $\mu_t^f$ is generated by a conditional vector field $v_t^f$ and $\mu_t^f\ll\mu_t$, then the marginal field

\begin{equation}
\label{eq:marginalvf}
    v_t(g)=\int_{\mathcal{F}} v_t^f(g)\,\frac{\dd\mu_t^f}{\dd\mu_t}(g)\,\dd\nu(f)
\end{equation}
generates $(\mu_t)_{t\in[0,1]}$. \\

\noindent\textbf{Gaussian paths and OT parameterization.}
The absolute continuity condition $\mu^f_t \ll \mu_t$ is a fundamental requirement of the FFM framework. In the Gaussian setting, the Feldman--Hájek theorem provides conditions for this property. We therefore consider the parameterization $\mu^f_t = \mathcal{N}(m^f_t, (\sigma_t)^2 C_0)$, where $C_0$ is a fixed symmetric, non-negative, and trace-class covariance operator, and adopt the optimal transport (OT) parameterization
\begin{equation}
    \label{eq:ot}
    m_t^f = t\,f,\qquad \sigma_t = 1-(1-\sigma_{\min})\,t .
\end{equation}
To construct the desired path of measures, we first define a conditional flow $\phi_t^f(g)=\sigma_t g + m_t^f$, designed to push a base distribution $\N(0,C_0)$ onto $\mu_t^f$. Differentiating the conditional flow and applying the flow ODE gives the conditional vector field
\begin{equation}
\label{eq:condvf}
v_t^f(g)=\frac{(\sigma_t)'}{\sigma_t^f}\,(g-m_t^f)+\frac{\dd}{\dd t}m_t^f.
\end{equation}
Under \eqref{eq:ot}, and the assumption that $\nu$ is supported on the Cameron--Martin space of $C_0$, the conditional measures are mutually absolutely continuous, so \eqref{eq:marginalvf} is well posed. \\

\noindent\textbf{Training.}
Directly regressing onto the marginal vector field $v_t$ is computationally infeasible. Instead, we minimize the Conditional Flow Matching (CFM) functional loss, which differs from the marginal one only by a constant independent of the parameters $\theta$.
\begin{equation}
    \label{eq:loss}
    \mathcal{J}(\theta)=\mathbb{E}_{t\sim\mathcal{U}[0,1],\,f\sim\nu,\,g\sim\mu_t^f}
    \big[\|v_t^f(g)-u_t(g\mid\theta)\|_\F^2\big].
\end{equation}
We parameterize $u_t(\cdot\mid\theta)$ by a Fourier Neural Operator~\cite{li2021fourier}, which acts directly in the functional space, and allows the learned vector field to be evaluated across different discretizations. \\

\noindent\textbf{Sampling.}
At inference time, given an initial sample $g\sim\mu_0$, we solve the ODE $\partial_t\phi_t^{\theta}(g) = u_t(\phi^{\theta}_t(g)\mid\theta)$, $\phi_0^{\theta}(g) = g$, over the time interval $[0,1]$ using a numerical integrator, where $\phi_t^{\theta}$ is the flow generated by the learned vector field $u_t(\cdot\mid\theta)$. The resulting terminal state, $\phi^{\theta}_1(g)$, yields the final generated output.

\subsection{Schemes of use}
\label{sec:formulations}

\begin{figure}[ht]
\centering
\includegraphics[width=\linewidth]{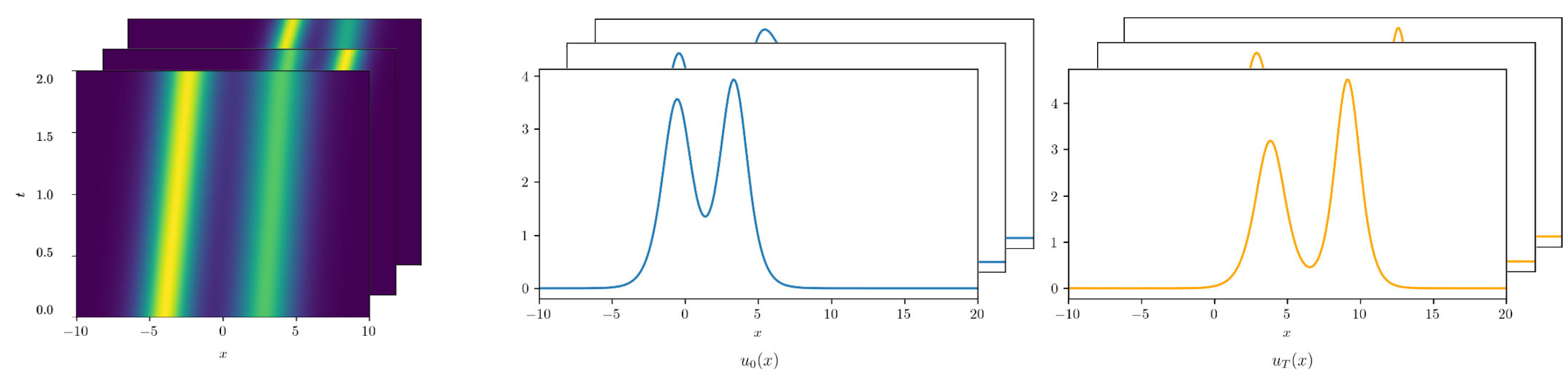}
\caption{Data representations for KdV. \emph{Left}: space--time trajectories $u(\tau,x)$. \emph{Right}: initial-condition and final-time solution pairs $(u_0,u_T)$ defining a joint distribution.}
\label{fig:setup}
\end{figure}

We consider two different schemes for the PDE generative problem (Figure \ref{fig:setup}). Each scheme leads to a different formulation based on the chosen data representation. \\

\noindent\textbf{Full trajectory generation.} Samples are full space--time fields
$u(\tau,x)\in\F$, where each trajectory represents an entire solution evolution over the time interval $[0,T]$. \\

\noindent\textbf{Joint distribution generation.}  Samples represent the joint distribution of the initial condition and its terminal state, namely $(u_0,u_T)$. The generative model learns the relationship between initial and final states, so that a sampled $u_0$ is accompanied by its predicted evolution $u_T$. Conditioning on either endpoint allows the model to address forward or inverse problems.

\subsection{Energy-Guided Generation}

\label{sec:energy-guidance}
Following \cite{feng2025guidance}, we consider a measurable energy functional $J:\mathcal{F}\to\mathbb{R}$ and define the modified target measure
\begin{equation}
    \dd \nu'(f)=\frac{1}{Z}e^{-J(f)} \, \dd \nu(f), \qquad Z=\int_{\mathcal{F}} e^{-J(f)}\, \dd \nu(f) \in (0,\infty).
\end{equation}
The following result provides an exact guidance field for the FFM framework.

\begin{theorem}[General Guidance for FFM]\label{thm:guidance-FFM}
Assume that the hypotheses from Theorem~\ref{thm:vector_field_marginal} hold and that $$\int_0^1 \int_{\mathcal{F}\times\mathcal{F}} e^{-J(f)} \|v^f_t(g)\| \, \dd \mu^f_t (g) \, \dd \nu(f) \, \dd t < \infty.$$ Define
\begin{equation}
    \gamma_t(g):= \int_{\mathcal{F}} \left(\frac{e^{-J(f)}}{Z_t(g)} - 1\right) v^f_t(g) \frac{\dd \mu^f_t}{\dd \mu_t}(g) \, \dd \nu(f), \qquad Z_t(g):= \int_{\mathcal{F}} e^{-J(f)} \frac{\dd \mu^f_t}{\dd \mu_t}(g) \, \dd \nu(f).
\end{equation}

\noindent Then, $v'_t:=v_t + \gamma_t$ generates the path of measures $\mu'_t(A) := \int_{\mathcal{F}} \mu^f_t(A) \, \dd \nu'(f), \quad A \in \mathcal{B}(\mathcal{F})$.
\end{theorem}

Although this expression is exact, its evaluation requires integration with respect to the posterior measure $\nu_t(\dd f \mid g) := \frac{\dd \mu^f_t}{\dd \mu_t}(g) \, \dd \nu(f)$, which is generally intractable. To obtain a computationally tractable approximation, define the posterior mean
\begin{equation}
    \hat{g}_{1|t}(g) := \mathbb{E}_{f\sim\nu_t(\cdot\mid g)}[f].
\end{equation}
Under the OT parameterization and by \eqref{eq:condvf} it can be shown that
\begin{equation}
    \label{eq:posterior-mean}
    \hat{g}_{1|t}(g) = \sigma_t v_t(g) + (1 -  \sigma_{\min})g.
\end{equation}
Assume that $J$ is Fr\'echet differentiable at $\hat g_{1|t}(g)$. We use local first-order expansion of $J$ around the posterior mean,
\begin{equation}
    J(f) \approx J(\hat g_{1|t}(g)) + \left\langle\nabla J(\hat g_{1|t}(g)), f-\hat g_{1|t}(g)\right\rangle,
\end{equation}
which gives $e^{-J(f)}\approx e^{-J(\hat g_{1|t}(g))}(1 - \langle \nabla J(\hat g_{1|t}(g)), f - \hat g_{1|t}(g) \rangle)$ and, since $\mathbb{E}_{f\sim\nu_t(\cdot\mid g)}[f - \hat g_{1|t}(g)] = 0$, also $Z_t(g) \approx e^{-J(\hat g_{1|t}(g))}$. Replacing these approximations in $\gamma_t$ and using that $v_t^f$ is affine in $f$, the exact guidance field can be approximated by
\begin{equation}
    \gamma^{\mathrm{cov}}_t (g) = -\frac{1}{\sigma_t}  \Sigma_{1|t}(g)[\nabla J (\hat g_{1|t}(g))],
\end{equation}
where $\Sigma_{1|t}(g)[h] := \mathbb{E}_{f \sim \nu_t(\cdot \mid g)} \Big[\langle h, f - \hat g_{1|t}(g)\rangle(f - \hat g_{1|t}(g)) \Big]$ denotes the posterior covariance operator.
The infinite-dimensional analogue of the Jacobian trick relates this covariance operator to the derivative of $\hat{g}_{1|t}$. For $t \in (0,1]$, assume that $v_t$ is Fr\'echet differentiable at $g$. Then, under the hypotheses of Lemma~\ref{lemma_9},
\begin{equation}
    \Sigma_{1|t}(g) = \frac{(\sigma_t)^2}{t} D\hat g_{1|t}(g)C_0.
\end{equation}
Substituting this identity into $\gamma^{\mathrm{cov}}_t$, and using \eqref{eq:posterior-mean} to express $D\hat g_{1|t}$ in terms of $v_t$, yields the infinite-dimensional analogue of the $g^{\mathrm{cov}\text{-}G}$ guidance \cite{feng2025guidance}:
\begin{equation}
   \gamma^{\mathrm{cov}\text{-}G}_t (g) = - \frac{\sigma_t}{t}\Big( \sigma_t D v_t(g) + (1 - \sigma_{\min}) I \Big) C_0 [\nabla J(\hat g_{1|t}(g))].
\end{equation}
For a detailed derivation of these results, see Appendix~\ref{app:egffm}.

\subsection{Guidance strategies} The energy-guidance scheme introduced in the previous section can be implemented in different ways, depending on the objective. Here, we describe two possible strategies based on different formulations of the energy functional. \\
\label{sec:guidance} 

\noindent\textbf{Observation-Guidance.}
Although the FFM model is trained unconditionally, forecasting can be performed by conditioning the sampling dynamics on partial or noisy observations of the target function $f\sim\nu$. Let $\mathcal{O}:\mathcal{F}\to \mathcal{Y}$ be an observation operator into a Hilbert space $\mathcal{Y}$, and let $y \in \mathcal{Y}$ be the observed data, $y\approx\mathcal{O}(f)$. The observation enters through the energy functional
\begin{equation}
    J_{\rm obs}(f) = \lambda_{\rm obs} \|\mathcal{O}(f) - y\|^2_{\mathcal{Y}}.
\end{equation}
 
\noindent\textbf{Invariance-Guidance.}
Furthermore, prior physical knowledge can be enforced by penalizing deviations from conserved quantities of the underlying dynamics. For each $f \in \mathcal{F}$ representing a full trajectory sample over a temporal grid $\{\tau_k\}_{k=1}^K \subset [0,T]$, write $f_{\tau_k}:=f(\tau_k,\cdot)$ for the spatial profile at time $\tau_k$. Considering the first three KdV invariants of \eqref{eq:invariants}, the deviation may be quantified by the variance of each invariant across the whole trajectory,
\begin{equation}
    \operatorname{Var}[I(f)]:= \frac{1}{K} \sum_{k=1}^{K} \left(I(f_{\tau_k}) - \bar{I}(f)\right)^2, \qquad \bar{I}(f):= \frac{1}{K}\sum_{k=1}^K I(f_{\tau_k}),
\end{equation}
for $I \in \{M,P,H\}$, so that $\operatorname{Var}[I(f)] = 0$ when $I$ is conserved along $f$. The associated energy functional is
\begin{equation}
    J_{\rm inv}(f) = \lambda_{M}\operatorname{Var}[M(f)] + \lambda_{P}\operatorname{Var}[P(f)] + \lambda_{H}\operatorname{Var}[H(f)].
\end{equation}

\noindent Let $g\sim\mu_0$ and denote by $g_t^{\theta}:= \phi^{\theta}_t(g)$ the state of the learned flow at time $t\in[0,1]$. Since $v_t$ is not available at sampling time, we substitute the trained parametric model $u_t(\cdot\mid\theta)\approx v_t$, giving the computable approximation
\begin{equation}
    \hat g^{\theta}_{1|t}(g_t^{\theta}) := \sigma_t \, u_t(g_t^{\theta}\mid\theta) + (1-\sigma_{\min})\, g_t^{\theta} \approx \hat g_{1|t}(g_t^{\theta}).
\end{equation}
Following functional guidance, let $h_t^{\theta} := C_0 \nabla J(\hat g^{\theta}_{1|t}(g^{\theta}_t))$, where $C_0$ is the covariance operator of the Gaussian process prior. The guided vector field is numerically computed via
\begin{equation}
    u_t^{\mathrm{guide}}(g_t^{\theta}) = u_t(g_t^{\theta}\mid\theta) - \frac{\sigma_t^2}{\max(t,t_{\min})} \left[D u_t(g_t^{\theta}\mid\theta)[h_t^{\theta}]+\frac{1- \sigma_{\rm min}}{\sigma_t}h_t^{\theta}\right],
\end{equation}
where $D u_t(g_t^{\theta} \mid \theta)[h_t^{\theta}]$ denotes a Jacobian-vector product.

\section{Experiments}

\subsection{Numerical Details}
Ground-truth data are generated using a high-resolution finite-difference (Zabusky--Kruskal \cite{zabusky1965interaction}) integrator of \eqref{eq:kdv} with $\mu=-1$, seeded by exact single- and multi-soliton initial data defined by the parameters shown in Appendix \ref{app:data}, Table \ref{tab:solver}. The reference measure $\mu_0$ is a centered Gaussian with a Mat\'ern-$\tfrac12$ covariance kernel, with length scale $0.01$ and variance $0.1$. The vector field is parameterized by a Fourier Neural Operator (FNO) with $16$ Fourier modes, $4$ layers, and $64$--$256$ hidden channels, depending on the data discretization. We set $\sigma_{\min}=10^{-4}$ and train the models using Adam with a learning rate of $10^{-3}$. At sampling time, we use adaptive Dormand--Prince integration with $\mathrm{rtol} = 10^{-5}$ and $\mathrm{atol} = 10^{-5}$, and the solution is evaluated on a uniform grid of $100$ time points in $[0,1]$. Full trajectory models are trained on $20{,}000$ samples and evaluated on $256$ test samples, whereas joint schemes are trained on $30{,}000$ and evaluated on $1{,}024$.

The original training and testing trajectories contain $129$ temporal and $256$ spatial points. For the full trajectory comparisons, each trajectory is represented on a common $64 \times 64$ grid. The resampling is performed by bilinear interpolation $\R^{129\times256} \longrightarrow \R^{64\times64}$, using aligned endpoints in both space and time. The full trajectory method comparisons use this common representation. The two- and three soliton datasets are treated as separate learning problems.

All FFM, FunDPS and DiffusionPDE models were trained and evaluated on the same device equipped with an AMD Radeon RX 6600 GPU with 8GB of VRAM and Ryzen 7 5800H CPU.
\subsection{Unconditional full Trajectory Generation of 1, 2, 3-Solitons}
\begin{figure}[ht]
\centering
\includegraphics[width=0.7\linewidth]{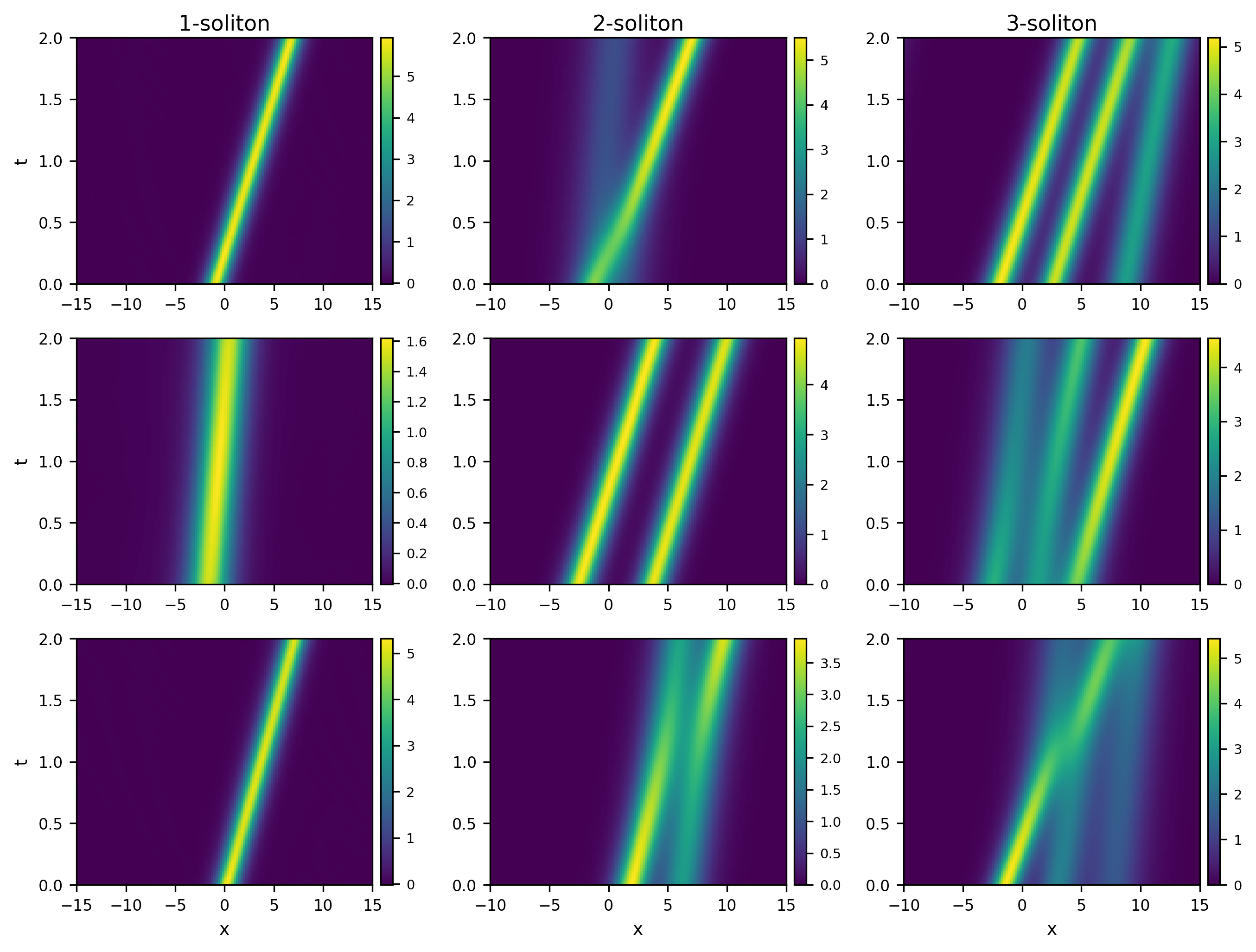}
\caption{Generated KdV trajectories $u( \tau,x)$ for one-, two- and three-soliton configurations using FFM with invariance-guidance.}
\label{fig:traj2d}
\end{figure}

For unconditional generation, samples are drawn by solving \eqref{eq:ode} using the learned vector field $u_t(\cdot\mid\theta)$, without incorporating additional guidance. We train separate models on full KdV trajectories for the one-, two- and three-soliton cases. Figure \ref{fig:traj2d} presents the generated space–time fields, showing that the models recover clean and coherent soliton structures. 

To quantify dynamical consistency, we generate $256$ samples for each model--- DiffusionPDE, FunDPS, FFM, FFM with energy-guidance---for both the two- and three-soliton cases. The evaluation metrics used in this analysis are described in Appendix~\ref{app:metrics}. For each sample, the corresponding initial condition $u_{0,\ell}^{\rm gen}$ is extracted and used as input for the KdV solver, yielding the reference trajectory $\Phi^{\rm KdV}(u_{0,\ell}^{\rm gen})$. Table~\ref{tab:kdv-unconditional-comparison} reports the median value of each metric over the $256$ generated samples. Both FFM variants attain lower median values than DiffusionPDE and FunDPS for trajectory dynamics, final state and residual errors. Regarding invariant deviations, both FFM variants achieves lower values than FunDPS, while their performance relative to DiffusionPDE varies across different invariants. The differences between FFM with and without energy guidance are smaller and depend on the metric and soliton regime.

\begin{table*}[ht]
\centering
\resizebox{\textwidth}{!}{%
\begin{tabular}{llcccccc}
\toprule
Method
& Case
& $E_{\mathrm{dyn}}\downarrow$
& $E_{T}\downarrow$
& $\|\mathcal{R}\|_{\mathrm{RMS}}\downarrow$
& $d^M(T)\downarrow$
& $d^P(T)\downarrow$
& $d^H(T)\downarrow$
\\
\midrule

DiffusionPDE
& 2S
& 
$4.1677 \times 10^{-2}$ %
&   
$6.7129 \times 10^{-2}$ %
& 
$1.7027 \times 10^{-1}$ %
& 
$3.4322 \times 10^{-3}$ %
& 
$6.3905 \times 10^{-3}$ %
& 
$9.3893 \times 10^{-3}$ %
\\

DiffusionPDE
& 3S
& 
$4.6274 \times 10^{-2}$
& 
$7.3887 \times 10^{-2}$
& 
$2.2904 \times 10^{-1}$
& 
$5.1100 \times 10^{-3}$
& 
$7.1876 \times 10^{-3}$
& 
$1.0131 \times 10^{-2}$
\\
\addlinespace

FunDPS
& 2S
& $4.5064 \times 10^{-2}$   %
& $6.7566 \times 10^{-2}$   %
& $1.5689 \times 10^{0}$    %
& $5.4670 \times 10^{-3}$   %
& $1.6053 \times 10^{-2}$   %
& $2.7871 \times 10^{-2}$   %
\\

FunDPS
& 3S
& $5.0068 \times 10^{-2}$   %
& $7.8979 \times 10^{-2}$   %
& $1.9738 \times 10^{0}$    %
& $5.5114 \times 10^{-3}$   %
& $1.4259 \times 10^{-2}$   %
& $2.7038 \times 10^{-2}$   %
\\
\addlinespace

FFM
& 2S
& 
$3.5207\times10^{-2}$   %
& 
$5.2880 \times 10^{-2}$ %
& 
$9.1187 \times 10^{-2}$ %
& 
$2.4800 \times 10^{-3}$ %
& 
$6.4664 \times 10^{-3}$ %
& 
$1.1667 \times 10^{-2}$ %
\\

FFM
& 3S
& 
$4.4409 \times 10^{-2}$ %
& 
$7.0389 \times 10^{-2}$ %
& 
$1.8566 \times 10^{-1}$ %
& 
$3.9682 \times 10^{-3}$ %
& 
$6.3234 \times 10^{-3}$ %
& 
$1.0274 \times 10^{-2}$ %
\\

\addlinespace

FFM + Invariance-Guidance
& 2S
& 
$2.8713 \times 10^{-2}$ %
& 
$4.4768 \times 10^{-2}$ %
& 
$7.1995 \times 10^{-2}$ %
& 
$2.0335 \times 10^{-3}$ %
& 
$5.2744 \times 10^{-3}$ %
& 
$9.4476 \times 10^{-3}$ %
\\

FFM + Invariance-Guidance
& 3S
& 
$3.6959 \times 10^{-2}$ %
& 
$6.0510 \times 10^{-2}$ %
& 
$1.9138 \times 10^{-1}$ %
& 
$4.8762 \times 10^{-3}$ %
& 
$8.8593 \times 10^{-3}$ %
& 
$1.4134 \times 10^{-2}$ %
\\
\bottomrule
\end{tabular}%
}
\caption{
Unconditional full trajectory generation: comparison on $256$ generated KdV trajectories of size $64 \times 64$ per method and soliton regime. Entries are sample medians.}
\label{tab:kdv-unconditional-comparison}
\end{table*}
\subsection{Conditional forecasting from initial data}

For full-trajectory forecasting, we compare FFM with our implementations of DiffusionPDE \cite{huang2024diffusionpde} (Appendix \ref{app:diffusion}), and FunDPS \cite{yao2026guided}, under a common $64\times64$ protocol. Results are provided in Table \ref{tab:kdv-method-comparison}. From the $256$ test trajectories, $8$ are used to calibrate FFM observation guidance, leaving $248$ for evaluation. Initial-condition (IC) guidance is used for FFM forecasting.

FFM with IC guidance has lower median trajectory and final state errors, PDE residuals, and invariant defects than DiffusionPDE and FunDPS in both soliton regimes. 

\begin{table*}[ht]
\centering
\resizebox{\textwidth}{!}{%
\begin{tabular}{llcccccc}
\toprule
Method
& Case
& $E_{\mathrm{traj}}\downarrow$
& $E_{\mathrm{final}}\downarrow$
& $\|\mathcal{R}\|_{\mathrm{RMS}}\downarrow$
& $d^M(T)\downarrow$
& $ d^P(T)\downarrow$
& $d^H(T)\downarrow$
\\
\midrule
Test data
& 2S
& \texttt{---}
& \texttt{---}
& 
$4.3655 \times 10^{-2}$
& 
$8.9757 \times 10^{-5}$
& 
$3.3779 \times 10^{-4}$
& 
$1.3996 \times 10^{-3}$
\\

Test data
& 3S
& \texttt{---}
& \texttt{---}
& 
$1.5599 \times 10^{-1}$
& 
$9.3532 \times 10^{-4}$
& 
$3.7315 \times 10^{-4}$
& 
$2.3335 \times 10^{-3}$
\\
\addlinespace

DiffusionPDE
& 2S
& 
$2.5811 \times 10^{-1}$ %
& 
$4.1198 \times 10^{-1}$ %
& 
$6.4048\times10^{-1}$   %
& $2.4146\times10^{-2}$ %
& $6.6716\times10^{-2}$ %
& $1.1405\times10^{-1}$ %
\\

DiffusionPDE
& 3S
& 
$2.7134 \times 10^{-1}$
& 
$4.3329 \times 10^{-1}$
& 
$1.2665\times 10^{0}$
& $4.0304\times10^{-2}$
& $8.5565\times10^{-2}$
& $1.2604\times10^{-1}$
\\
\addlinespace

FunDPS          
& 2S
& $1.0052 \times 10^{-1}$   %
& $1.7390 \times 10^{-1}$   %
& $1.6439 \times 10^{0}$    %
& $1.3631 \times 10^{-2}$   %
& $5.0408 \times 10^{-2}$   %
& $8.7055 \times 10^{-2}$   %
\\

FunDPS
& 3S
& $1.1726 \times 10^{-1}$   %
& $1.8465 \times 10^{-1}$   %
& $2.0612 \times 10^{0}$    %
& $1.3091 \times 10^{-2}$   %
& $4.2119 \times 10^{-2}$   %
& $7.0168 \times 10^{-2}$   %
\\
\addlinespace

FFM + IC 
& 2S
& 
$7.8433 \times 10^{-2}$ %
& 
$1.2898 \times 10^{-1}$ %
& 
$1.6911 \times 10^{-1}$ %
& 
$8.6231 \times 10^{-3}$ %
& 
$2.9223 \times 10^{-2}$ %
& 
$5.1662 \times 10^{-2}$ %
\\

FFM + IC 
& 3S
& 
$8.0510 \times 10^{-2}$
& 
$1.1700 \times 10^{-1}$
& 
$4.4175 \times 10^{-1}$
& 
$8.2484 \times 10^{-3}$
& 
$2.1166 \times 10^{-2}$
& 
$3.8556 \times 10^{-2}$
\\
\bottomrule
\end{tabular}%
}
\caption{Conditional forecasting on $248$ KdV test trajectories under the common protocol. Entries are sample medians.}
\label{tab:kdv-method-comparison}
\end{table*}

\subsection{Joint Generation and Physical Consistency}

\begin{figure}[ht]
\centering
\includegraphics[width=0.48\linewidth]{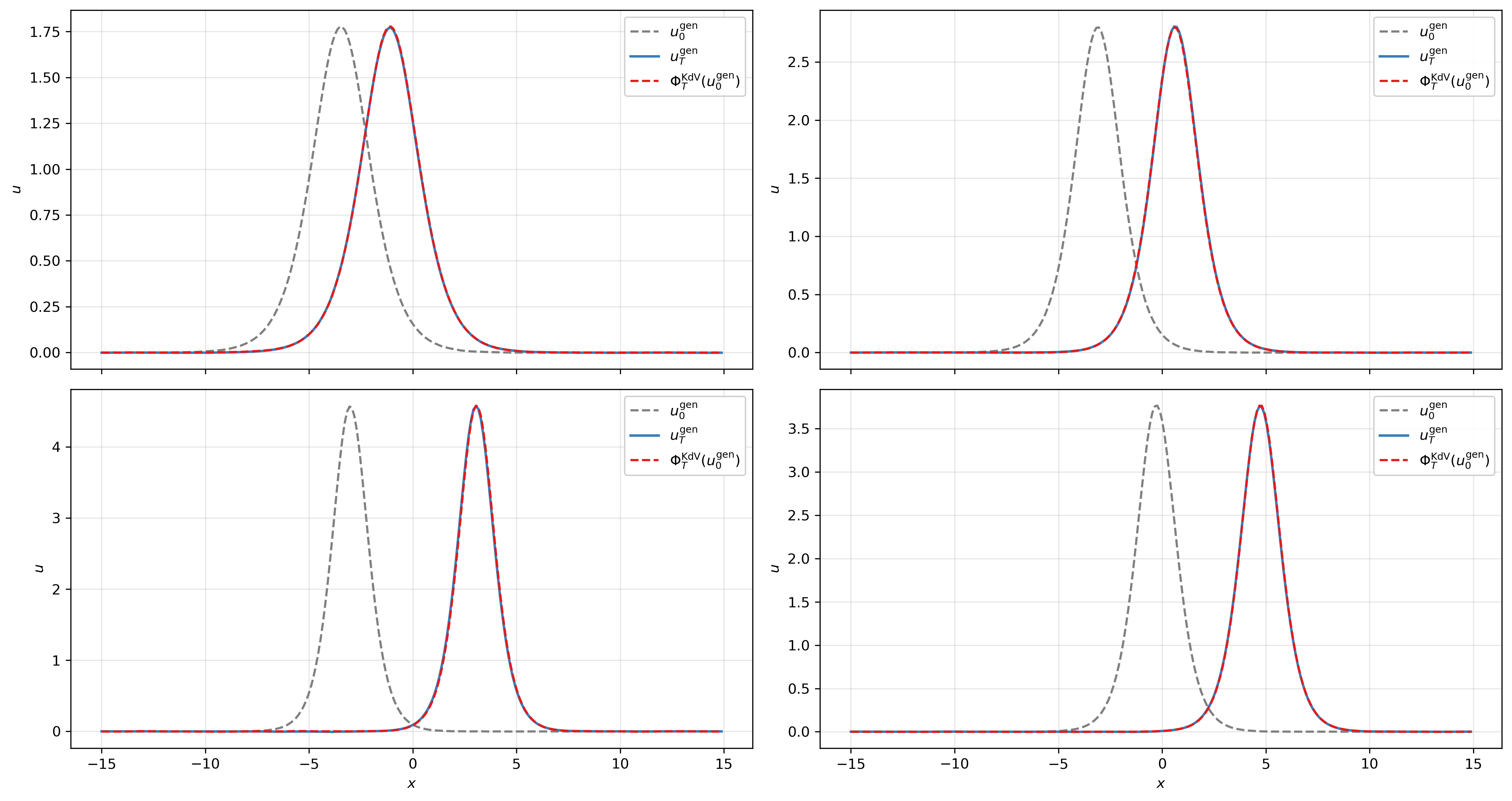}
\includegraphics[width=0.48\linewidth]{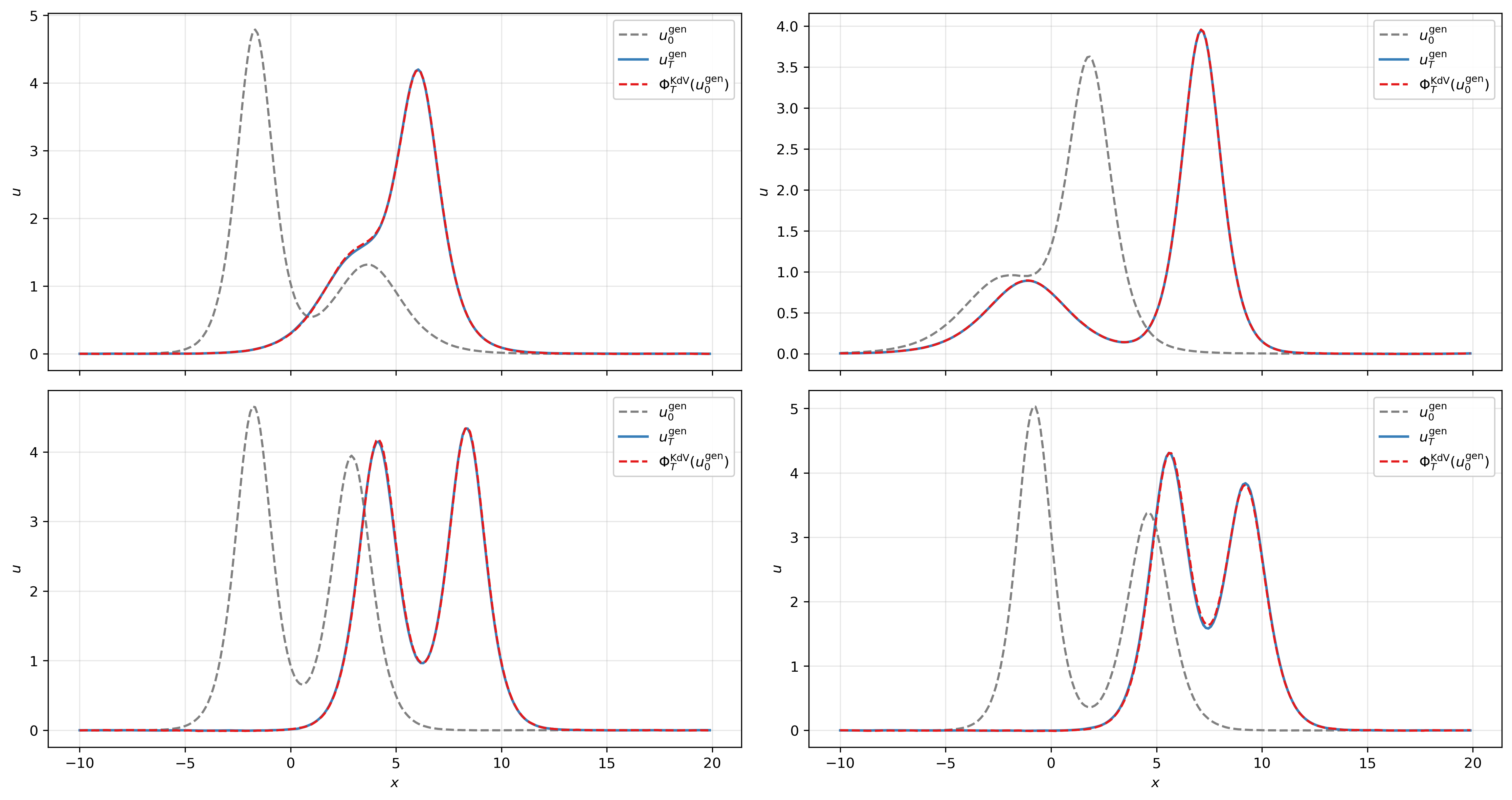}
\includegraphics[width=0.48\linewidth]{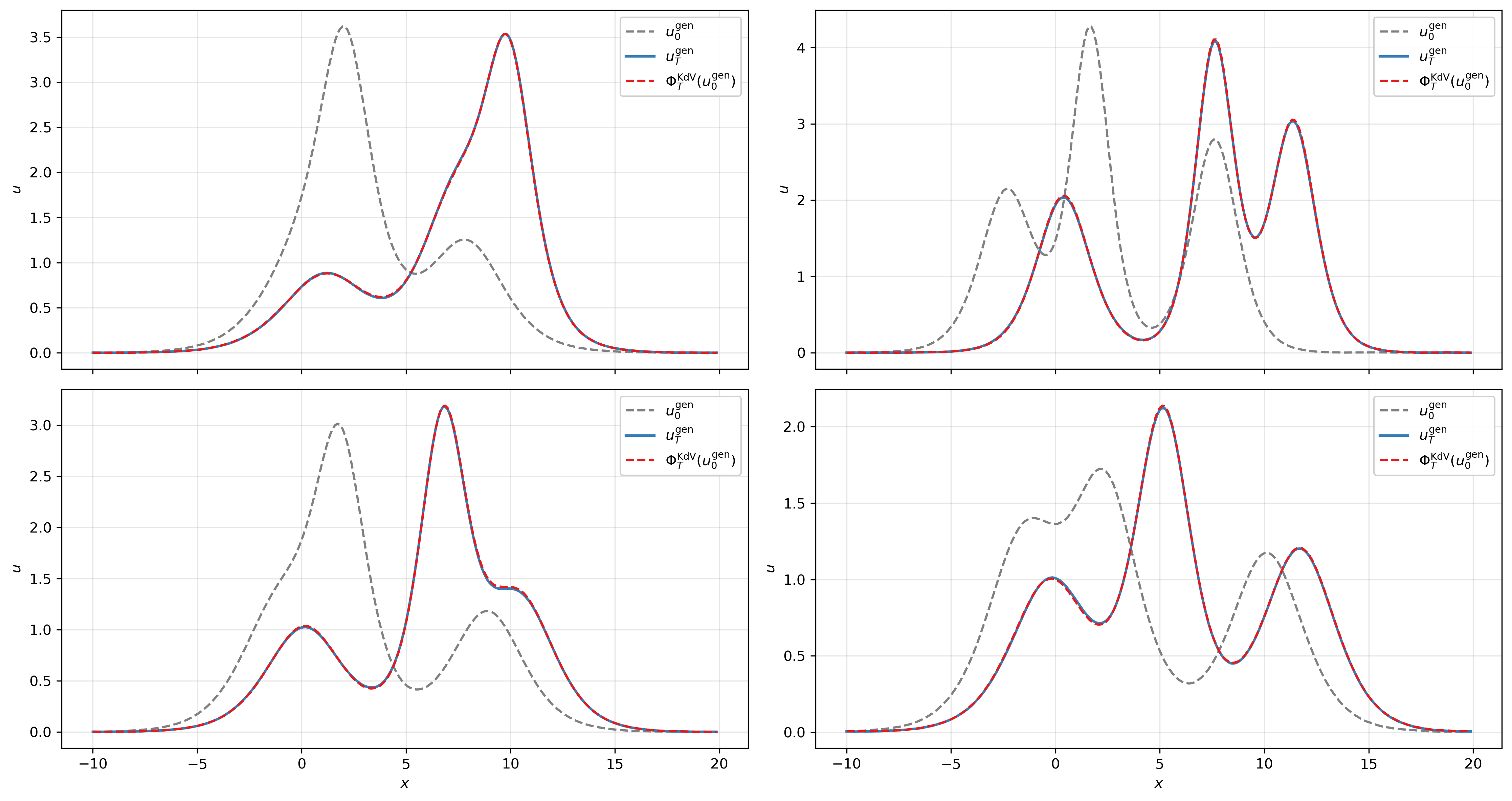}
\caption{Joint generation for one-, two-, and three-solitons. For each sample: generated initial state $u^{\rm gen}_0$ (gray, dashed), generated solution $u^{\rm gen}_T$ (blue), and the reference KdV evolution of $u^{\rm gen}_0$ (red, dashed). $u_T^{\mathrm{gen}}$ matches $\Phi^{\mathrm{KdV}}_T(u_0)$ almost exactly in the displayed samples.}
\label{fig:joint}
\end{figure}

We next train joint models on pairs $(u_0,u_T)$ for one-, two-, and three-soliton data. In the three-soliton setting, we vary the Mat\'ern smoothness parameter $\nu \in \{0.5,1.5,2.5\}$ while keeping the architecture and training parameters fixed. Figure \ref{fig:joint} overlays the generated initial state $u_0^{\mathrm{gen}}$, the generated terminal state $u_T^{\mathrm{gen}}$, and the reference KdV evolution $\Phi^{\mathrm{KdV}}_T(u_0^{\mathrm{gen}})$ for representative samples. The generated terminal states closely match the reference evolution, even in the three-soliton case. This comparison evaluates whether the generated endpoint pairs are consistent with the KdV flow.

We quantify joint-sample consistency using endpoint invariant defects and the relative $L^2$ error defined in Appendix \ref{app:metrics}. Table \ref{tab:joint-physical-consistency} reports medians values computed over $256$ unconditional samples at a spatial spatial resolution of $N_x = 256$. All five experiments produce dynamically consistent pairs: the median $L^2$ error is below $0.9\%$. Across the three-soliton regime, $\nu=0.5$ gives the smallest median $E_T$, mass and energy defects, whereas $\nu = 1.5$ gives the smallest median momentum. We also evaluate spatial discretization consistency for each joint model. For a full table see Appendix \ref{app:joint-discretization}. Figure \ref{fig:joint-discretization} shows the relative $L^2$ discrepancies in the generated initial and terminal channels decrease under spatial refinement. Smoother Mat\'ern priors improve cross-resolution agreement in the three-soliton setting.
\begin{table*}[ht]
\centering
\small
\begin{tabular}{lccccc}
\toprule
Model & $\nu$ & $E_T\downarrow$ & $d^M(T)\downarrow$ & $d^P(T)\downarrow$ & $d^H(T)\downarrow$ \\
\midrule
1--soliton & 0.5 & $7.3528\times10^{-3}$ & $2.5867\times10^{-3}$ & $3.7661\times10^{-3}$ & $6.2755\times10^{-3}$ \\
2--soliton & 0.5 & $8.3141\times10^{-3}$ & $1.8905\times10^{-3}$ & $3.0556\times10^{-3}$ & $5.2185\times10^{-3}$ \\
3--soliton & 0.5 & $7.8746\times10^{-3}$ & $1.3803\times10^{-3}$ & $2.5897\times10^{-3}$ & $3.9143\times10^{-3}$ \\
3--soliton & 1.5 & $7.9472\times10^{-3}$ & $1.4997\times10^{-3}$ & $2.4764\times10^{-3}$ & $4.0281\times10^{-3}$ \\
3--soliton & 2.5 & $8.8164\times10^{-3}$ & $1.4928\times10^{-3}$ & $2.7269\times10^{-3}$ & $4.4729\times10^{-3}$ \\
\bottomrule
\end{tabular}
\caption{Physical consistency of unconditional joint FFM samples. Entries report medians computed over $256$ unconditional samples at a spatial resolution $N_x = 256$.}
\label{tab:joint-physical-consistency}
\end{table*}

\begin{figure}[ht]
\centering
\includegraphics[width=0.95\textwidth]{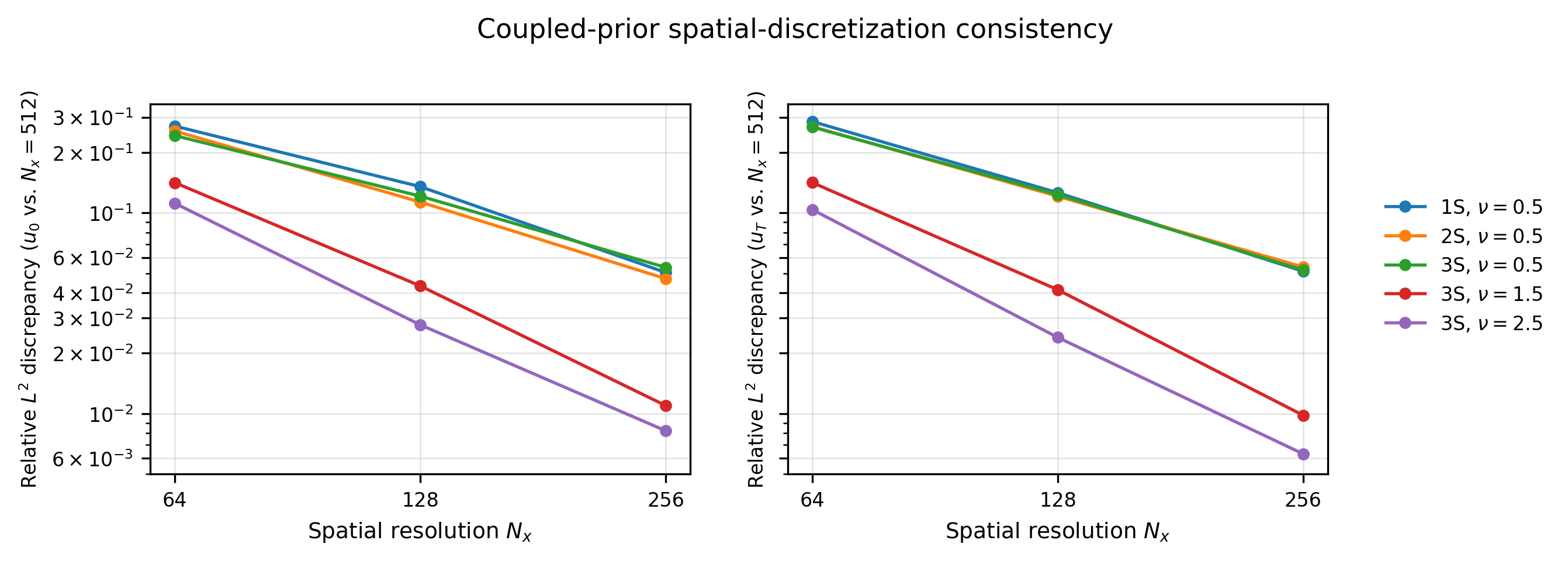}
\caption{Spatial refinement of joint FFM models with coupled prior samples. Discrepancies in the generated initial and terminal states decrease as the query grid is refined.}
\label{fig:joint-discretization}
\end{figure}

\subsection{Energy-Guided Targeted Generation}

\begin{figure}[ht]
\centering
\includegraphics[width=0.9\textwidth]{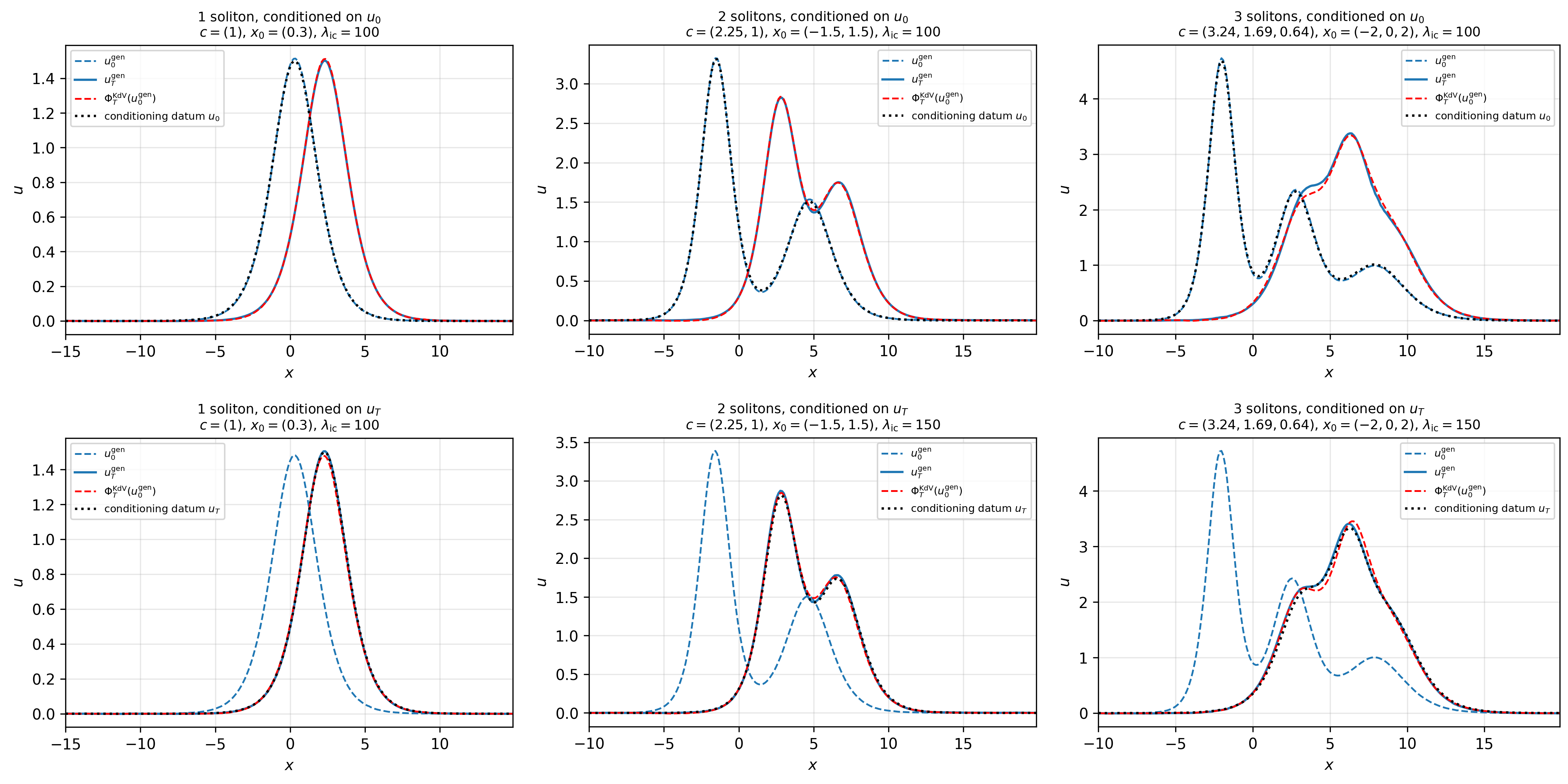}
\caption{Joint sampling with endpoint conditioning for one-, two-, and three-solitons. The top row conditions on the initial state $u_0$, while the bottom row conditions on the terminal state $u_T$.}
\label{fig:guided}
\end{figure}

We next evaluate the joint model under endpoint conditioning. Given either an observed initial state $u_0$ or terminal state $u_T$, we guide the sampling dynamics using an observation functional acting on the corresponding channel of the joint endpoint estimate. Figure \ref{fig:guided} shows forward conditioning from $u_0$ and inverse conditioning from $u_T$ for one-, two-, and three-soliton configurations. In both directions, the generated pair remains close to the graph of the KdV flow, as verified by independently evolving $u_0^{\rm gen}$ with the reference solver $\Phi_T^{\rm KdV}(u_0^{\rm gen})$.

\section{Conclusions}
\noindent We presented energy-guided FFM for generating KdV solitons in function space, using full trajectory and joint initial-final representations. Under the stated assumptions, we derived an exact guidance identity and a covariance-based sampling approximations. The experiments show that joint samples closely follow the KdV flow and that FFM with observation-guidance improves on our DiffusionPDE and FunDPS baselines in terms of trajectory errors and PDE residuals. Additional invariance-guidance restricts generated solutions to lower trajectory errors than standard FFM. However, since the proposed guidance methodology relies on an energy functional and a localization hypothesis, it may perform worse than other frameworks when recovering exact initial or final conditions.

Future work includes extending the approach to other dispersive equations, such as mKdV, generalized KdV, wave equations, and the Nonlinear Schrödinger equation~\cite{MR5025486,alejo2025errorboundsphysicsinformed,freire2026errorboundsphysicsinformed,valenzuela2026neuraldiscoverystrichartzextremizers}. Developing an efficient and exact framework for guided FFM, as well as incorporating conservation penalties during training, are promising directions for investigation.

\section{Limitations}
\label{sec:limitations}
\noindent Our study is focused on the KdV equation, whose integrable structure provides exact multi-soliton references and conserved quantities; transferring the approach to non-integrable or higher-dimensional dispersive models (e.g. Kadomtsev--Petviashvili) is future work and may require richer priors and architectures. The joint formulation is trained for a fixed horizon $T$; generating solutions at arbitrary query times or performing long autoregressive rollouts is not yet addressed. Energy guidance biases sampling toward a target set but does not \emph{guarantee} exact conservation; the training-time enforcement of the invariant hierarchy remains open. Finally, our theoretical guarantees concern the FFM framework under explicit assumptions (Appendices \ref{app:theory}--\ref{app:egffm}).

\subsection*{AI use statement}

In this work, we used generative AI tools for (i) comparison with the DiffusionPDE and FunDPS methods; (ii) obtaining visualizations from the numerical data; and (iii) conducting an internal review of the first draft of this paper. We take responsibility for the final content of this work, including text, claims, or artifacts produced with the aid of generative AI.

\bibliography{egffm_solitons}
\bibliographystyle{plain}

\appendix
\section*{Appendix}

\section{Background}

\subsection{Generative Modeling in Function Spaces}

Let $\F\subset\{f:\mathcal{X}\subseteq\R^d\to\R\}$ be a real separable Hilbert space and $\nu\in\Prob(\F)$ the data distribution from which we observe samples $\{f_i\}_{i=1}^N$. A \emph{functional} generative model aims to sample new functions $f\sim\nu$ that can be queried at any $x\in\mathcal{X}$, making the learned distribution independent of the discretization used during training or inference. This is a natural setting for PDEs, and it is the setting used in neural operators~\cite{li2021fourier,kovachki2023neural,lu2021learning} and function-space diffusion models~\cite{lim2025score, pidstrigach2024infinite, pmlr-v206-kerrigan23a}. The flow matching framework~\cite{lipman2023flow} learns a vector field whose flow transports a reference distribution to $\nu$. Functional Flow Matching (FFM)~\cite{kerrigan2024functional} extends this idea to function spaces by formulating the transport in measure theoretic terms since in the infinite-dimensional setting there is no analogue of the Lebesgue measure.

\subsection{Korteweg--de Vries equation} \label{app:KdV}

We consider the Korteweg--de Vries equation on the real line,
\[
\partial_\tau u + \partial_x\!\left(\partial_{xx} u - \mu\, u^2\right) = 0,
\qquad (\tau,x)\in\R\times\R,
\]
which describes long-wavelength waves in dispersive media. For $\mu=-1$, \eqref{eq:kdv} admits the 1-soliton solutions 
\[
u_{c,x_0}(\tau,x) = \tfrac{3}{2}\,c\;
\sech^2\!\Big(\tfrac{1}{2}\sqrt{c}\,(x - c\,\tau - x_0)\Big),
\quad c>0,
\]
representing a localized wave with amplitude proportional to $c$ and propagation speed $c$. The KdV equation is completely integrable~\cite{ggkm1967}, and exact $N$-soliton solutions are given by the Hirota bilinear form~\cite{hirota1971exact}
\[
u_{c,\delta}(\tau,x) := 6 \frac{f\partial_x^2f -(\partial_xf)^2}{f^2},
\]
where $f:=f(\tau,x)$ is defined as
\[
f = 1 + \sum_{n=1}^N \sum_{{}_NC_n} \left(\prod_{k<\ell}^{(n)} \frac{(\sqrt{c_{i_k}}-\sqrt{c_{i_\ell}})^2}{(\sqrt{c_{i_k}}+\sqrt{c_{i_\ell}})^2}\right) \exp\left(s_{i_1}+\ldots+s_{i_n}\right),
\]
and for all $j \in \{1,\ldots,N\}$, $s_j = \sqrt{c_j} (x-c_j\tau) - \delta_j$. Here, ${}_NC_n$ indicates all possible combinations of $n$ elements taken from $N$, and $(n)$ indicates all possible combinations of the $n$ elements (with the specified condition $k<\ell$, as indicated). The dynamics conserves an infinite hierarchy of quantities. In particular, the first three invariants are
\[
M=\!\int\! u\,\dd x,\quad
P=\!\int\! u^2\,\dd x,\quad
H=\!\int\!\Big(\tfrac{1}{3}u^3-\tfrac{1}{2}(\partial_x u)^2\Big)\dd x,
\]
which correspond to mass, momentum, and energy, respectively. \\

\noindent \textbf{Conservation does not determine the dynamics.}
Let $q_c(x)=\frac{3c}{2}\operatorname{sech}^2(\sqrt{c}x/2)$ and consider
$\widetilde u(\tau,x)=q_c(x-a(\tau))$ for an arbitrary differentiable shift
$a(\tau)$. On the real line, translation invariance implies that
$M[\widetilde u(\tau)]$, $P[\widetilde u(\tau)]$, and $H[\widetilde u(\tau)]$
are constant for every choice of $a$. However, the traveling-wave identity
$q_c'''+2q_cq_c'=cq_c'$ gives
\begin{equation}
 \partial_{\tau}\widetilde u+\partial_x^3\widetilde u
      +2\widetilde u\partial_x\widetilde u
   =\bigl(c-a'(\tau)\bigr)q_c'(x-a(\tau)).
 \label{eq:review-invariant-counterexample}
\end{equation}
Thus, all three invariants can be preserved exactly while the propagation
speed is incorrect. Taking $a(0)=x_0$ also preserves the prescribed initial
condition. This example explains why invariant drift must be complemented
by trajectory errors and PDE residuals. On a truncated domain, boundary
effects introduce an additional qualification to this argument.

\section{Functional Flow Matching: Theoretical Framework}
\label{app:theory}
\noindent This appendix recalls the measure-theoretic foundations of Functional Flow Matching (FFM) used in the main text. Theorems \ref{thm:vector_field_marginal}--\ref{thm:loss-equivalence} are Theorems 1--3 of \cite{kerrigan2024functional}, restated here for completeness. Standard results concerning Gaussian measures on separable Hilbert spaces, Cameron--Martin spaces, and equivalence of Gaussian measures are taken from \cite{daprato2014stochastic}. \\

\noindent \textbf{Setting.}
Let $\mathcal{F}$ be a separable real Hilbert space of functions $f:X\subseteq\mathbb{R}^d\to\mathbb{R}$ , endowed with its Borel $\sigma$-algebra $\mathcal B(\mathcal{F})$, and let $\nu\in\mathcal{P}(\mathcal{F})$ be an unknown data distribution accessible only through samples. Our goal is to construct a generative model that produces new samples $f \sim \nu$ as elements of $\mathcal{F}$, that is, as functions rather than finite-dimensional representations. Since $\mathcal{F}$ is infinite-dimensional, there is no analogue of the Lebesgue measure, and hence no notion of density with respect to it. Therefore, the formulation must be posed directly in terms of measures. \\

\noindent \textbf{Flows and the weak continuity equation.}
Let $v:[0,1] \times \mathcal{F} \to \mathcal{F}$ be a time-dependent vector field. We say that $(v_t)_{t \in [0,1]}$ generates a path of probability measures $(\mu_t)_{t \in [0,1]}$ if the pair satisfy the continuity equation in the weak sense,
\begin{equation}
    \label{eq:app-continuity}
    \int_0^1 \int_\F\!\big(\partial_t\varphi(g,t)+\langle v_t(g),\nabla_g\varphi(g,t)\rangle\big)\,\dd\mu_t(g)\,\dd t=0,
\end{equation}
for all smooth cylindrical test functions $\varphi$ with compact support. If, in addition, $v$ is continuous and globally Lipschitz in $g$, uniformly in $t$, the abstract ODE
\begin{equation}
    \label{eq:abstract_ODE}
    \partial_t\phi_t(g)=v_t(\phi_t(g)), \qquad \phi_0(g)=g,
\end{equation}
has a unique global solution for every $g\in\mathcal{F}$, and thus defines a flow $\phi:[0,1] \times \mathcal{F} \to \mathcal{F}$. In this case, for any reference measure $\mu_0\in\mathcal{P}(\mathcal{F})$, the path $\mu_t := [\phi_t]_{\#}\mu_0$ is generated by $(v_t)_{t \in [0,1]}$. \\

\noindent \textbf{Conditional and marginal paths.}
For each datum $f$, we prescribe a conditional path $(\mu_t^f)_{t\in[0,1]}$ with $\mu_0^f=\mu_0$ and $\mu_1^f$ a measure centered at $f$, and define the marginal path measure
\begin{equation}
    \label{eq:mu_marginal}
    \mu_t(A) = \int_{\mathcal{F}} \mu^f_t(A) \, \dd \nu(f), \quad \forall A \in \mathcal{B}(\mathcal{F}),
\end{equation}
so that $\mu_0$ is the initial measure and $\mu_1\approx\nu$. The goal is to construct a vector field $v$ that generates $(\mu_t)_{t\in[0,1]}$, so that transporting samples of $\mu_0$ along its flow induced by $v$ yields samples that are distributed according to $\nu$.

Suppose that each conditional path $(\mu_t^f)_{t \in [0,1]}$ is generated by a conditional vector field $(v_t^f)_{t\in[0,1]}$. The following theorem shows how to construct a vector field generating the marginal path $(\mu_t)_{t\in[0,1]}$ in terms of these conditional vector fields. 
\begin{theorem}
    \label{thm:vector_field_marginal}
    Assume $\int_0^1\!\int_{\F\times\F}\|v_t^f(g)\|\,\dd\mu_t^f(g)\,\dd\nu(f)\,\dd t<\infty$ and $\mu_t^f\ll\mu_t$ for $\nu$-a.e.\ $f$ and almost every\ $t$. Then the vector field
    \begin{equation}
        \label{eq:app-marginalvf}
        v_t(g)=\int_\F v_t^f(g)\,\frac{\dd\mu_t^f}{\dd\mu_t}(g)\,\dd\nu(f)
    \end{equation}
    generates $(\mu_t)_{t\in[0,1]}$ in the weak sense as in \eqref{eq:app-continuity}, where
    $\dd\mu_t^f/\dd\mu_t$ is the associated Radon--Nikodym derivative.
\end{theorem}
\begin{theorem}
    \label{thm:absolute_continuity_ffm} 
    Consider a probability measure $\nu$ on $\mathcal{F}$ and a collection of measures $\mu^f_t$ parameterized by $f \in \mathcal{F}$. Suppose that the collection of parameterized measures are $\nu$-a.e. mutually absolutely continuous. Define the marginal measure via \eqref{eq:mu_marginal}. Then $\mu^f_t \ll \mu_t$ for $\nu$-a.e. $f$.
\end{theorem}
The previous theorem asserts that a nontrivial hypothesis about the absolute continuity $\mu_t^f\ll\mu_t$ is implied by the mutual absolute continuity of the family $\mu^f_t$, which we secure by a Gaussian parameterization of the conditional path of measures $(\mu_t^f)_{t \in [0,1]}$. \\

\noindent \textbf{Gaussian measures and the OT parameterization.}
Based on the foregoing we parameterize the conditional paths as Gaussian measures,
\[
\mu_t^f=\N(m_t^f,(\sigma_t)^2 C_0), \qquad t\in[0,1],
\]
where $m_t^f \in \mathcal{F}$ and $\sigma_t$ are differentiable in $t$ and $C_0: \mathcal{F} \to \mathcal{F}$ is a symmetric, non-negative, trace-class covariance operator. Furthermore, the optimal transport (OT) parameterization describing these objects is given by
\[
m_t^f=t f, \qquad \sigma_t=1-(1-\sigma_{\min})t, \qquad \sigma_{\min}>0.
\]
Under this choice, $\mu_0:=\mu_0^f = \mathcal{N}(0, C_0)$ does not depend on $f$, while $\mu_1^f = \mathcal{N}(f, \sigma_{\min}^2 C_0)$ is concentrated around $f$.

The conditional flow $\phi_t^f(g) =\sigma_t g +tf$ pushes $\mu_0$ forward to $\mu_t^f$, and is generated by the conditional vector field
\[
v_t^f(g)=\tfrac{(\sigma_t^f)'}{\sigma_t^f}(g-m_t^f)+\tfrac{\dd}{\dd t}m_t^f = \frac{f - (1 - \sigma_{\min})g}{\sigma_t}.
\]

Let $\mathcal{H}:=\operatorname{Im}(C_0^{1/2})$ be the Cameron--Martin space of $\mu_0$. For the Gaussian construction and the posterior differentiation results of Appendix~\ref{app:egffm}, we further assume that $C_0$ is injective and that the data distribution satisfies
\[
   \nu(\mathcal H)=1,\qquad
   \int_{\mathcal F} e^{c\|f\|_{\mathcal F}}\,d\nu(f)<\infty
   \quad\text{for every }c\geq0.
\]

\noindent \textbf{Absolute continuity via Cameron--Martin and Feldman--H\'ajek.} Let $\eta_i = \mathcal{N}(m_i, C_i)$, $i=1,2$, be Gaussian measures on $\mathcal{F}$ and let $\mathcal{H}_i = \operatorname{Im}(C_i^{1/2})$ be their \emph{Cameron--Martin spaces}, with iiner product $\langle\cdot,\cdot\rangle_{\mathcal{H}_i}=\langle C_i^{-1/2}\cdot,C_i^{-1/2}\cdot\rangle$ when $C_i$ is injective. The Feldman--H\'ajek theorem states that two Gaussian measures $\eta_1$ and $\eta_2$ are either equivalent or mutually singular. In particular, equivalence of $\eta_1$ and $\eta_2$ holds if and only if,
\begin{enumerate}
    \item $\eta_1$ and $\eta_2$ have the same Cameron--Martin space $\mathcal{H}_1 = \mathcal{H}_2$; 
    \item the difference in their means lies in the Cameron--Martin space, i.e. $m_1 - m_2 \in \mathcal{H}_1$; and 
    \item the operator $(C_1^{-1/2} C_2^{1/2})(C_1^{-1/2} C_2^{1/2})^* - I$ is a Hilbert-Schmidt operator on $\overline{\mathcal{H}_1}$.
\end{enumerate}
For the conditional measures defined by the OT parameterization these statements hold. Let $\mathcal{H}:=\operatorname{Im}(C_0^{1/2})$, fix $t \in [0,1]$ and $f, f' \in \mathcal{H}$, so that $\mu_t^f=\N(tf,(\sigma_t)^2 C_0)$ and $\mu_t^{f'}=\N(tf',(\sigma_t)^2 C_0)$. Since $\sigma_t = 1 - (1 - \sigma_{\min})t$, we have $0 < \sigma_{\min} \leq \sigma_t \leq 1$ for all $t \in [0,1]$. Hence, $\operatorname{Im}((\sigma_t^2 C_0)^{1/2}) = \operatorname{Im} (\sigma_t C_0^{1/2}) = \operatorname{Im}(C_0^{1/2}) = \mathcal{H}$ (Lemma~6.15 in~\cite{stuart2010inverse}), so both measure have the same Cameron--Martin space $\mathcal{H}$ and condition~1 is satisfied. The difference of means is $t(f - f') \in \mathcal{H}$, since $\mathcal{H}$ is a linear subspace, which gives condition~2. Finally, both measures have the same covariance, so the operator of condition~3 vanishes, then is trivially Hilbert--Schmidt. Therefore, $\mu_t^f$ and $\mu_t^{f'}$ are equivalent for all $f, f' \in \mathcal{H}$ and \eqref{eq:app-marginalvf} applies by Theorem~\ref{thm:absolute_continuity_ffm}. \\

\noindent \textbf{Training objective.}
Regressing directly on the marginal vector field $v_t$ is computationally intractable. Instead, one minimizes the conditional objective
\begin{equation}
    \mathcal{J}(\theta)=\mathbb{E}_{t\sim\mathcal{U}[0,1],\,f\sim\nu,\,g\sim\mu_t^f}
    \big[\|v_t^f(g)-u_t(g\mid\theta)\|_\F^2\big].
\end{equation} 

The following theorem asserts that the two functional losses differ by a constant independent of the parameters.

\begin{theorem}[Loss equivalence]\label{thm:loss-equivalence}
    Assume that the true and model vector fields are square-integrable. i.e. $\int_0^1 \int_{\mathcal{F}} \|v_t(g)\|^2 \, \dd\mu_t(g) \, \dd t<\infty$ and $\int_0^1 \int_{\mathcal{F}} \|u_t(g | \theta)\|^2 \, \dd\mu_t(g) \, \dd t<\infty$  $u_t(\cdot |\theta)$. Then, $\mathcal L(\theta)=\mathcal J(\theta)+C$ with $C \in \mathbb{R}$ independent of $\theta$.
\end{theorem}

Thus the tractable conditional regression \eqref{eq:loss} has the same minimizer as the intractable marginal one.

\section{Distance bounds for FFM}

\noindent Throughout this section we work within the Functional Flow Matching framework of the previous appendix, and we inherit its objects together with the conditions under which the method is well posed. Following the error bound framework developed for infinite-dimensional diffusion models in \cite{pidstrigach2024infinite}, we derive a quantitative bound on the discrepancy between the distribution $\mu_{\text{sample}}$, generated by the numerical scheme, and the target data distribution $\nu$, in terms of the training loss and the numerical integration error. \\

\noindent \textbf{Wasserstein-2 distance}
Let $\mathcal{P}_2(\mathcal{F})$ denote the set of Borel probability measures $\pi$ on $\mathcal{F}$ with finite second moment, i.e., $\int_{\mathcal{F}} \|x\|^2_{\mathcal{F}} \, \dd \pi(x) < \infty$. For $\pi_1, \pi_2 \in \mathcal{P}_2(\mathcal{F})$, the \emph{Wasserstein-2 distance} is
\begin{equation}
    \label{eq:wasserstein}
    \mathcal W_2(\pi_1,\pi_2) = \left(\inf_{\kappa\in\mathcal Q(\pi_1,\pi_2)}\int_{\mathcal{F}\times\mathcal{F}}\|x-y\|_{\mathcal{F}}^2\,\dd\kappa(x,y)\right)^{1/2},
\end{equation}
where $\mathcal{Q}(\pi_1, \pi_2)$ is the set of couplings of $\pi_1$ and $\pi_2$, i.e., probability measures on $\mathcal{F} \times \mathcal{F}$ with marginals $\pi_1$ and $\pi_2$.

Since $\mathcal{F}$ is Polish, $(\mathcal{P}_2(\mathcal{F}),\mathcal{W}_2)$ is itself a complete, separable metric space, and $\mathcal W_2$-convergence is equivalent to weak convergence together with convergence of second moments.

\begin{lemma}[Gaussian second moment] 
    \label{gaussian_moments}
    If $Z \sim \mathcal{N}(0, C_0)$, with $C_0:\mathcal{F} \to \mathcal{F}$ a symmetric, non-negative and trace-class operator, then $\mathbb{E}[\|Z\|^2] = \operatorname{Tr}(C_0)$.
\end{lemma}
\begin{proof}
Since $C_0$ is symmetric and trace-class, it is compact. Thus, by the spectral theorem, there exists an orthonormal basis $\{\psi_i\}_{i \geq 1}$ of $\mathcal{F}$ of eigenvectors of $C_0$ with eigenvalues $\lambda_i \geq 0$. Define the coordinates of $Z$ with respect to this basis by $Z_i := \langle Z, \psi_i \rangle$. Since $Z \sim \mathcal{N}(0, C_0)$, for every $h \in \mathcal{F}$, the random variable $\langle Z, h\rangle$ is a centered real Gaussian with variance $\langle C_0 h, h\rangle$. In particular, taking $h = \psi_i$, we obtain 
\[
Z_i \sim \mathcal{N}(0, \lambda_i), \qquad \mathbb{E} [Z_i^2] = \lambda_i.
\]
Now, since $\{\psi_i\}_{i \geq 1}$ is an orthonormal basis, Parseval identity yields 
\[
\|Z\|^2 = \sum_{i = 1}^{\infty} |\langle Z, \psi_i\rangle|^2 = \sum_{i = 1}^{\infty} Z_i^2.
\]
Taking expectation and using the monotone convergence theorem gives

\begin{equation*}
    \mathbb E\big[\|Z\|^2\big] = \mathbb E\Big[\sum_{i=1}^{\infty}Z_i^2\Big] = \sum_{i=1}^{\infty}\mathbb E[Z_i^2] = \sum_{i=1}^{\infty}\lambda_i = \operatorname{Tr}(C_0).
\end{equation*}
\end{proof}

\begin{lemma}[Grönwall]
    \label{lemma_gronwall}
    Let $S:[0,1] \to [0, \infty)$ be bounded and measurable, $a:[0,1] \to [0, \infty)$ non-decreasing, and $L \geq 0$. If
    \[
    S(s) \leq a(s) + L \int_0^s S(r) \, \dd r, \quad \forall s \in [0,1],
    \]
    then $S(s) \leq a(s) e^{Ls}$.
\end{lemma}
\begin{proof}
    If $L=0$ the result follows trivially. Let $s \in [0,1]$ and write $R(s) = \int_0^s S(r) \, \dd r$. $R$ is absolutely continuous with $R'(s) = S(s) \leq a(s) + L R(s)$ a.e. Hence, for almost every $s \in [0,1]$
    \[
    (e^{-Ls}R(s))' = e^{-Ls}(R'(s) - L R(s)) \leq e^{-Ls}a(s).
    \]
    Integrating, using that $R(0) = 0$ and monotonicity of $a$ yields
    \[
    e^{-Ls}R(s) \leq \int_0^s e^{-Lr}a(r) \, \dd r \leq a(s) \int_0^s e^{-Lr} \, \dd r = a(s) \frac{1 - e^{-Ls}}{L}.
    \]
    Thus, $LR(s) \leq a(s) (e^{Ls} - 1)$ and $S(s) \leq a(s) + L R(s)\leq a(s) e^{Ls}$.
\end{proof}

\begin{lemma}[Moments of the path and vector field]
    \label{lemma_moments}
    Assume $\nu \in \mathcal{P}_2(\mathcal{F})$ and let $\sigma_{\text{min}} \in (0,1]$. For every $t \in [0,1]$,
    \begin{align}
        \int \|g\|^2 \, \dd \mu_t(g) \leq m_2 &:= \int_{\mathcal{F}} \|f\|^2 \, \dd \nu(f) + \operatorname{Tr}(C_0), \\
        \int\|v_t(g)\|^2 \, \dd \mu_t(g) \leq B^2&:= \int_{\mathcal{F}} \|f\|^2 \, \dd \nu(f) + (1 - \sigma_{\text{min}})^2 \operatorname{Tr}(C_0).
    \end{align}
\end{lemma}

\begin{proof}  

Let $f \sim \nu$ and $g_0 \sim \mu_0 = \mathcal{N}(0, C_0)$ be independent, and define $g:= tf + \sigma_t g_0$. For every fixed $f \in \mathcal{F}$, since $g_0 \sim \mathcal{N}(0, C_0)$, we have $g \mid f \sim \mathcal{N}(tf, \sigma_t^2 C_0) = \mu_t^f$. Thus, as $\mu_t = \int_{\mathcal{F}} \mu_t^f \, \dd\nu(f)$, $g \sim \mu_t$. 

By Lemma \ref{gaussian_moments}, $\mathbb{E}[\|g_0\|^2] = \operatorname{Tr}(C_0) < \infty$, while $\nu \in \mathcal{P}_2$ implies $\int_{\mathcal{F}} \|f\|^2 \, \dd \nu(f) < \infty$. Then, using Cauchy--Schwarz inequality, we obtain

\begin{align*}
    \mathbb{E}[|\langle f, g_0\rangle|] &\leq  \mathbb{E}[\|f\|\|g_0\|] \\ &\leq \left( \mathbb{E}[\|f\|^2]  \right)^{1/2} \left(\mathbb{E}[\|g_0\|^2] \right)^{1/2} \\
    &\leq \left(\int_{\mathcal{F}} \|f\|^2 \, \dd \nu(f) \right)^{1/2} \operatorname{Tr}(C_0)^{1/2} < \infty.
\end{align*}
Moreover, since $g_0$ is centered,
\[
\mathbb{E}[\langle f, g_0 \rangle] = \int_{\mathcal{F}} \int_{\mathcal{F}} \langle f, g_0 \rangle \, \dd \mu_0(g_0) \, \dd \nu(f) = \int_{\mathcal{F}} \langle f, \mathbb{E}[g_0] \rangle \, \dd \nu(f) = 0.
\]
Now, using that $g = tf + \sigma_t g_0$,
\[
\int_{\mathcal{F}} \|g\|^2 \, \dd \mu_t(g) = \mathbb{E}[\|tf + \sigma_tg_0\|^2] = t^2 \mathbb{E}[\|f\|^2] + 2 t \sigma_t \mathbb{E}[\langle f, g_0 \rangle] + \sigma_t^2 \mathbb{E}[\|g_0\|^2].
\]
Thus, by Lemma \ref{gaussian_moments} and $\mathbb{E}[\langle f, g_0 \rangle] = 0$ we obtain
\[
\int_{\mathcal{F}} \|g\|^2 \, \dd \mu_t(g) = t^2 \int_{\mathcal{F}} \|f\|^2 \, \dd \nu(f) + \sigma_t^2 \operatorname{Tr}(C_0).
\]
For the OT parameterization, $\sigma_t = 1 - (1 - \sigma_{\text{min}})t$. Hence, for $t \in [0,1]$ we have
\[ 
    0 \leq t^2 \leq 1, \quad 0 < \sigma_t^2 \leq 1,
\]
so we conclude that
\[
    \int_{\mathcal{F}} \|g\|^2 \, \dd \mu_t(g) \leq \int_{\mathcal{F}} \|f\|^2 \, \dd \nu(f) + \operatorname{Tr}(C_0) =: m_2.
\]
Recall that the conditional vector field is given by 
\[
    v^f_t(g) = \frac{\sigma'_t}{\sigma_t} (g - tf) + f.
\]
In particular, if $g = tf + \sigma_t g_0$, then
\[
    v^f_t(tf + \sigma_t g_0) = \frac{\sigma'_t}{\sigma_t}\sigma_t g_0 + f = f - (1 - \sigma_{\text{min}}) g_0.
\]
Therefore, by Lemma \ref{gaussian_moments} and $\mathbb{E}[\langle f, g_0 \rangle] = 0$
\begin{align*}
    \int_{\mathcal{F}} \int_{\mathcal{F}} \|v^f_t(g)\|^2 \, \dd \mu_t^f(g) \, \dd \nu(f) &= \mathbb{E}[\|f - (1 - \sigma_{\text{min}}) g_0\|^2] \\
    &= \int_{\mathcal{F}} \|f\|^2 \, \dd \nu(f) + (1 - \sigma_{\text{min}})^2 \operatorname{Tr}(C_0) =: B^2.
\end{align*}
By definition, the marginal vector field is given by
\[
v_t(g) = \int_{\mathcal{F}} v^f_t(g) \, \dd \nu_t(f \mid g),
\]
where $\nu_t(\cdot \mid g)$ is defined as in Lemma \ref{lemma_2}. The Cauchy--Schwarz inequality gives
\begin{align*}
    \|v_t(g)\|^2 &= \left\lVert \int_{\mathcal{F}} v^f_t(g) \, \dd \nu_t(f \mid g) \right\rVert^2 \\
    &\leq \left(\int_{\mathcal{F}} \|v^f_t(g)\| \, \dd \nu_t(f \mid g)\right)^2\\
    &\leq 
\left(\int_{\mathcal{F}} \|v^f_t(g)\|^2 \, \dd \nu_t(f \mid g)\right) \left(\int_{\mathcal{F}} \dd \nu_t(f \mid g)\right)\\
&= \int_{\mathcal{F}} \|v^f_t(g)\|^2 \, \dd \nu_t(f \mid g).
\end{align*}

Finally, integrating with respect to $\mu_t$, we obtain
\[
\int_{\mathcal{F}} \|v_t(g)\|^2 \, \dd \mu_t(g) \leq \int_{\mathcal{F}} \int_{\mathcal{F}} \|v^f_t(g)\|^2 \, \dd \nu_t(f \mid g) \, \dd \mu_t(g) = \int_{\mathcal{F}} \int_{\mathcal{F}} \|v^f_t(g)\|^2 \, \dd \mu^f_t(g) \, \dd \nu(f) = B^2.
\]
\end{proof}

\begin{theorem}[Distance bound for FFM]
Assume $\nu \in \mathcal{P}_2(\mathcal{F})$ and consider $\sigma_{\text{min}} \in (0,1]$. Let $\theta \in \mathbb{R}^{p}$ be such that $u_t(\cdot \mid \theta):\mathcal{F} \to \mathcal{F}$ satisfies

\begin{equation}
    \label{hip_lipschitz}
    \|u_t(g\mid\theta) - u_s(g'\mid \theta)\| \leq L\|g - g'\| + K|t-s|, \qquad \forall g, g' \in \mathcal{F}, \, \forall t,s \in [0,1], 
\end{equation}
for some $L, K \geq 0$. Let $\tau := \{0=t_0 <t_1 < \dots < t_N=1\}$ be a partition with step size $\Delta t$ and define $\lfloor t \rfloor:= \max \{t_k \in \tau: t_k \leq t\}$. Let $\tilde{g}$ be the Euler scheme starting from $g_0$,
\begin{equation}
    \label{euler_scheme}
    \tilde{g}_{t_{k+1}} = \tilde{g}_{t_k} + (t_{k+1} - t_k)u_{t_k}(\tilde{g}_{t_k}\mid \theta), \qquad \tilde{g}_0 = g_0,
\end{equation}
interpolated affinely on each time interval $[t_k, t_{k+1}]$ and let $\mu_{\text{sample}} := \text{Law}(\tilde{g}_1)$. Define
\begin{align}
    \varepsilon_{\text{Loss}} &:= \mathcal{L}(\theta) = \int_{0}^{1} \mathbb{E}_{g \sim \mu_t} \big[\|v_t(g) - u_t(g \mid \theta)\|^2\big] \, \dd t, \\
    \varepsilon_{\text{Num}}  &:= \int_{0}^{1} \mathbb{E}\big[\|u_t(g_t\mid \theta) - u_{\lfloor t \rfloor}(g_{\lfloor t \rfloor}\mid \theta)\|^2\big] \, \dd t.
\end{align}
Then, $\varepsilon_{\text{Loss}} < \infty$, $\mu_{\text{sample}} \in \mathcal{P}_2(\mathcal{F})$, and
\renewcommand{\theenumi}{\roman{enumi}}
\begin{enumerate}
    \item $\varepsilon_{\text{Num}} \leq (LB + K)^2(\Delta t)^2$
    \item $\mathcal{W}_2(\nu, \mu_{\text{sample}}) \leq \sigma_{\text{min}}\sqrt{\operatorname{Tr}(C_0)} + e^{L}\left(\varepsilon_{\text{Loss}}^{1/2} + \varepsilon_{\text{Num}}^{1/2}\right)$
\end{enumerate}
with $B$ defined as in Lemma~\ref{lemma_moments}.
\end{theorem}

\begin{proof}

\noindent \textbf{Finiteness of $\varepsilon_{\text{Loss}}$.} Taking $s = 0, g' = 0$ in \ref{hip_lipschitz},
\[
\|u_t(g\mid\theta)\| \leq \|u_0(0\mid\theta)\| + L \|g\| + K|t|.
\]
By Lemma~\ref{lemma_moments} and using the inequality $(x + y + z)^2 \leq 3(x^2 + y^2 + z^2)$ 
\begin{align*}
\int_{0}^{1} \mathbb{E}_{g \sim \mu_t} \left[\|u_t(g\mid\theta)\|^2\right] \, \dd t &\leq \int_{0}^{1} \mathbb{E}_{g \sim \mu_t} \left[(\|u_0(0\mid\theta)\| + L \|g\| + K|t|)^2\right] \, \dd t \\ &\leq 3(\|u_0(0\mid\theta)\|^2 + L^2 m_2 + K^2) < \infty. 
\end{align*}
Again, by Lemma~\ref{lemma_moments} $\int_{0}^{1} \mathbb{E}_{g \sim \mu_t} [\|v_t(g)\|^2] \, \dd t \leq B^2$ and $\|x - y\|^2 \leq 2\|x\|^2 + 2\|y\|^2$,
\begin{align*}
    \varepsilon_{\text{Loss}} &= \int_{0}^{1} \mathbb{E}_{g \sim \mu_t} \big[\|v_t(g) - u_t(g \mid \theta)\|^2\big] \, \dd t \\
    &\leq 2 \int_{0}^{1} \mathbb{E}_{g \sim \mu_t} [\|v_t(g)\|^2] \, \dd t + 2 \int_{0}^{1} \mathbb{E}_{g \sim \mu_t} \left[\|u_t(g\mid\theta)\|^2\right] \, \dd t \\
    &\leq 2B^2 + 6(\|u_0(0\mid\theta)\|^2 + L^2 m_2 + K^2) < \infty. \\
\end{align*}

\noindent \textbf{Integral error equation.} By Tonelli's theorem, Cauchy--Schwarz inequality and Lemma~\ref{lemma_moments} we get
\begin{align*}
\mathbb{E} \left[ \int_{0}^{1}\|v_r(g_r)\| \, \dd r\right] &= \int_{0}^{1} \mathbb{E} \left[\|v_r(g_r)\|\right] \, \dd r \\
&\leq \int_{0}^{1} \left(\mathbb{E} \left[\|v_r(g_r)\|^2\right]\right)^{1/2} \, \dd r \\
& \leq \int_{0}^{1} (B^2)^{1/2} \, \dd r < \infty,
\end{align*}
so the map $r \mapsto v_r(g_r)$ belongs to $L^1([0,1];\mathcal{F})$ almost surely. The Euler scheme \ref{euler_scheme} with affine interpolations satisfies, on each time interval $[t_k, t_{k+1}]$, 
\[
    \tilde{g}_{t} = \tilde{g}_{t_k} + (t - t_k) \, u_{t_k}(\tilde{g}_{t_k}\mid \theta),
\]
hence
\[
\tilde{g}_t = g_0 + \int_{0}^{t} u_{\lfloor r \rfloor} (\tilde{g}_{\lfloor r \rfloor} \mid \theta) \, \dd r, \qquad \forall t \in [0,1].
\]
Moreover, since $g_t = \phi_t(g_0)$ and $\phi_t$ satisfies the abstract ODE \ref{eq:abstract_ODE} it can be written as 
\[
g_t = g_0 + \int_{0}^{t} v_r(g_r)\, \dd r, \qquad \forall t \in [0,1].
\]
Then, the error term $\delta_t:= g_t - \tilde{g}_t$ satisfies $\delta_0 = 0$ and 
\[
\delta_t = \int_{0}^{t} (v_r(g_r) - u_{\lfloor r \rfloor} (\tilde{g}_{\lfloor r \rfloor} \mid \theta) )  \, \dd r = \int_{0}^{t} (\text{I}_r + \text{II}_r + \text{III}_r) \, \dd r,
\]
where
\[
\text{I}_s := v_s(g_s) - u_s(g_s \mid \theta), \quad  \text{II}_s := u_s(g_s\mid\theta) - u_{\lfloor s \rfloor}(g_{\lfloor s \rfloor} \mid \theta), \quad \text{III}_s := u_{\lfloor s \rfloor}(g_{\lfloor s \rfloor} \mid \theta) - u_{\lfloor s \rfloor}(\tilde{g}_{\lfloor s \rfloor} \mid \theta). \\
\]

\noindent \textbf{Grönwall.} Since $\tilde{g}$ and $g$ are continuous, $S(s):=\sup_{r\in[0,s]} \|\delta_r\|$ is finite, non-decreasing and non-negative, hence bounded and measurable. By \ref{hip_lipschitz} with equal time arguments,
\[
\|\text{III}_s\| \leq L \|g_{\lfloor s \rfloor} - \tilde{g}_{\lfloor s \rfloor}\| = L \|\delta_{\lfloor s \rfloor}\| \leq L S(s),
\]
because ${\lfloor s \rfloor} \leq s$. By the non-negativity of the integrands, for $r \leq s$
\[
\|\delta_r\| \leq \int_{0}^{r} (\|\text{I}_{\zeta}\| + \|\text{II}_{\zeta}\|) \, \dd \zeta + L \int_{0}^{r} S(\zeta) \, \dd \zeta \leq a(s) + L \int_{0}^{s} S(\zeta) \, \dd \zeta, \quad a(s):= \int_{0}^{s} (\|\text{I}_{\zeta}\| + \|\text{II}_{\zeta}\|) \, \dd \zeta.
\]
The right hand side does not depend on $r$, so taking $\sup_{r\leq s}$ on the left gives $S(s) \leq a(s) + L \int_0^s S(\zeta)\, \dd \zeta$. As $a$ is non-decreasing, Lemma~\ref{lemma_gronwall} yields $S(s) \leq a(s)e^{Ls}$. In particular, since $\|\delta_1\| \leq S(1)$,
\[
\|\delta_1\| \leq e^L \int_0^1 (\|\text{I}_s\| + \|\text{II}_s\|) \, \dd s.
\]
By Cauchy--Schwarz on $[0,1]$ and Tonelli's theorem,
\[
    \mathbb{E}\left[\left(\int_0^1 \|\text{I}_s\|\,\dd s\right)^2\right] \leq \int_0^1 \mathbb{E} [\|\text{I}_s\|^2]\,\dd s = \varepsilon_{\text{Loss}}, \quad \mathbb{E}\left[\left(\int_0^1 \|\text{II}_s\|\,\dd s\right)^2\right] \leq \int_0^1 \mathbb{E} [\|\text{II}_s\|^2]\,\dd s = \varepsilon_{\text{Num}}. 
\]
For the first identity recall that $\text{I}_s = v_s(g_s) - u_s(g_s\mid\theta)$ and $\text{Law}(g_s) = \mu_s$, so $\mathbb{E} [\|\text{I}_s\|^2] = \int \|v_s(g)- u_s(g\mid\theta)\|^2 \, \dd \mu_s(g)$. Integrating in $s$ gives exactly $\varepsilon_{\text{Loss}}$, while the second integral is $\varepsilon_{\text{Num}}$ by definition. Squaring on both sides and taking expectation gives
\begin{align*}
    \mathbb{E}[\|\delta_1\|^2]
    &\leq e^{2L} \mathbb{E}\left[
        \left(\int_0^1 (\|\text{I}_s\|+\|\text{II}_s\|)\,\dd s\right)^2
    \right] \\
    &\leq e^{2L} \Bigg(
        \mathbb{E}\left[\left(\int_0^1 \|\text{I}_s\|\,\dd s\right)^2\right] \\
    &\qquad + 2\mathbb{E}\left[
        \left(\int_0^1 \|\text{I}_s\|\,\dd s\right)
        \left(\int_0^1 \|\text{II}_s\|\,\dd s\right)
    \right] \\
    &\qquad + \mathbb{E}\left[
        \left(\int_0^1 \|\text{II}_s\|\,\dd s\right)^2
    \right]
    \Bigg)
\end{align*}
Then, substituting the previous bounds for the first and third integral and applying
 Cauchy--Schwarz with respect to expectation for the cross term,

\begin{align*}
    \mathbb{E}[\|\delta_1\|^2]
    &\leq e^{2L} \Bigg(
        \mathbb{E}\left[\left(\int_0^1 \|\text{I}_s\|\,\dd s\right)^2\right] \\
    &\qquad + 2
        \left(
            \mathbb{E}\left[
                \left(\int_0^1 \|\text{I}_s\|\,\dd s\right)^2
            \right]
        \right)^{1/2}
        \left(
            \mathbb{E}\left[
                \left(\int_0^1 \|\text{II}_s\|\,\dd s\right)^2
            \right]
        \right)^{1/2} \\
    &\qquad + \mathbb{E}\left[
        \left(\int_0^1 \|\text{II}_s\|\,\dd s\right)^2
    \right]
    \Bigg) \\
    &\leq e^{2L} \left(
        \varepsilon_{\text{Loss}}
        + 2 \ \varepsilon_{\text{Loss}}^{1/2} \ \varepsilon_{\text{Num}}^{1/2}
        + \varepsilon_{\text{Num}}
    \right) \\
    &= e^{2L} \left(
        \varepsilon_{\text{Loss}}^{1/2}
        + \varepsilon_{\text{Num}}^{1/2}
    \right)^2.
\end{align*}
Since $\delta_1 = g_1 - \tilde{g}_1$, this can be written as
\[
    \mathbb{E}[\|g_1 - \tilde{g}_1\|^2] \leq e^{2L} \left(\varepsilon_{\text{Loss}}^{1/2} + \varepsilon_{\text{Num}}^{1/2}\right)^2. \\
\]

\noindent \textbf{Numerical bound.} Fix $s \in [t_k, t_{k+1})$, so $\lfloor s \rfloor = t_k$ and $s - t_k \leq \Delta t$. By \eqref{hip_lipschitz} with arguments $(s,g_s)$ and $(t_k, g_{t_k})$,
\[
\|\text{II}_s\| \leq L\|g_s - g_{t_k}\| + K(s - t_k).
\]
Furthermore, since $g_s - g_{t_k} = \int_{t_{k}}^{s} v_r(g_r) \, \dd r$, Cauchy--Schwarz on $[t_k,s]$ gives, $\|g_s - g_{t_k}\|^2 \leq (s - t_k) \int_{t_k}^{s} \|v_r(g_r)\|^2 \, \dd r$. Taking expectations, using Tonelli's theorem and Lemma~\ref{lemma_moments}

\[
\mathbb{E} \left[\|g_s - g_{t_k}\|^2 \right] \leq (s - t_k) \int_{t_k}^{s} \mathbb{E}_{g_r \sim \mu_r} [\|v_r(g_r)\|^2] \, \dd r \leq B^2 (s - t_k)^2 \leq B^2(\Delta t)^2.
\]
Then, by the inequality $\sqrt{x + y} \leq \sqrt{x} + \sqrt{y}, \ \forall x,y \geq 0$,
\[
    \left(\mathbb{E}[\| \text{II}_s \|^2]\right)^{1/2} \leq L \left(\mathbb{E}[\|g_s - g_{t_k}\|^2]\right)^{1/2} + K(s - t_k) \leq (LB + K)(\Delta t).
\]
This bound is uniform in $s$, so integrating over $[0,1]$ proves the bound for $\varepsilon_{\text{Num}}$. \\

\noindent \textbf{$\mu_{\text{sample}} \in \mathcal{P}_2(\mathcal{F})$.}
By Lemma \ref{lemma_moments} with $t = 1$ we obtain
\[
    \mathbb{E}[\|g_1\|^2] = \int_{\mathcal{F}} \|g\|^2 \, \dd \mu_1(g) \leq m_2,
\]
hence $\mu_1 \in \mathcal{P}_2 (\mathcal{F})$. Then, since $\tilde{g}_1 = g_1 - \delta_1$ and $(x + y)^2 \leq 2x^2 + 2y^2$
\[
    \mathbb{E} [\|\tilde{g}_1\|^2] \leq 2 \mathbb{E}[\|g_1\|^2] + 2 \mathbb{E}[\|\delta_1\|^2] \leq 2m_2 + 2e^{2L} (\varepsilon_{\text{Loss}}^{1/2} + \varepsilon_{\text{Num}}^{1/2})^2 < \infty, 
\]
where the finiteness comes from $\varepsilon_{\text{Loss}} < \infty$ and $\varepsilon_{\text{Num}} \leq (LB + K)^2(\Delta t)^2$. Thus, $\mu_{\text{sample}} \in \mathcal{P}_2(\mathcal{F})$. \\

\noindent \textbf{Bounding $\mathcal{W}_2 (\mu_1, \mu_{\text{sample}})$.}
Notice that since $\tilde{g}_1$ is a continuous function of $g_0$, the map $g_0 \mapsto (\phi_1(g_0), \tilde{g}_1)$ is measurable, so $\kappa = \text{Law} (g_1, \tilde{g}_1)$ is a (not necessarily optimal) coupling of $\mu_1$ and $\mu_{\text{sample}}$, i.e., $\kappa \in \mathcal{Q}(\mu_1, \mu_{\text{sample}})$. Then, by definition of the 2-Wasserstein distance and the bound on $\delta_1$
\[
    \mathcal{W}_2(\mu_1, \mu_{\text{sample}}) \leq \left(\mathbb{E}_{g\sim\mu_0}[\|g_1 - \tilde{g}_1\|^2]\right)^{1/2}  \leq e^{L} \left(\varepsilon_{\text{Loss}}^{1/2}  + \varepsilon_{\text{Num}}^{1/2}\right). \\
\]

\noindent \textbf{Bounding $\mathcal{W}_2 (\nu, \mu_1)$.} For the OT parameterization $\mu^f_1 = \mathcal{N}(f, \sigma_{\text{min}}^2 C_0)$ and $\mu_1 = \int_{\mathcal{F}} \mu^f_1 \, \dd \nu(f)$. Let $f \sim \nu$ and $Z \sim \mathcal{N}(0, C_0)$ be independent and set $Y := f + \sigma_{\text{min}}Z$. Then, $Y \mid f \sim \mu^f_1$ and $Y \sim \mu_1$. Coupling $f \sim \nu$ and $Y \sim \mu_1$ we obtain
\[
    \mathcal{W}_2(\nu, \mu_1)^2 \leq \mathbb{E}[\|f- Y\|^2] =  \mathbb{E}[\|f - (f + \sigma_{\text{min}}Z)\|^2] = \sigma_{\text{min}}^2 \mathbb{E}[\|Z\|^2].
\]
By Lemma \ref{gaussian_moments}, we conclude that
\[
    \mathcal{W}_2(\nu, \mu_1) \leq \sigma_{\text{min}} \sqrt{\operatorname{Tr}(C_0)}.
\]

\noindent \textbf{Conclusion.}
Finally, since $\nu, \mu_1, \mu_{\text{sample}} \in \mathcal{P}_2(\mathcal{F})$ and $\mathcal{W}_2$ is a metric on this space, the triangle inequality gives
\[
    \mathcal{W}_2(\nu, \mu_{\text{sample}}) \leq \mathcal{W}_2(\nu, \mu_1) + \mathcal{W}_2(\mu_1, \mu_{\text{sample}}) \leq \sigma_{\text{min}}\sqrt{\operatorname{Tr}(C_0)} + e^{L} \left(\varepsilon_{\text{Loss}}^{1/2}  + \varepsilon_{\text{Num}}^{1/2}\right).
\]
\end{proof}

\section{Energy-Guidance for FFM}
\label{app:egffm}
\noindent Feng et. al. \cite{feng2025guidance} develop the first general guidance framework for finite-dimensional flow matching, deriving a family of techniques for general schemes. However, the extension of these techniques to an infinite-dimensional setting remains unexplored. This section details the extension of energy-based methods to infinite-dimensional function spaces, allowing the well-posedness conditioning of the Functional Flow Matching method. 

Let $J: \mathcal{F} \to \mathbb{R}$ be a measurable energy functional. Our goal is to guide the sampling process toward low-energy configurations by sampling from the modified target measure 
\begin{equation}
\nu'(\dd f) := \frac{e^{-J(f)}}{Z} \, \nu(\dd f), \quad Z = \int_{\mathcal{F}} e^{-J(f)} \, \dd \nu(f) \in (0, \infty).
\end{equation}

\subsection{Preliminary Results}

\begin{lemma}[]
\label{lemma_1}
$\nu'$ is a probability measure and $\nu \sim \nu'$ with 
\begin{equation}
    \frac{\dd \nu'}{\dd \nu}(f) = \frac{1}{Z}e^{-J(f)},
\end{equation} 
for every $\nu$-a.e $f \in \mathcal{F}$.
\end{lemma}
\begin{proof}
To verify that $\nu'$ is a probability measure, observe that $\nu' \geq 0$ since $e^{-J(f)}>0$ for $f \in \mathcal{F}$. Moreover,
$$ \nu'(\mathcal{F}) =\frac{1}{Z}\int_{\mathcal{F}}e^{-J(f)}\, \dd \nu(f) =\frac{Z}{Z} = 1. $$

\noindent Hence, $\nu'$ is a probability measure. To prove that both measures are equivalent, choose $A \in \mathcal{B}(\mathcal{F})$ such that $\nu(A) = 0$, then $\nu'(A) = \int_{A} \frac{1}{Z}e^{-J(f)} \, \dd \nu(f) = 0$. Conversely, if $\nu(A)>0$ let $A_n = A \cap \{\frac{e^{-J(f)}}{Z} \geq \frac{1}{n}\}$. Since $A_n \nearrow A $ there exists $n \in \mathbb{N}$ such that $\nu(A_n)> 0$ and then $\nu'(A) \geq \nu'(A_n) = \int_{A_n} \frac{e^{-J(f)}}{Z} \, \dd \nu(f) \geq \frac{1}{n}\nu(A_n) > 0$. Thus, $\nu$ and $\nu'$ are equivalent.
\end{proof}

\begin{lemma}[]
\label{lemma_2}
For almost every $t\in[0,1]$, assume that the map 
\begin{equation*}
    (f,g) \mapsto \frac{\dd\mu^f_t}{\dd\mu_t}(g)
\end{equation*}
admits a $\mathcal{B}(\mathcal{F}) \otimes \mathcal{B}(\mathcal{F})$-jointly measurable version. Then, for almost every $t \in [0,1]$ and $\mu_t$-a.e. $g \in \mathcal{F}$, the function $f \mapsto \frac{\dd\mu^f_t}{\dd\mu_t}(g)$ defines a probability measure on $\mathcal{F}$ via
\begin{equation}
    \nu_t(\dd f \mid g ):= \frac{\dd\mu^f_t}{\dd\mu_t}(g) \, \dd\nu(f).
\end{equation}
\end{lemma}
\begin{proof}
Fix $t \in [0,1]$ such that the assumptions of the lemma hold. By Theorem~\ref{thm:absolute_continuity_ffm}, $\mu^f_t \ll \mu_t$ for $\nu$-a.e. $f$, so the Radon--Nikodym derivative $\frac{\dd\mu^f_t}{\dd\mu_t}$ exists and is measurable for $\nu$-a.e. $f$. By assumption, choose a jointly measurable version of the Radon--Nikodym derivative. Since $\mu^f_t \in \mathcal{P}(\mathcal{F})$, for every $A \in \mathcal{B}(\mathcal{F})$
\begin{equation*}
    \mu^f_t(A) = \int_{A} \frac{\dd\mu^f_t}{\dd\mu_t}(g) \, \dd\mu_t(g) \geq 0,
\end{equation*}
which implies that, for $\nu$-a.e. fixed $f$, $\frac{\dd\mu^f_t}{\dd\mu_t}(g) \geq 0$ for $\mu_t$-a.e. $g$.

Define $N:=\{(f,g) : \frac{\dd\mu^f_t}{\dd\mu_t}(g) < 0\} \in \mathcal{B}(\mathcal{F}) \otimes \mathcal{B}(\mathcal{F})$ and consider the sets $N^f:=\{g : (f,g) \in N\}$ and $N^g:=\{f : (f,g) \in N\}$. The above argument states that $\mu_t(N^f) = 0$ for $\nu$-a.e. $f$. Since $\mathbbm{1}_N \geq 0$ is jointly measurable by hypothesis, Tonelli's theorem gives
\begin{equation*}
    (\nu \otimes \mu_t)(N) = \int_{\mathcal{F}}\mu_t(N^f) \, \dd\nu(f) = 0.
\end{equation*}
Reversing the integration order,
\begin{equation*}
    0 = (\nu \otimes \mu_t)(N) = \int_{\mathcal{F}} \nu (N^g) \, \dd\mu_t(g).
\end{equation*}
Therefore, $\nu(N^g) = 0$ for $\mu_t$-a.e. $g$. Concluding that 
\begin{equation*}
    \frac{\dd\mu^f_t}{\dd\mu_t}(g) \geq 0, \quad \text{for } \nu\text{-a.e. } f \text{ and }\mu_t\text{-a.e. } g.
\end{equation*}
Let $B \in \mathcal{B}(\mathcal{F})$ and denote $h_t(g) := \nu_t(\mathcal{F} \mid g)$, by Tonelli's Theorem and the definition \eqref{eq:mu_marginal}
\begin{equation*}
    \int_{B}h_t(g)\, \dd\mu_t(g) = \int_{\mathcal{F}} \left(\int_{B} \frac{\dd\mu^f_t}{\dd\mu_t}(g) \, \dd\mu_t(g)\right) \, \dd\nu(f) = \int_{\mathcal{F}} \mu^f_t(B) \, \dd\nu(f) = \mu_t(B) = \int_{B} 1\, \dd\mu_t(g).
\end{equation*}
Hence, by uniqueness of the Radon--Nikodym derivative, $h_t(g) = \nu_t(\mathcal{F} \mid g) = 1 \ \mu_t$-a.e. $g$. Thus, $\nu_t(\dd f \mid g) = \frac{\dd\mu^f_t}{\dd\mu_t}(g) \, \dd\nu(f)$ is a probability measure on $\mathcal{F}$. \\
\end{proof}

\noindent Following the previous lemma, define for $\mu_t$-a.e. $g$,
\begin{equation}
    \label{Z_t}
    Z_t(g) := \int_{\mathcal{F}} e^{-J(f)} \frac{\dd\mu^f_t}{\dd\mu_t} (g) \, \dd\nu(f) = \mathbb{E}_{f \sim \nu_t(\cdot | g)}[e^{-J(f)}].
\end{equation}

\begin{lemma}[]
    \label{lemma_3}
    For almost every $t \in [0,1]$, $\mu'_t \ll \mu_t$ with 
    \begin{equation}
        \label{eq:dmu'/dmu_t}
        \frac{d \mu'_t}{d \mu_t} (g) = \frac{Z_t(g)}{Z} \quad \text{for } \mu_t\text{-a.e.} g ,
    \end{equation}
    where $\mu'_t := \int_{\mathcal{F}} \mu^f_t \, \dd \nu'(f)$. Moreover, $\mathbb{E}_{\mu_t}[Z_t] = Z < \infty$.
\end{lemma}

\begin{proof}
Let $A \in \mathcal{B}(\mathcal{F})$. Since $\frac{\dd\mu^f_t}{\dd\mu_t}(g) \, e^{-J(f)} \geq 0$ for $\nu$-a.e. $f$ and $\mu_t$-a.e. $g$, by Lemma \ref{lemma_1} and Tonelli's theorem we have that
\begin{align*} 
    \mu'_t (A) &= \int_{\mathcal{F}} \mu^f_t(A) \, \dd \nu'(f) \\
    &= \frac{1}{Z} \int_{\mathcal{F}} \mu^f_t(A) \, e^{-J(f)} \, \dd\nu(f) \\
    &= \frac{1}{Z} \int_{\mathcal{F}} \left[\int_{A} \frac{\dd\mu^f_t}{\dd\mu_t}(g) \, \dd\mu_t(g)\right] e^{-J(f)} \, \dd\nu(f) \\
    &= \frac{1}{Z} \int_{A} \left[\int_{\mathcal{F}} \frac{\dd\mu^f_t}{\dd\mu_t}(g) \, e^{-J(f)} \, \dd\nu(f)\right] \, \dd\mu_t(g)  \\
    &= \int_{A} \frac{Z_t(g)}{Z}\, \dd\mu_t(g).
\end{align*}
If $\mu_t(A) = 0$, then $\int_{A} Z_t(g) \, \dd\mu_t(g) = 0$ and therefore $\mu'_t(A) = 0$, proving that $\mu'_t \ll \mu_t$. As this applies for every $A \in \mathcal{B}(\mathcal{F})$, by the uniqueness of the Radon--Nikodym derivative we obtain \eqref{eq:dmu'/dmu_t}. Finally, taking $A = \mathcal{F}$ we get 
\begin{equation*}
    1 = \mu'_t(\mathcal{F}) = \frac{1}{Z} \int_{\mathcal{F}} Z_t \, \dd\mu_t,
\end{equation*}
thus $\mathbb{E}_{\mu_t}[Z_t] = Z < \infty$ since $Z \in (0, \infty)$.
\end{proof}

\begin{lemma}[]
    \label{lemma_4}
    For almost every $t \in [0,1]$ and $\mu_t$-a.e. $g$, $0 < Z_t(g) < \infty.$
\end{lemma}

\begin{proof}
    By Lemma~\ref{lemma_3} we have that $\mathbb{E}_{\mu_t}[Z_t] = Z < \infty$, then $Z_t(g) < \infty$ for $\mu_t$-a.e. $g$. To show that it is positive, fix $g \in \mathcal{F}$ such that $\nu_t(\cdot \mid g)$ is a probability measure and $Z_t(g) < \infty$. Now, since $e^{-J(f)}>0$ for all $f \in \mathcal{F}$ and $\nu_t(\cdot \mid g) \in \mathcal{P}(\mathcal{F})$, then 
    \begin{equation*}
        Z_t(g) = \int_{\mathcal{F}} e^{-J(f)} \, \dd\nu_t(f \mid g) \geq 0.
    \end{equation*}
    To see that $Z_t(g)$ is nonzero, consider the sets $A_n = \{f \in \mathcal{F}: e^{-J(f)} \geq 1/n \}$ and notice that $A_n \nearrow \mathcal{F}$. Suppose that $Z_t(g) = 0$, then
    \begin{equation*}
        0 = Z_t(g) = \int_{\mathcal{F}} e^{-J(f)} \, \dd\nu_t(f \mid g) \geq \int_{A_n} e^{-J(f)} \, \dd\nu_t(f \mid g) \geq \frac{1}{n} \nu_t(A_n \mid g) \geq 0.
    \end{equation*}
    Thus $\nu_t(A_n \mid g) = 0$ for all $n \in \mathbb{N}$; so by continuity, we get the contradiction 
    \begin{equation*}
        1 = \nu_t(\mathcal{F} \mid g) = \lim_{n \to \infty} \nu_t(A_n \mid g) = 0.
    \end{equation*}
    Concluding that $Z_t(g) > 0 \ \mu_t$-a.e. $g$.
\end{proof}

\begin{lemma}[]
    \label{lemma_5}
    $\mu^f_t \ll \mu'_t$ for $\nu$-a.e. $f$ and almost every $t \in [0,1]$ with
    \begin{equation}
        \label{eq:dmuft/dmu't}
        \frac{\dd \mu^f_t}{\dd \mu'_t}(g) = \frac{Z}{Z_t(g)}\frac{\dd \mu^f_t}{\dd\mu_t}(g) \text{ for } \mu'_t\text{-a.e. } g.
    \end{equation}
\end{lemma}
\begin{proof}
    Fix $f \in \mathcal{F}$ such that $\frac{\dd\mu^f_t}{\dd\mu_t}$ exists. By Lemma \ref{lemma_4} we know that $Z_t(g) \in (0, \infty)$ for $\mu_t$-a.e. $g$ and since by Lemma \ref{lemma_3} $\mu'_t \ll \mu_t$, it holds for $\mu'_t$-a.e. $g$, so the right side of \ref{eq:dmuft/dmu't} is well defined. Now, using Lemma \ref{lemma_3} we see that for $A \in \mathcal{B}(\mathcal{F})$ 
    \begin{equation*}
        \int_{A} \frac{Z}{Z_t(g)}\frac{\dd \mu^f_t}{\dd\mu_t}(g) \, \dd\mu'_t(g) = \int_{A} \frac{Z}{Z_t(g)}\frac{\dd \mu^f_t}{\dd\mu_t}(g) \, \frac{Z_t(g)}{Z} \, \dd\mu_t(g) = \int_{A} \frac{\dd \mu^f_t}{\dd\mu_t}(g) \, \dd\mu_t = \mu^f_t(A).
    \end{equation*}
If $\mu'_t(A) = 0$, the previous identity gives $\mu^f_t(A) = 0$ . Thus, we conclude that $\mu^f_t \ll \mu'_t$ and by uniqueness of the Radon--Nikodym derivative, it is given by \eqref{eq:dmuft/dmu't}.
\end{proof}

\subsection{Main Results}
The following Theorem is the same as the Theorem \ref{thm:guidance-FFM} stated in Section \ref{sec:energy-guidance}. We have included here for completeness.
\begin{theorem}[General Guidance for FFM]
    \label{thm:theorem_Guidance}
    Assume that the hypotheses from Theorem~\ref{thm:vector_field_marginal} hold and that $$\int_0^1 \int_{\mathcal{F}\times\mathcal{F}} e^{-J(f)} \|v^f_t(g)\| \, \dd \mu^f_t (g) \, \dd \nu(f) \, \dd t < \infty.$$ 
    Define
    \begin{equation}
    \label{guidance_term}
        \gamma_t(g):= \int_{\mathcal{F}} \left(\frac{e^{-J(f)}}{Z_t(g)} - 1\right) v^f_t(g) \frac{\dd \mu^f_t}{\dd \mu_t}(g) \, \dd \nu(f), \qquad Z_t(g):= \int_{\mathcal{F}} e^{-J(f)} \frac{\dd \mu^f_t}{\dd \mu_t}(g) \, \dd \nu(f).
    \end{equation}
    
    \noindent Then, $v'_t:=v_t + \gamma_t$ generates the path of measures $\mu'_t(A) := \int_{\mathcal{F}} \mu^f_t(A) \, \dd \nu'(f), \quad A \in \mathcal{B}(\mathcal{F})$.
\end{theorem}

\begin{proof}
    Theorem \ref{thm:vector_field_marginal} asserts that the vector field $(v_t)_{t \in [0,1]}$ generates the path of measures $(\mu_t)_{t \in [0,1]}$, so in order to prove that $(v'_t)_{t \in [0,1]}$ generates $(\mu'_t)_{t \in [0,1]}$ we will use the same result for the target measure $\nu'$.

    First, by Lemma \ref{lemma_5} we have that $\mu^f_t \ll \mu'_t$ for $\nu$-a.e. $f$ and almost every $t \in [0,1]$ and by Lemma \ref{lemma_1} we know that $\nu \sim \nu'$, so this also holds for $\nu'$-a.e. $f$. Moreover, since $\dd \nu'(f) = \frac{1}{Z}e^{-J(f)}\dd\nu(f)$,
    \begin{equation*}
        \int_{0}^{1} \int_{\mathcal{F}\times\mathcal{F}} \|v^f_t(g)\| \, \dd \mu^f_t (g) \, \dd \nu'(f) \, \dd t = \frac{1}{Z} \int_{0}^{1} \int_{\mathcal{F}\times\mathcal{F}} e^{-J(f)} \|v^f_t(g)\| \, \dd \mu^f_t (g) \, \dd\nu(f) \, \dd t < \infty,
    \end{equation*}
    where the last term is finite because $Z>0$ and $\int_0^1 \int_{\mathcal{F}\times\mathcal{F}} e^{-J(f)} \|v^f_t(g)\| \, \dd \mu^f_t (g) \, \dd \nu(f) \,  \dd t < \infty$. Then, the vector field
    \begin{equation*}
        v'_t(g) = \int_{\mathcal{F}} v^f_t(g) \, \frac{\dd \mu^f_t}{\dd \mu'_t}(g) \, \dd \nu'(f)
    \end{equation*}
    generates the path of measures $(\mu'_t)_{t\in[0,1]}$. By Lemma \ref{lemma_5} the Radon--Nikodym derivative is given by 
    \begin{equation*}
        \frac{\dd \mu^f_t}{\dd \mu'_t}(g) = \frac{Z}{Z_t(g)}\frac{\dd \mu^f_t}{\dd \mu_t}(g),
    \end{equation*}
    and by Lemma \ref{lemma_1} $\dd \nu'(f) = \frac{1}{Z} e^{-J(f)}\dd\nu(f)$. Substituting these expressions we get
    \begin{align*}
        v'_t(g) &= \int_{\mathcal{F}} v^f_t(g) \, \frac{\dd \mu^f_t}{\dd \mu'_t}(g) \, \dd \nu'(f) \\
        &= \int_{\mathcal{F}} v^f_t(g) \left[\frac{Z}{Z_t(g)}\frac{\dd \mu^f_t}{\dd \mu_t}(g)\right] \left(\frac{1}{Z} e^{-J(f)}\right) \, \dd\nu(f) \\
        &= \int_{\mathcal{F}} \frac{e^{-J(f)}}{Z_t(g)} \, v^f_t(g) \, \frac{\dd \mu^f_t}{\dd \mu_t}(g) \, \dd\nu(f).
    \end{align*}
    Now define the vector field $\gamma_t(g) = v'_t(g) - v_t(g)$ which by construction is given by
    \begin{align*}
        \gamma_t (g) &= \int_{\mathcal{F}} \frac{e^{-J(f)}}{Z_t(g)} \, v^f_t(g) \, \frac{\dd \mu^f_t}{\dd \mu_t}(g) \, \dd\nu(f) - \int_{\mathcal{F}} v^f_t(g) \, \frac{\dd \mu^f_t}{\dd \mu_t}(g) \, \dd\nu(f) \\
        &= \int_{\mathcal{F}} \left(\frac{e^{-J(f)}}{Z_t(g)} - 1\right) \, v^f_t(g) \, \frac{\dd \mu^f_t}{\dd \mu_t}(g) \, \dd\nu(f).
    \end{align*}
    Finally, we conclude that $v'_t = v_t + \gamma_t$ generates $(\mu'_t)_{t\in[0,1]}$.
\end{proof}  

\subsubsection{\textbf{Approximated Guidance}}

Although Theorem \ref{thm:theorem_Guidance} provides an explicit formula for the guidance vector field, the marginalization over $\nu$ makes it computationally intractable. To address this issue, the following sections develop a rigorous framework for deriving a computationally feasible approximation of the guidance vector field. \\

\noindent \textbf{Posterior Mean.}
Recall that the conditional flow is defined by 
\begin{equation*}
\phi^f_t(g_0) = \sigma^f_t g_0 + m^f_t, \quad g_0 \sim \mu_0 = \mathcal{N}(0, C_0),
\end{equation*}
where $m^f_t = tf$ and $\sigma^f_t = 1 - (1 - \sigma_{\min})t$. Moreover, as $\sigma^f_t$ does not depend on $f$ it will be denoted as $\sigma_t$ in the following sections. Using the abstract ODE it can be shown that, for all $g \in \mathcal{F}$, the conditional vector field is given by
\begin{align*}
    v_t^f(g) &= \frac{(\sigma_t)'}{\sigma_t}(g - m^f_t) + \frac{\dd}{\dd t}m^f_t \\
    &= \frac{(\sigma_t)'}{\sigma_t}g + \left(\frac{\dd}{\dd t} m^f_t - \frac{(\sigma_t)'}{\sigma_t} m^f_t \right) \\
    &= \frac{-(1-\sigma_{\min})}{\sigma_t}g + \frac{f}{\sigma_t}.
\end{align*}
For fixed $g \in \mathcal{F}$ and taking $\mathbb{E}_{f \sim \nu_t(\cdot \mid g)}$ in the previous expression,
\begin{equation*}
\mathbb{E}_{f \sim \nu_t(\cdot \mid g)}[v^f_t(g)] = \mathbb{E}_{f \sim \nu_t(\cdot \mid g)}\left[\frac{-(1-\sigma_{\min})}{\sigma_t}g + \frac{f}{\sigma_t}\right].
\end{equation*}
Since $v_t(g) = \int_{\mathcal{F}} v^f_t(g) \, \dd\nu_t(f \mid g) = \mathbb{E}_{f \sim \nu_t(\cdot \mid g)}[v^f_t(g)]$, by Lemma \ref{lemma_2}
\begin{align*}
    v_t(g) &= \mathbb{E}_{f \sim \nu_t(\cdot \mid g)}\left[\frac{-(1-\sigma_{\min})}{\sigma_t}g + \frac{f}{\sigma_t}\right] \\
    &= \frac{-(1-\sigma_{\min})}{\sigma_t}g + \frac{1}{\sigma_t}\mathbb{E}_{f \sim \nu_t(\cdot \mid g)}[f].
\end{align*}
Thus, defining $\hat{g}_{1|t}(g) := \mathbb{E}_{f \sim \nu_t(\cdot \mid g)}[f]$ as the posterior mean of the endpoint $f$ given a noisy intermediate state $g$ at time $t$, we obtain
\begin{equation}
    \label{hat_g_1}
    \hat{g}_{1|t}(g) = \sigma_t v_t(g) + (1 - \sigma_{\min})g.
\end{equation}

\noindent \textbf{Localization.}
Assume that $J$ is Fr\'echet differentiable at $\hat{g}_{1|t}(g)$. Since $\mathcal{F}$ is a Hilbert space, the Riesz representation theorem states that the Fr\'echet derivative $D J(\hat{g}_{1|t}(g)) \in \mathcal{F}^*$ is identified with a unique element $\nabla J(\hat{g}_{1|t}(g)) \in \mathcal{F}$ such that 
\begin{equation*}
    D J(\hat{g}_{1|t}(g))[h] = \langle\nabla J(\hat{g}_{1|t}(g)), h\rangle, \ \text{for every } h \in \mathcal{F}.
\end{equation*}
Hence, by the Fr\'echet differentiability of $J$ at $\hat{g}_{1|t}(g)$,
\begin{equation*}
    J(f) = J(\hat{g}_{1|t}(g)) + \langle\nabla J(\hat{g}_{1|t}(g)), f - \hat{g}_{1|t}(g)\rangle + o(\|f - \hat{g}_{1|t}(g)\|).
\end{equation*}
Using the first order Fr\'echet expansion  of $J$ around $\hat{g}_{1|t}(g)$, followed by the first order Taylor expansion of the exponential function, we obtain the approximation
\begin{equation*}
    e^{-J(f)} \approx e^{-J(\hat{g}_{1|t}(g))} e^{-\langle\nabla J(\hat{g}_{1|t}(g)), f - \hat{g}_{1|t}(g)\rangle} \approx e^{-J(\hat{g}_{1|t}(g))}(1 - \langle\nabla J(\hat{g}_{1|t}(g)), f - \hat{g}_{1|t}(g)\rangle).
\end{equation*}
Taking $\mathbb{E}_{f \sim \nu_t(\cdot \mid g)}$ in the previous expression and using the definition of $\hat{g}_{1|t}(g)$,
\begin{equation*}
    Z_t(g) = \mathbb{E}_{f \sim \nu_t(\cdot \mid g)}[e^{-J(f)}] \approx e^{-J(\hat{g}_{1|t}(g))} (1 - \langle\nabla J(\hat{g}_{1|t}(g)), \mathbb{E}_{f \sim \nu_t(\cdot \mid g)}[f] - \hat{g}_{1|t}(g)\rangle) = e^{-J(\hat{g}_{1|t}(g))}.
\end{equation*}
Therefore, 
\begin{equation}
    Z_t(g) \approx e^{-J(\hat{g}_{1|t}(g))}.
\end{equation}
Substituting the above approximation into the guidance term \ref{guidance_term} gives
\begin{equation*}
    \frac{e^{-J(f)}}{Z_t(g)} - 1 \approx \frac{e^{-J(\hat{g}_{1|t}(g))}(1 - \langle\nabla J(\hat{g}_{1|t}(g)), f - \hat{g}_{1|t}(g)\rangle)}{e^{-J(\hat{g}_{1|t}(g))}} - 1 = - \langle\nabla J(\hat{g}_{1|t}(g)), f - \hat{g}_{1|t}(g)\rangle.
\end{equation*}
We define the localized approximation of the guidance term as $\gamma^{\text{loc}}_t (g)$. By Lemma~\ref{lemma_2}, it can be written as
\begin{equation}
    \gamma^{\text{loc}}_t (g) = - \mathbb{E}_{f \sim \nu_t(\cdot \mid g)} \Big[\langle\nabla J(\hat{g}_{1|t}(g)), f - \hat{g}_{1|t}(g)\rangle \, v^f_t(g) \, \Big].
\end{equation}
Using the expression for the conditional vector field, $v^f_t(g) = \frac{-(1-\sigma_{\min})}{\sigma_t}g + \frac{f}{\sigma_t}$, and replacing it into the localized guidance term, we obtain
\begin{align*}
    \gamma^{\text{loc}}_t (g) &= - \mathbb{E}_{f \sim \nu_t(\cdot \mid g)} \Big[\langle\nabla J(\hat{g}_{1|t}(g)), f - \hat{g}_{1|t}(g)\rangle \, v^f_t(g)\Big] \\
    &= \frac{(1-\sigma_{\min})}{\sigma_t} \, g \,  \mathbb{E}_{f \sim \nu_t(\cdot \mid g)} \Big[\langle\nabla J(\hat{g}_{1|t}(g)), f - \hat{g}_{1|t}(g)\rangle\Big] \\ & \quad -\frac{1}{\sigma_t} \mathbb{E}_{f \sim \nu_t(\cdot \mid g)} \Big[\langle\nabla J(\hat{g}_{1|t}(g)), f - \hat{g}_{1|t}(g)\rangle \, f \Big] \\
    &= \frac{(1-\sigma_{\min})}{\sigma_t} \, g \,   \langle\nabla J(\hat{g}_{1|t}(g)), \mathbb{E}_{f \sim \nu_t(\cdot \mid g)} [f] - \hat{g}_{1|t}(g)\rangle \\ & \quad -\frac{1}{\sigma_t} \mathbb{E}_{f \sim \nu_t(\cdot \mid g)} \Big[\langle\nabla J(\hat{g}_{1|t}(g)), f - \hat{g}_{1|t}(g)\rangle (\hat{g}_{1|t}(g) + (f - \hat{g}_{1|t}(g))) \Big] \\
    &= -\frac{1}{\sigma_t} \mathbb{E}_{f \sim \nu_t(\cdot \mid g)} \Big[\langle\nabla J(\hat{g}_{1|t}(g)), f - \hat{g}_{1|t}(g)\rangle(f - \hat{g}_{1|t}(g)) \Big].
\end{align*}
Defining $\Sigma_{1|t}(g)[h] := \mathbb{E}_{f \sim \nu_t(\cdot \mid g)} \Big[\langle h, f - \hat{g}_{1|t}(g)\rangle(f - \hat{g}_{1|t}(g)) \Big]$ the localized guidance term can be written in terms of the posterior covariance operator $\Sigma_{1|t}(g)$,
\begin{equation}
    \gamma^{\text{cov}}_t (g) = -\frac{1}{\sigma_t}  \Sigma_{1|t}(g)[\nabla J (\hat{g}_{1|t}(g))].
\end{equation}
To ensure that the posterior mean $\hat{g}_{1|t}$ and the posterior covariance operator $\Sigma_{1|t}$ are well defined, we require the corresponding Bochner integrals to be finite. A natural sufficient condition is to assume that $\nu \in \mathcal{P}_2(\mathcal{F})$, i.e., $\nu$ is a probability measure on $\mathcal{F}$ with finite second moment. In the soliton setting, this condition follows provided the family of solutions is uniformly bounded in the norm of $\mathcal{F}$.

Since $\mu^f_t$ is a probability measure for almost every $t \in [0,1]$ and $\nu$-a.e. $f$, by Tonelli's Theorem,
\begin{align*}   
    \int_{\mathcal{F}} \mathbb{E}_{f\sim \nu_t(\cdot\mid g)}\left[\|f\|_{\mathcal{F}}^2\right] \, \dd \mu_t(g) &= \int_{\mathcal{F}} \int_{\mathcal{F}} \|f\|_{\mathcal{F}}^2 \, \frac{\dd \mu^f_t}{\dd \mu_t}(g) \, \dd \nu(f) \, \dd \mu_t(g) \\
    &= \int_{\mathcal{F}} \|f\|_{\mathcal{F}}^2 \left(\int_{\mathcal{F}}  \, \frac{\dd \mu^f_t}{\dd \mu_t}(g) \, \dd \mu_t(g) \right) \, \dd \nu(f)  \\
    &= \int_{\mathcal{F}} \|f\|_{\mathcal{F}}^2 \, \dd \nu(f) < \infty.
\end{align*}
Hence, $\mathbb{E}_{f\sim \nu_t(\cdot\mid g)}\left[\|f\|_{\mathcal{F}}^2\right] < \infty$ for $\mu_t$-a.e. $g$. Then, using the Cauchy--Schwarz inequality,
\begin{equation*}
    \mathbb{E}_{f\sim \nu_t(\cdot\mid g)}\left[\|f\|_{\mathcal{F}}\right] \leq \left(\mathbb{E}_{f\sim \nu_t(\cdot\mid g)}\left[\|f\|_{\mathcal{F}}^2\right]\right)^{1/2} < \infty,
\end{equation*}
which guarantees that the posterior mean $\hat{g}_{1|t}(g)$ is well defined for $\mu_t$-a.e. $g$. Moreover, 
\begin{equation*}
    \mathbb{E}_{f\sim \nu_t(\cdot\mid g)}\left[\|f - \hat{g}_{1|t}(g)\|_{\mathcal{F}}^2\right] = \mathbb{E}_{f\sim \nu_t(\cdot\mid g)}\left[\|f\|_{\mathcal{F}}^2\right] - \|\hat{g}_{1|t}(g)\|_{\mathcal{F}}^2 \leq \mathbb{E}_{f\sim \nu_t(\cdot\mid g)}\left[\|f\|_{\mathcal{F}}^2\right] < \infty.
\end{equation*}
Therefore, for every $h \in \mathcal{F}$, 
\begin{equation*}
    \mathbb{E}_{f\sim \nu_t(\cdot\mid g)}\left[\|\langle h, f - \hat{g}_{1|t}(g)\rangle (f - \hat{g}_{1|t}(g))\|_{\mathcal{F}}\right] \leq \|h\|_{\mathcal{F}} \mathbb{E}_{f\sim \nu_t(\cdot\mid g)}\left[\|f - \hat{g}_{1|t}(g)\|_{\mathcal{F}}^2\right] < \infty.
\end{equation*}
Thus, the Bochner integral defining the posterior covariance operator $\Sigma_{1|t}(g)[h]$ is well defined for every $h \in \mathcal{F}$ and $\mu_t$-a.e. $g$. \\

\noindent \textbf{Infinite-dimensional Jacobian Trick.}
We now derive an infinite-dimensional analogue of the Jacobian Trick used in \cite{feng2025guidance} to conclude the covariance-guided approximation that can be computationally implemented.

\begin{lemma}[Logarithmic derivative of $\mu^f_t$]
    \label{lemma_6}
    Consider a non-negative, self-adjoint and trace-class covariance operator $C_0$. Let $k \in \mathcal{F}$ and set $h = C_0 k$. For every $f \in \mathcal{F}$ the measure $\mu^f_t = \mathcal{N}(tf, \sigma^2_t C_0)$ is Fomin differentiable in the direction $h$. Its logarithmic derivative is given by
    \begin{equation}
        \label{eq:log_der_muf_t}
        \beta^f_{h}(g) = - \frac{1}{(\sigma_t)^2} \langle g - tf, k\rangle.
    \end{equation}
    Moreover, $\beta^f_h \in  L^p(\mu^f_t)$ for every $0 < p < \infty$ and 
    \begin{equation}
        \|d_h \mu^f_t\|_{\text{TV}} = \int_{\mathcal{F}} |\beta^f_h| \, \dd \mu^f_t = \sqrt{\frac{2}{\pi}} \frac{\langle C_0k, k\rangle^{1/2}}{\sigma_t}.
    \end{equation}
\end{lemma}

\begin{proof}
    Let $\rho_t := \mathcal{N}(0, \sigma^2_t C_0)$ with covariance operator $R_{\rho_t} = \sigma^2_t C_0$. Since $h = C_0k$, we can write 
    \begin{equation*}
        h = R_{\rho_t}\left(\frac{k}{\sigma^2_t}\right).
    \end{equation*}
    Thus, $h$ belongs to the Cameron--Martin space of $\rho_t$. By definition of the measurable linear functional associated with a Cameron--Martin direction ~\cite{bogachev2010differentiable}, if
    \begin{equation*}
        h = R_{\rho_t}l, \quad l = \frac{k}{\sigma^2_t} \in \mathcal{F},
    \end{equation*}
    then the corresponding measurable linear functional can be represented by the continuous linear functional $l$. Hence, 
    \begin{equation*}
        \hat{h}_{\rho_t}(g) = \frac{1}{\sigma^2_t} \langle k, g \rangle.
    \end{equation*}
    Therefore, Theorem 3.1.9 of~\cite{bogachev2010differentiable} gives
    \begin{equation*}
        d_h \rho_t = - \hat{h}_{\rho_t} \rho_t,
    \end{equation*}
    and in consequence
    \begin{equation}
        \label{eq:beta_gamma_t}
        \beta^{\rho_t}_h (g) = - \frac{1}{\sigma^2_t} \langle k,g \rangle.
    \end{equation}
    Now, for a measure $\mu$ and $a \in \mathcal{F}$, let 
    \begin{equation*}
        \mu_a(A):= \mu(A-a), \quad A \in \mathcal{B}(\mathcal{F}).
    \end{equation*}
    Moreover, by definition of the Fomin derivative
    \begin{equation*}
        d_h\mu_a(A) = \lim_{s\to0} \frac{\mu_a(A+sh) - \mu_a(A)}{s} = \lim_{s\to0} \frac{\mu(A + sh - a) - \mu(A - a)}{s} = d_h \mu(A - a).
    \end{equation*}
    Thus
    \begin{equation*}
        d_h \mu_a = (d_h \mu)_a.
    \end{equation*}
    Furthermore, as $d_h \mu (\dd g) = \beta^\mu_h (g) \mu(\dd g)$,
    \begin{equation*}
        d_h \mu_a(A) = \int_{A} \beta^{\mu}_h(g-a) \, \dd \mu_a (g),
    \end{equation*}
    so $\beta^{\mu_a}_h (g) = \beta^{\mu}_h (g - a)$. Since $\mu^f_t = (\rho_t)_{tf}$, expression \ref{eq:beta_gamma_t} and the previous identity gives
    \begin{equation*}
        \beta^f_h(g) = \beta^{\rho_t}_h(g-tf) = - \frac{1}{\sigma^2_t} \langle g-tf, k \rangle.
    \end{equation*}
    To prove the integrability property notice that, under $\mu^f_t$, the element $g- tf$ is centered and has covariance operator $\sigma^2_t C_0$. Then, by Fernique's theorem, all moments are finite. Hence, $\beta^f_h \in  L^p(\mu^f_t)$ for every $0 < p < \infty$.

    Finally, the definition of total variation and the first moment formula for a Gaussian measure gives
    \begin{align*}
        \|d_h\mu^f_t\|_{\text{TV}} &= \int_{\mathcal{F}} |\beta^f_h(g)| \, \dd \mu^f_t(g) \\
        &= \frac{1}{\sigma_t^2} \int_{\mathcal{F}} |\langle g - tf, k \rangle| \, \dd \mu^f_t(g) \\
        &= \frac{1}{\sigma_t^2} \mathbb{E}_{g \sim \mu^f_t}[|\langle g - tf, k \rangle|]\\
        &= \frac{1}{\sigma_t^2} \mathbb{E}[|X|], \quad X \sim \mathcal{N}(0, \sigma^2_t \langle C_0k, k \rangle) \\
        &= \frac{1}{\sigma_t^2} \sqrt{\frac{2}{\pi}} \sigma_t \langle C_0k, k\rangle^{1/2} \\
        &= \sqrt{\frac{2}{\pi}} \frac{\langle C_0k, k\rangle^{1/2}}{\sigma_t}.
    \end{align*}
\end{proof}

\begin{lemma}[Logarithmic derivative of $\mu_t$]
    \label{lemma_7}
    Let $k \in \mathcal{F}$ and $h = C_0 k$.   Under the posterior differentiation hypotheses of Appendix~B, $\mu_t$ is Fomin differentiable along $h$ with $d_h \mu_t = \int_{\mathcal{F}}d_h\mu^f_t \, \dd \nu(f)$ and $\|d_h\mu_t\|_{\text{TV}} \leq \sqrt{\frac{2}{\pi}} \frac{\langle C_0k, k\rangle^{1/2}}{\sigma_t}$. Moreover, its logarithmic derivative satisfies
    \begin{equation}
        \label{eq:log_der_mu_t}
        \beta^{\mu_t}_h(g) = \mathbb{E}_{f \sim \nu_t(\cdot \mid g)}[\beta^f_h(g)] = - \frac{1}{\sigma^2_t} \langle g - t \hat{g}_{1|t}(g), k\rangle,
    \end{equation} 
    for $\mu_t$-a.e. $g$.   
\end{lemma}

\begin{proof}
    By Lemma \ref{lemma_6}, for every $f \in \mathcal{F}$, $\mu^f_t$ is Fomin differentiable along $h$ and 
    \begin{equation*}
        \beta^f_h(g) = -\frac{1}{\sigma^2_t} \langle g - tf, k\rangle,
    \end{equation*}
    with
    \begin{equation*}
        \|d_h \mu^f_t\|_{\text{TV}} = M := \sqrt{\frac{2}{\pi}} \frac{\langle C_0k, k\rangle^{1/2}}{\sigma_t}.
    \end{equation*}
    Define 
    \begin{equation*}
        \eta (A) := \int_{\mathcal{F}} d_h \mu^f_t(A) \, \dd \nu(f), \quad A \in \mathcal{B}(\mathcal{F}).
    \end{equation*}
    The map $f \mapsto d_h \mu^f_t(A)$ is Borel measurable since
    \begin{equation*}
        d_h \mu^f_t(A) = -\frac{1}{\sigma^2_t} \int_{\mathcal{F}} \mathbbm{1}_{A}(x + tf) \langle x, k\rangle \, \dd \rho_t(x),
    \end{equation*}
    where $\rho_t = \mathcal{N}(0, \sigma^2_t C_0)$. Moreover, 
    \begin{equation*}
        |d_h\mu^f_t(A)| \leq \|d_h \mu^f_t\|_{\text{TV}} \leq M.
    \end{equation*}
   Thus $\eta$ is a finite signed measure, and $\|\eta\|_{\text{TV}} \leq M.$
   Proposition 3.3.4 of~\cite{bogachev2010differentiable} and the Fomin differentiability of $\mu^f_t$ give
   \begin{equation*}
       \mu^f_t(A + sh) - \mu^f_t(A) = \int_0^s d_h \mu^f_t(A + uh) \, \dd u.
   \end{equation*}
   Then, integrating with respect to $\nu$, the integrand is bounded, and Fubini's theorem yields
   \begin{align*}
       \mu_t(A + sh) - \mu_t(A) &= \int_{\mathcal{F}} \int_0^s d_h \mu^f_t(A + uh) \, \dd u \, \dd \nu(f) \\
       &=  \int_0^s \int_{\mathcal{F}} d_h \mu^f_t(A + uh) \, \dd \nu(f) \, \dd u \\
       &= \int_0^s \eta(A + uh) \, \dd u.
   \end{align*}
   Furthermore, Corollary 3.3.3 of~\cite{bogachev2010differentiable} asserts that the Fomin differentiability of $\mu^f_t$ implies that $d_h\mu^f_t$ is continuous along $h$,
   \begin{equation*}
       \|(d_h\mu^f_t)_{sh} - d_h\mu^f_t\|_{\text{TV}} \to 0 \quad \text{as } s \to 0,
   \end{equation*}
   We need to show that $ \|\eta_{sh} -\eta\|_{\text{TV}} \to 0 \quad \text {as } s \to 0$. By the definition of $\eta$,
   \begin{align*}
       |(\eta_{sh} - \eta)(A)| &= \left|\int_{\mathcal{F}} (d_h \mu^f_t)_{sh}(A) - d_h \mu^f_t(A) \, \dd \nu (f)\right| \\
       &\leq \int_{\mathcal{F}} |(d_h \mu^f_t)_{sh}(A) - d_h \mu^f_t(A)| \, \dd \nu (f) \\
       &\leq \int_{\mathcal{F}} \|(d_h \mu^f_t)_{sh} - d_h \mu^f_t\|_{\text{TV}} \, \dd \nu (f).
   \end{align*}
   Taking the supremum, we obtain that 
   \begin{equation*}
       \|\eta_{sh} -\eta\|_{\text{TV}} \leq \int_{\mathcal{F}} \|(d_h \mu^f_t)_{sh} - d_h \mu^f_t\|_{\text{TV}} \, \dd \nu (f),
   \end{equation*}
   and since for every $f \in \mathcal{F}$ $\|(d_h\mu^f_t)_{sh} - d_h\mu^f_t\|_{\text{TV}} \leq 2M$, the dominated convergence theorem concludes the continuity of $\eta$ along $h$. Hence, Proposition 3.3.4 of~\cite{bogachev2010differentiable} implies that $\mu_t$ is Fomin differentiable along $h$ and 
   \begin{equation*}
       d_h \mu_t = \eta = \int_{\mathcal{F}} d_h \mu^f_t \, \dd \nu(f).
   \end{equation*}
   The bound of its derivative follows from 
   \begin{equation*}
       \|d_h\mu_t\|_{\text{TV}} = \|\eta\|_{\text{TV}} \leq M = \sqrt{\frac{2}{\pi}} \frac{\langle C_0k, k\rangle^{1/2}}{\sigma_t}.
   \end{equation*}
    To prove that the logarithmic derivative satisfies \ref{eq:log_der_mu_t}, recall from Lemma~\ref{lemma_2} that there exists a jointly Borel measurable version of $\frac{d \mu^f_t}{d\mu_t}(g)$. Since $\mu^f_t (dg) = \frac{d \mu^f_t}{d\mu_t}(g) \mu_t(dg)$, the Fomin derivative can be written in the form $d_h \mu^f_t(dg) = \beta^f_h (g)\frac{d \mu^f_t}{d\mu_t}(g) \mu_t(dg)$. Moreover, 
    \begin{equation*}
        \int_{\mathcal{F}} \int_{\mathcal{F}} |\beta^f_h(g)| \frac{d \mu^f_t}{d\mu_t}(g) \, \dd \mu_t(g) \, \dd \nu(f) = \int_{\mathcal{F}} \|d_h \mu^f_t\|_{\text{TV}} \, \dd \nu(f) = M < \infty.
    \end{equation*}
    Hence, Fubini's theorem applies, and for every $A \in \mathcal{B}(\mathcal{F})$,
    \begin{equation*}
        d_h \mu_t (A) = \int_{\mathcal{F}} d_h \mu^f_t(A) \, \dd \nu(f) = \int_{A}\int_{\mathcal{F}} \beta^f_h(g) \frac{d \mu^f_t}{d\mu_t}(g)  \, \dd \nu(f) \, \dd \mu_t(g).
    \end{equation*}
    By the uniqueness of the Radon–Nikodym derivative,
    \begin{equation*}
        \beta^{\mu_t}_h (g) = \int_{\mathcal{F}} \beta^f_h(g) \frac{d \mu^f_t}{d\mu_t}(g)  \, \dd \nu(f) = \mathbb{E}_{f \sim \nu_t(\cdot \mid g)}[\beta^f_h(g)],
    \end{equation*}
    for $\mu_t$-a.e. $g$. Replacing expression~\ref{eq:log_der_muf_t} from Lemma \ref{lemma_6} we obtain
    \begin{align*}
        \beta^{\mu_t}_h(g) &= -\frac{1}{\sigma^2_t} \langle g, k \rangle +  \frac{t}{\sigma^2_t} \mathbb{E}_{f \sim \nu_t(\cdot \mid g)}[\langle f, k \rangle] \\
        &= -\frac{1}{\sigma^2_t} \langle g, k \rangle +  \frac{t}{\sigma^2_t} \langle \mathbb{E}_{f \sim \nu_t(\cdot \mid g)}[f], k \rangle \\
        &= -\frac{1}{\sigma^2_t} \langle g, k \rangle +  \frac{t}{\sigma^2_t} \langle \hat{g}_{1|t}(g), k \rangle \\
        &= - \frac{1}{\sigma^2_t} \langle g - t\hat{g}_{1|t}(g), k \rangle,
    \end{align*}
    for $\mu_t$-a.e. $g$.
\end{proof}

\begin{lemma}[]
    \label{lemma_8}
    Let $\mathcal{H}:= C_0^{1/2}(\mathcal{F})$ be the Cameron--Martin space of $\mathcal{N}(0, C_0)$, and let $(e_i)_{i\geq 1}$ be an orthonormal eigenbasis of $C_0$, with $C_0 e_i = \lambda_i e_i$. For $u \in \mathcal{H}$, define
    \begin{equation*}
        S^u_n(g):=\sum_{i=1}^{n} \lambda_i^{-1} \langle u, e_i \rangle \langle g, e_i \rangle,
    \end{equation*}
    and $\mathcal{D}_u:= \{g \in \mathcal{F}: (S^u_n(g))_{n\geq 1}  \text{ converges}\}$. For $g \in \mathcal{D}_u$, define $\hat{u}(g):= \lim_{n \to \infty} S^u_n(g)$, and set $\hat{u}(g) = 0$ for $g \notin \mathcal{D}_u$. Then,
    \begin{enumerate}
        \item $\mathcal{D}:= \{(u,g) \in \mathcal{H} \times \mathcal{F} : g \in \mathcal{D}_u\}$ is Borel and $(u,g) \mapsto \hat{u}(g)$ is jointly measurable.
        \item For every $u \in \mathcal{H}$, $\rho_t(\mathcal{D}_u) = 1$.
        \item For every $u \in \mathcal{H}, g\in \mathcal{D}_u, k \in \mathcal{F}$ and $s \in \mathbb{R}$, 
        \[
        g+sC_0k \in \mathcal{D}_u, \quad \hat{u}(g+sC_0k) = \hat{u}(g) + s \langle u,k \rangle.
        \]
    \end{enumerate}
\end{lemma}
\begin{proof}
    For fixed $n$, the map $(u, g) \mapsto \lambda_i^{-1} \langle u,e_i\rangle \langle g,e_i\rangle$ is jointly continuous since it is a finite sum of continuous linear functionals. On the other hand, in $\mathbb{R}$, $(S^u_n(g))_{n\geq 1}$ converges if and only if $(S^u_n(g))_{n\geq 1}$ is Cauchy. By definition, for $g \in \mathcal{D}_u$,
    \begin{equation*}
        \mathcal{D} = \bigcap_{r\in\mathbb{N}} \bigcup_{N\in \mathbb{N}} \bigcap_{n,m \geq N} \left\{(u,g) \in \mathcal{H} \times \mathcal{F} : |S^u_n(g) - S^u_m(g)| < \frac{1}{r}\right\}.
    \end{equation*}
    Hence, $\mathcal{D} \in \mathcal{B}(\mathcal{H} \times \mathcal{F})$. Furthermore, $\mathcal{D}_u = \{g\in\mathcal{F}: (u,g) \in \mathcal{D}\} \in \mathcal{B}(\mathcal{F})$. Since each $S^u_n$ is Borel and $\mathcal{D}$ is Borel, the function $\hat{u}(g) = \mathbbm{1}_{D} \lim_{n\to \infty} S^u_n(g)$ is jointly Borel.

    For the second statement, let $G \sim \rho_t = \mathcal{N}(0, \sigma^2_tC_0)$. Since $\rho_t$ is a centered Gaussian measure, each coordinate $\langle G, e_i\rangle$ is a centered Gaussian random variable. Moreover,
    \begin{equation*}
        \operatorname{Var}(\langle G, e_i\rangle) = \mathbb{E}[\langle G, e_i\rangle^2] = \langle \sigma^2_t C_0 e_i, e_i \rangle = \sigma^2_t \lambda_i.
    \end{equation*}
    Consider the random variables $X_i := \lambda_i^{-1} \langle u, e_i \rangle \langle G, e_i \rangle$. Since $G$ is Gaussian, the vector $(X_1, \dots, X_n)$ is jointly Gaussian and for $i \neq j$,
    \begin{equation*}
        \operatorname{Cov}(X_i, X_j) = \mathbb{E}[\langle G, e_i \rangle \langle G, e_j \rangle] = \langle \sigma^2_t C_0 e_i, e_j \rangle = \sigma^2_t \lambda_i \langle e_i, e_j \rangle = 0.
    \end{equation*}
    Thus, $X_i$ are independent, centered and satisfy, for $u \in \mathcal{H}$,
    \begin{equation*}
        \sum_{i=1}^{\infty} \operatorname{Var}(X_i) = \sigma^2_t \sum_{i=1}^{\infty} \lambda^{-1}_i \langle u, e_i\rangle^2 = \sigma^2_t \|u\|^2_{\mathcal{H}} < \infty.
    \end{equation*}
    Therefore, by Kolmogorov's two-series theorem, $\sum_{i=1}^{\infty} X_i$ converges almost surely, proving that $\rho_t(\mathcal{D}_u) = 1$.

    Finally, for $h = C_0k$,
    \begin{align*}
        S^u_n(g + sh) &= S^u_n(g) + s\sum_{i=1}^{n} \lambda^{-1}_i \langle u, e_i \rangle \langle C_0k, e_i\rangle \\
        &= S^u_n(g) + s\sum_{i=1}^{n}\langle u, e_i \rangle \langle k, e_i\rangle. 
    \end{align*}
    Since $u, k \in \mathcal{F}$, Parseval's identity gives $\sum_{i = 1}^{\infty} \langle u,e_i \rangle \langle k, e_i \rangle = \langle u,k \rangle$. Hence, for $g \in \mathcal{D}_u$,
    \begin{equation*}
        S^u_n(g+sC_0k) \longrightarrow \hat{u}(g) + s\langle u,k \rangle.
    \end{equation*}
    Therefore, $g + sC_0k \in \mathcal{D}_u$ and $\hat{u}(g+sC_0k) = \hat{u}(g) + s\langle u,k \rangle$.
\end{proof}

\begin{lemma}[]
    \label{lemma_9}
    For $t\in(0,1]$ consider $\rho_t := \mathcal{N}(0, \sigma^2_t C_0)$. Denote by $\mathcal{H} := \mathcal{H}(C_0)$ the Cameron--Martin space of $\mathcal{N}(0, C_0)$. Assume that $\nu(\mathcal{H}) = 1$ and for every $c\geq 0, \int_{\mathcal{F}} e^{c\|f\|} \, \dd \nu(f) < \infty$. Fix $t \in (0, 1]$, for $f \in \mathcal{H}$ and $g \in \mathcal{D}_f$, define
    \begin{equation}
        \Psi_f(g) := \exp\left(\frac{t}{\sigma^2_t}\hat{f}(g) - \frac{t^2}{2\sigma^2_t} \|f\|^2_{\mathcal{H}} \right),
    \end{equation}
    and set $\Psi_f(g) = 0$ otherwise. For $c \geq 0$, define
    \begin{equation}
        I_c(g) := \int_{\mathcal{F}} \Psi_f(g) e^{c\|f\|} \, \dd \nu(f),
    \end{equation}
    and $\mathcal{G}_t := \{g \in \mathcal{F}: 0 < I_c(g) < \infty, \forall c\geq0 \}$. Then,
    \begin{enumerate}
        \item $\mathcal{G}_t \in \mathcal{B}(\mathcal{F})$ and $\rho_t(\mathcal{G}_t) = \mu_t(\mathcal{G}_t) = 1$. Moreover, $\mathcal{G}_t + C_0(\mathcal{F}) = \mathcal{G}_t$. \\
        \item For every $f \in \mathcal{H}, \mu^f_t \sim \rho_t$, $\frac{\dd \mu^f_t}{\dd \rho_t}(g) = \Psi_f(g) $ for $\rho_t$-a.e. $g$. Furthermore, $\mu_t \sim \rho_t$, $\frac{\dd \mu_t}{\dd \rho_t}(g) = I_0(g)$ for $\rho_t$-a.e. $g$. Consequently, the function $$r_t(f,g):= \mathbbm{1}_{\mathcal{G}_t} (g)\frac{\Psi_f(g)}{I_0(g)},$$
        defines a jointly Borel measurable version of $\frac{\dd \mu^f_t}{\dd \mu_t}$ for $\nu$-a.e. $f$ and for every $f \in \mathcal{H}$. \\
        \item For every $c \geq 0, \mathbb{E}_{f \sim \nu_t(\cdot | g)}[e^{c\|f\|}] = \frac{I_c(g)}{I_0(g)} < \infty$. \\
        \item For every $g \in \mathcal{G}_t, k \in \mathcal{F}, s \in \mathbb{R}$ and $f \in \mathcal{H}$,
        \begin{equation}
            \Psi_f(g + sC_0k) = \Psi_f(g) e^{a_f s},
        \end{equation}
        where $a_f:= \frac{t}{\sigma^2_t}\langle f, k \rangle$, and $g + sC_0k \in \mathcal{G}_t$. Consequently,
        \begin{equation}
            I_0(g+sC_0k) = \int_{\mathcal{F}} \Psi_f(g) e^{a_f s} \, \dd \nu(f)
        \end{equation}
    \end{enumerate}
\end{lemma}
\begin{proof}
    By Lemma~\ref{lemma_8} (1), the map $(f, g) \mapsto \Psi_f(g)$ is jointly Borel measurable. Hence, by Tonelli's theorem, $I_c$ is Borel measurable for every $c\geq 0$. Fix $c\geq0$ and $f \in \mathcal{H}$. Cameron--Martin theorem gives
    \begin{equation}
        \int_{\mathcal{F}} \Psi_f(g) \, \dd \rho_t(g) = 1.
    \end{equation}
    Moreover, since $\nu(\mathcal{H}) = 1$ it follows that
    \begin{align*}
        \int_{\mathcal{F}} I_c(g) \, \dd \rho_t(g) &=  \int_{\mathcal{F}} \int_{\mathcal{F}} \Psi_f(g) e^{c\|f\|} \, \dd \nu(f) \, \dd \rho_t(g) \\
        &= \int_{\mathcal{F}} e^{c\|f\|} \left(\int_{\mathcal{F}} \Psi_f(g)   \, \dd \rho_t(g) \right) \, \dd \nu(f)\\
        &=  \int_{\mathcal{F}} e^{c\|f\|} \, \dd \nu(f) < \infty.
    \end{align*}
    Then, $I_c(g) < \infty$ for $\rho_t$-a.e. $g$. Since $I_c$ is Borel measurable and nondecreasing, $\mathcal{G}_t$ can be written as
    \begin{equation*}
        \mathcal{G}_t = \{I_0 >0\} \cap \bigcap_{n=1}^{\infty} \{I_n < \infty\}.
    \end{equation*}
    Thus, $\mathcal{G}_t \in \mathcal{B}(\mathcal{F})$.
    
    By Lemma~\ref{lemma_8} (2), for every fixed $f \in \mathcal{H}, \rho_t(\mathcal{D}_f) = 1$, i.e., $\rho_t(\mathcal{D}_f^c) = 0$. Furthermore, Lemma~\ref{lemma_8} (1) asserts that
    \begin{equation*}
        \mathcal{D} = \{(f,g) \in \mathcal{H} \times \mathcal{F}: g \in \mathcal{D}_f\}
    \end{equation*}
    is Borel measurable. Define, $E:= \mathcal{D}^c$, which is also Borel measurable. The definition of the product measure gives
    \begin{equation*}
        (\nu \otimes \rho_t) (E) = \int_{\mathcal{F}} \rho_t(\{g \in \mathcal{F}: (f,g) \in E\}) \, \dd \nu(f) = \int_{\mathcal{F}} \rho_t(\mathcal{D}^c_f) \, \dd \nu(f) = 0.
    \end{equation*}
    Then, 
    \begin{equation*}
        0 = (\nu \otimes \rho_t) (E) = \int_{\mathcal{F}} \nu(\{f \in \mathcal{H}: g \notin \mathcal{D}_f\}) \, \dd \rho_t(g),
    \end{equation*}
    therefore, $\nu(\{f \in \mathcal{H}: g \notin \mathcal{D}_f\}) = 0$ for $\rho_t$-a.e. $g$. This means that for $\rho_t$-a.e. $g$, $g \in \mathcal{D}_f$ for $\nu$-a.e. $f$, where by definition $\Psi_f(g) >0$. Since $\nu$ is a probability measure,
    \begin{equation*}
        I_0(g) = \int_{\mathcal{F}} \Psi_f(g) \, \dd \nu(f) > 0.
    \end{equation*}
    Consider the sets 
    \begin{equation}
        N_1 := \bigcup_{n=1}^{\infty} \{g \in \mathcal{F}: I_n(g) = \infty\} \text{ and } N_2 := \{g \in \mathcal{F}: I_0(g) = 0\}.
    \end{equation} 
    By the previous results we have that $\rho_t(N_1) \leq \sum_{n=1}^{\infty}\rho_t(\{I_n = \infty\}) = 0$ and $\rho_t(N_2) = 0$. Therefore, if $g \notin N_1 \cup N_2$, $0 < I_0(g) \leq I_c(g) < \infty$ for every $n \in \mathbb{N}$. Let $c\geq 0$ and choose $n \in \mathbb{N}$ such that $n \geq c$. As $c \mapsto I_c$ is increasing, $I_c(g) \leq I_n(g) < \infty, \text{ and } I_c(g) \geq I_0(g) > 0$.
    Thus, $0 < I_c(g) < \infty$ for every $c\geq0$ and then $g \in \mathcal{G}_t$. Moreover, $\mathcal{G}_t^c \subset N_1 \cup N_2$ and $\rho_t(\mathcal{G}_t^c) \leq \rho_t(N_1) + \rho_t(N_2) = 0$, concluding that $\rho_t(\mathcal{G}_t) = 1.$

    Since $f \in \mathcal{H}$, the Cameron--Martin theorem gives $\mu^f_t \sim \rho_t$ with 
    \begin{equation*}
        \frac{\dd \mu^f_t}{\dd \rho_t}(g)= \exp\left(\frac{t}{\sigma^2_t}\hat{f}(g) - \frac{t^2}{2\sigma^2_t} \|f\|^2_{\mathcal{H}} \right) = \Psi_f(g) \quad \text{ for } \rho_t\text{-a.e. } g.
    \end{equation*}
    Now, for $A \in \mathcal{B}(\mathcal{F})$,
    \begin{align*}
        \mu_t(A) &= \int_{\mathcal{F}} \mu^f_t(A) \, \dd \nu(f) \\
        &= \int_{\mathcal{F}} \left(\int_{A} \Psi_f(g) \, \dd \rho_t(g)\right) \, \dd \nu(f) \\ 
        &= \int_{A} \left(\int_{\mathcal{F}} \Psi_f(g) \, \dd \nu(f) \right)  \, \dd \rho_t(g) \\ 
        &= \int_{A} I_0(g)  \, \dd \rho_t(g).
    \end{align*}
    Thus, $\frac{\dd \mu_t}{\dd \rho_t} = I_0$. Since $I_0(g) > 0$ for $\rho_t$-a.e., we obtain $\mu_t \sim \rho_t$. For $g \in \mathcal{G}_t, I_0(g)>0$ and $\frac{\Psi_f(g)}{I_0(g)}$ is well defined. Therefore, the function $r_t(f,g):=\mathbbm{1}_{\mathcal{G}_t} (g)\frac{\Psi_f(g)}{I_0(g)}$ is jointly Borel measurable by the measurability of $\mathcal{G}_t$ and the joint measurability of  $\Psi_f$ and $I_0$. Moreover, for every $A \in \mathcal{B}(\mathcal{F})$,
    \begin{equation*}
        \int_{A} r_t(f,g) \, \dd \mu_t(g) = \int_{A} \frac{\Psi_f(g)}{I_0(g)} I_0(g) \, \dd \rho_t(g) = \int_{A} \Psi_f(g) \, \dd \rho_t(g) = \mu^f_t(A),
    \end{equation*}
    hence $r_t$ is a version of $\frac{\dd \mu^f_t}{\dd \mu_t}$.

    Now, by definition the probability measure $\nu_t(\cdot | g)$ can be written in terms of $r_t$ as $\nu_t(df|g) = r_t(f,g) \, \dd\nu(f)$. Furthermore,
    \begin{align*}
        \mathbb{E}_{f \sim \nu_t(\cdot | g)}[e^{c \|f\|}] &= \int_{\mathcal{F}} e^{c\|f\|} r_t(f,g) \, \dd \nu(f) \\
        &= \frac{1}{I_0(g)} \int_{\mathcal{F}} \Psi_f(g) e^{c\|f\|} \, \dd \nu(f) \\
        &= \frac{I_c(g)}{I_0(g)} < \infty.
    \end{align*}

    For the last statement, let $h = C_0k$. By Lemma~\ref{lemma_8} (3), $\hat{f}(g + sC_0k) = \hat{f}(g) + s\langle f,k \rangle$ for $g \in \mathcal{D}_f$. Hence, defining $a_f:= \frac{t}{\sigma^2_t} \langle f,k \rangle$, we obtain
    \begin{equation*}
        \Psi_f(g + sC_0k) = \Psi_f(g) \exp{\left(\frac{st}{\sigma^2_t} \langle f, k \rangle\right)} = \Psi_f(g) e^{a_f s}.
    \end{equation*}
    Setting $\alpha := \frac{t\|k\|}{\sigma^2_t}$, $|a_f| \leq \frac{t \|k\|}{\sigma^2_t} \|f\| = \alpha \|f\|$. Therefore, for every $c\geq 0$,
    \begin{align*}
        I_c(g + sC_0k) &= \int_{F} \Psi_f(g) e^{a_f s} e^{c \|f\|} \, \dd \nu(f) \\
        &\leq \int_{F} \Psi_f(g) e^{(c + \alpha |s|)\|f\|} \, \dd \nu(f) \\
        &= I_{c + \alpha |s|}(g) < \infty.
    \end{align*}
    Applying Lemma~\ref{lemma_8} (3) with $s$ and $-s$ gives $g \in \mathcal{D}_f \iff g+sC_0k \in \mathcal{D}_f$ for every $f \in \mathcal{H}$. Hence, the identity $\Psi_f(g + sC_0k) = \Psi_f(g) e^{a_f s}$ holds for all $f \in \mathcal{H}$, and since $e^{a_f s} >0$, the functions $f \mapsto \Psi_f(g + sC_0k)$ and $f \mapsto \Psi_f(g)$ have the same zero set. As $I_0(g)>0$, $$\nu(Q) := \nu(\{f \in \mathcal{H}: \Psi_f(g)>0\}) > 0,$$ and therefore 
    \begin{equation*}
        I_0(g + sC_0k) = \int_{\mathcal{F}} \Psi_f(g)e^{a_f s} \, \dd \nu(f) \geq \int_{Q} \Psi_f(g)e^{a_f s} \, \dd \nu(f)>0.    
    \end{equation*}
    Thus,
    \begin{equation*}
        g + sC_0k \in \mathcal{G}_t.
    \end{equation*}
    Finally,
    \begin{equation*}
        I_0(g + sC_0k) = \int_{\mathcal{F}} \Psi_f(g) e^{a_f s} \, \dd \nu(f).
    \end{equation*}
\end{proof}

\begin{lemma}[Directional derivative of $\dd \mu^f_t / \dd \mu_t$]
    \label{lemma_10}
    Fix $t \in (0, 1]$. Let $g \in \mathcal{G}_t, k \in \mathcal{F}$ and $h = C_0 k$. Then, for $\nu$-a.e. $f \in \mathcal{F}$, the directional derivative $D_h \frac{\dd \mu^f_t}{\dd \mu_t}(g)$ exists and 
    \begin{equation}
        \label{eq:D_h dmuf_t/dmu_t_1}
        D_h \frac{\dd \mu^f_t}{\dd \mu_t}(g) = \frac{t}{\sigma^2_t} \frac{\dd \mu^f_t}{\dd \mu_t}(g) \langle  f - \hat{g}_{1|t}(g), k\rangle.
    \end{equation}
    Equivalently,
    \begin{equation}
        \label{eq:D_h dmuf_t/dmu_t_2}
        D_h \frac{\dd \mu^f_t}{\dd \mu_t}(g) =  \frac{\dd \mu^f_t}{\dd \mu_t}(g) \left(\beta^f_h(g) - \beta^{\mu_t}_h(g)\right).
    \end{equation}
\end{lemma}
\begin{proof}
    Set $a_f := \frac{t}{\sigma^2_t} \langle f,k \rangle$. Lemma~\ref{lemma_9} provides two useful results. First, the Radon--Nikodym derivative can be written as
    \begin{equation*}
        \frac{\dd \mu^f_t}{\dd \mu_t}(g) = \frac{\Psi_f(g)}{I_0(g)}.
    \end{equation*}
    Second, $\Psi_f$ satisfies the translation identity,
    \begin{equation*}
        \Psi_f(g + sh) = \Psi_f(g) e^{a_f s}.
    \end{equation*}    
    Then, defining $N_g(s):= \int_{\mathcal{F}} \Psi_{f'}(g) e^{a_{f'} s} \, \dd \nu(f')$, we obtain
    \begin{equation*}
        \frac{\dd \mu^f_t}{\dd \mu_t}(g + sh) = \frac{\Psi_f(g + sh)}{I_0(g + sh)} =\frac{\Psi_f(g) e^{a_f s}}{N_g(s)}.
    \end{equation*}
    Since $h = C_0 k$ and $\mathcal{G}_t + C_0(\mathcal{F}) = \mathcal{G}_t$, the previous expression is well defined over the line $g + \mathbb{R}h$.

    The next step is to show that 
    \begin{equation}
        N'_g(0) = \int_{\mathcal{F}} a_f \Psi_f(g) \, \dd \nu(f). 
    \end{equation}
    By definition,
    \begin{align*}
        N'_g(0) &= \lim_{s\to0} \frac{N_g(s) - N_g(0)}{s} \\
        &= \lim_{s\to0} \frac{1}{s} \left( \int_{\mathcal{F}} \Psi_{f'}(g) e^{a_{f'} s} \, \dd \nu(f') - \int_{\mathcal{F}} \Psi_{f'}(g) \, \dd \nu(f') \right) \\
        &= \lim_{s\to0} \int_{\mathcal{F}} \Psi_{f'}(g) \frac{e^{a_{f'} s} - 1}{s} \, \dd \nu(f') \\
        &= \int_{\mathcal{F}} \Psi_{f'}(g) \lim_{s\to0} \frac{e^{a_{f'} s} - 1}{s} \, \dd \nu(f') \\
        &= \int_{\mathcal{F}} a_{f'} \Psi_{f'}(g) \, \dd \nu(f').
    \end{align*}
    The interchange between the limit and the integral is justified by the dominated convergence theorem. Indeed, set $\alpha := \frac{t \|k\|}{\sigma^2_t}$. The Cauchy-Schwarz inequality gives
    \begin{equation*}
        |a_f| = \frac{t}{\sigma^2_t} |\langle f, k \rangle| \leq \alpha \|f\|.
    \end{equation*}
    Consider $0 < |s| \leq 1$. By the mean value theorem,
    \begin{equation*}
        \left|\frac{e^{a_f s} - 1}{s}\right| \leq |a_f| e^{|a_f s|}.
    \end{equation*}
    Since $|s| \leq 1$, $|a_f s| \leq |a_f| \leq \alpha \|f\|$, hence
    \begin{equation*}
        \left|\frac{e^{a_f s} - 1}{s}\right| \leq \alpha \|f\| e^{\alpha \|f\|} \leq \alpha e^{(\alpha + 1) \|f\|},
    \end{equation*}
    where the last inequality follows from the fact that $x \leq e^x$ for every $x \in \mathbb{R}$. Thus,
    \begin{equation*}
        \left|\Psi_f(g)\frac{e^{a_f s} - 1}{s}\right| \leq \alpha \Psi_f(g)e^{(\alpha + 1) \|f\|},
    \end{equation*}
    and since $g \in \mathcal{G}_t$
    \begin{equation*}
        \int_{\mathcal{F}} \Psi_f(g) e^{(\alpha + 1) \|f\|} \, \dd \nu(f) < \infty.
    \end{equation*}
    Moreover,  $N_g(0) = \int_{\mathcal{F}} \Psi_f(g) \, \dd \nu(f) = I_0(g) > 0$. Then, the definition of directional derivative gives
    \begin{align*}
        D_h \frac{\dd \mu^f_t}{\dd \mu_t}(g) &= \frac{d}{ds} \left(\frac{\Psi_f(g) e^{a_fs}}{N_g(s)} \right)\bigg\rvert_{s = 0} \\
        &= \frac{a_f\Psi_f(g) N_g(0) - \Psi_f(g) N'_g(0)}{N_g(0)^2} \\
        &= \frac{\Psi_f(g)}{N_g(0)}\left(a_f - \frac{N'_g(0)}{N_g(0)}\right) \\
        &= \frac{\Psi_f(g)}{I_0(g)}\left(a_f - \frac{N'_g(0)}{N_g(0)}\right) \\
        &= \frac{\dd \mu^f_t}{\dd \mu_t}(g)\left(a_f - \frac{N'_g(0)}{N_g(0)}\right).
    \end{align*}
    Furthermore,
    \begin{equation*}
        \frac{N'_g(0)}{N_g(0)} = \int_{\mathcal{F}} a_f \frac{\Psi_f(g)}{I_0(g)} \, \dd \nu(f) = \int_{\mathcal{F}} a_f \frac{\dd \mu^f_t}{\dd \mu_t}(g) \, \dd \nu(f) = \mathbb{E}_{f \sim \nu_t(\cdot \mid g)}[a_f].
    \end{equation*}
    Replacing $a_f = \frac{t}{\sigma^2_t} \langle f, k \rangle$,
    \begin{equation*}
        \frac{N'_g(0)}{N_g(0)} = \mathbb{E}_{f \sim \nu_t(\cdot \mid g)}[a_f] = \frac{t}{\sigma^2_t} \mathbb{E}_{f \sim \nu_t(\cdot \mid g)}[\langle f, k \rangle] = \frac{t}{\sigma^2_t} \langle \hat{g}_{1|t}(g), k\rangle.
    \end{equation*}
    Finally, we conclude that
    \begin{equation*}
        D_h \frac{\dd \mu^f_t}{\dd \mu_t}(g) = \frac{t}{\sigma^2_t} \frac{\dd \mu^f_t}{\dd \mu_t}(g) \langle f - \hat{g}_{1|t}(g), k \rangle.
    \end{equation*}
    Equation \ref{eq:D_h dmuf_t/dmu_t_2} follows by replacing the logarithmic derivative expressions from Lemmas \ref{lemma_6} and \ref{lemma_7}.
\end{proof}

\begin{lemma}[Differentiation of the posterior mean]
    \label{lemma_11}
    Let $g \in \mathcal{G}_t, k \in \mathcal{F}$ and $h = C_0 k$ . Then , $\hat{g}_{1|t}(g)$ is differentiable along $h$, and
    \begin{equation}
    \label{eq:D_h g_1}
        D_h \hat{g}_{1|t}(g) = \int_{\mathcal{F}} f D_h \frac{\dd \mu^f_t}{\dd \mu_t}(g) \, \dd \nu(f) = \operatorname{Cov}_{f \sim \nu_t(\cdot \mid g)}(f, \beta^f_h(g)).
    \end{equation}
\end{lemma}
\begin{proof}
    By definition, the directional derivative of $\hat{g}_{1|t}(g)$ is given by
    \begin{equation*}
        D_h \hat{g}_{1|t}(g) = \lim_{s\to0} \frac{\hat{g}_{1|t}(g+sh) - \hat{g}_{1|t}(g)}{s} = \lim_{s\to0} \int_{\mathcal{F}} f \left(\frac{\frac{\dd \mu^f_t}{\dd \mu_t}(g+sh) - \frac{\dd \mu^f_t}{\dd \mu_t}(g)}{s}\right) \, \dd \nu(f)
    \end{equation*}
    At this point, we would like to use the dominated convergence theorem to conclude the first equality  of \ref{eq:D_h g_1},
    \begin{equation*}
        D_h \hat{g}_{1|t}(g) = \int_{\mathcal{F}} f \left(  \lim_{s\to0}\frac{\frac{\dd \mu^f_t}{\dd \mu_t}(g+sh) - \frac{\dd \mu^f_t}{\dd \mu_t}(g)}{s}\right) \, \dd \nu(f) = \int_{\mathcal{F}} f D_h \frac{\dd \mu^f_t}{\dd \mu_t}(g)  \, \dd \nu(f).
    \end{equation*}
    To this end, by the mean value theorem, we obtain 
    \begin{equation*}
        \left|\frac{\frac{\dd \mu^f_t}{\dd \mu_t}(g +sh) - \frac{\dd \mu^f_t}{\dd \mu_t}(g)}{s}\right| \leq \sup_{|u|\leq 1} \left|\frac{d}{du} \frac{\dd \mu^f_t}{\dd \mu_t}(g+uh)\right|
    \end{equation*}
    Then, by an analogous procedure as in Lemma~\ref{lemma_9}, the integrand can be bounded by
    \begin{align*}
        \left|f \frac{\frac{\dd \mu^f_t}{\dd \mu_t}(g +sh) - \frac{\dd \mu^f_t}{\dd \mu_t}(g)}{s}\right| &\leq \|f\| \sup_{|u|\leq 1} \left|\frac{d}{du} \frac{\dd \mu^f_t}{\dd \mu_t}(g+uh)\right| \\
        &\leq \|f\| \sup_{|u|\leq 1} \left|\frac{\dd \mu^f_t}{\dd \mu_t}(g +uh) \left(a_f - \frac{N_g'(u)}{N_g(u)}\right)\right| \\
        &\leq \|f\| \sup_{|u|\leq 1} \frac{\dd \mu^f_t}{\dd \mu_t}(g +uh) \left(|a_f| + \left|\frac{N_g'(u)}{N_g(u)}\right| \right),
    \end{align*}
    where $a_f = \frac{t}{\sigma^2_t}\langle f,k\rangle$. Defining $\alpha := \frac{t \|k\|}{\sigma^2_t}, |a_f| \leq \alpha \|f\|$.
    Furthermore, since
    \begin{equation*}
        \frac{\dd \mu^f_t}{\dd \mu_t}(g +uh) = \frac{\Psi_f(g) e^{a_f u}}{N_g(u)},
    \end{equation*}
    and $g + uh \in \mathcal{G}_t$, for every $u \in [-1,1]$, we have $N_g(u) = I_0(g +uh) >0$. Moreover, $N_g$ is continuous on $[-1,1]$ by dominated convergence. Hence,
    \begin{equation*}
        m:= \inf_{|u| \leq 1} N_g(u) > 0.
    \end{equation*}
    By the same dominated convergence argument it is possible to prove that $N'_g$ is continuous on $[-1,1]$, thus, 
    \begin{equation*}
        C_g := \sup_{|u|\leq 1} \left|\frac{N'_g(u)}{N_g(u)}\right| < \infty.
    \end{equation*}
    Then, since $0 < |s| \leq 1$,
    \begin{equation*}
        \frac{\dd \mu^f_t}{\dd \mu_t}(g +sh) = \frac{\Psi_f(g) e^{a_f s}}{N_g(s)} \leq \frac{\Psi_f(g) e^{a_f s}}{m} \leq \frac{\Psi_f(g) e^{\alpha\|f\|}}{m}. 
    \end{equation*}
    In consequence,
    \begin{equation*}
         \left\|f \frac{\frac{\dd \mu^f_t}{\dd \mu_t}(g +sh) - \frac{\dd \mu^f_t}{\dd \mu_t}(g)}{s}\right\| \leq \frac{\|f\| \Psi_f(g)}{m}e^{\alpha \|f\|}(\alpha \|f\| + C_g).
    \end{equation*}
    Furthermore, using that $\|f\| \leq e^{\|f\|}$, there exists a constant $\tilde{C}>0$ independent of $s$ and $f$ such that
    \begin{equation*}
        \frac{\|f\| \Psi_f(g)}{m}e^{\alpha \|f\|}(\alpha \|f\| + C_g) \leq \tilde{C} \Psi_f(g) e^{(\alpha + 2)\|f\|}
    \end{equation*}
    Define $G(f):=\tilde{C} \Psi_f(g) e^{(\alpha + 2)\|f\|}$. Since $g \in \mathcal{G}_t$,
    \begin{equation*}
        \int_{\mathcal{F}}\Psi_f(g) e^{(\alpha + 2)\|f\|}\, \dd \nu(f) < \infty.
    \end{equation*}
    Hence, $G \in L^1(\nu)$ and the interchange between limit and integral is justified. Substituting expression \ref{eq:D_h dmuf_t/dmu_t_1} and the definition of $\hat{g}_{1|t}(g)$,
    \begin{align*}
        D_h \hat{g}_{1|t}(g) &= \frac{t}{\sigma^2_t} \int_{\mathcal{F}} f  \frac{\dd \mu^f_t}{\dd \mu_t}(g) \langle  f - \hat{g}_{1|t}(g), k\rangle \, \dd \nu(f) \\
        &= \frac{t}{\sigma^2_t}\mathbb{E}_{f\sim\nu_t(\cdot\mid g)}[f\langle f - \hat{g}_{1|t}(g), k \rangle] \\
        &= \frac{t}{\sigma^2_t}\mathbb{E}_{f\sim\nu_t(\cdot\mid g)}[(f-\hat{g}_{1|t}(g))\langle f - \hat{g}_{1|t}(g), k \rangle + \hat{g}_{1|t}(g)\langle f - \hat{g}_{1|t}(g), k \rangle] \\
        &= \frac{t}{\sigma^2_t}\mathbb{E}_{f\sim\nu_t(\cdot\mid g)}[(f-\hat{g}_{1|t}(g))\langle f - \hat{g}_{1|t}(g), k \rangle] . 
    \end{align*}
    Finally, to show that it coincides with $\operatorname{Cov}_{f\sim \nu_t(\cdot \mid g)}(f, \beta^f_h(g))$, by \ref{eq:log_der_muf_t},
    \begin{align*}
        \operatorname{Cov}_{f\sim \nu_t(\cdot \mid g)}(f, \beta^f_h(g)) &= \operatorname{Cov}_{f\sim \nu_t(\cdot \mid g)}\left(f, -\frac{1}{\sigma^2_t}\langle g, k \rangle + \frac{t}{\sigma^2_t}\langle f, k \rangle\right) \\
        &= \operatorname{Cov}_{f\sim \nu_t(\cdot \mid g)}\left(f, \frac{t}{\sigma^2_t}\langle f, k \rangle\right) \\
        &= \frac{t}{\sigma^2_t}\mathbb{E}_{f\sim\nu_t(\cdot\mid g)}[(f-\hat{g}_{1|t}(g))\langle f - \hat{g}_{1|t}(g), k \rangle],
    \end{align*}
    concluding the last equality of \ref{eq:D_h g_1}.
\end{proof}

\begin{lemma}[Jacobian Trick for FFM]
    \label{lemma_12}
    For $g \in \mathcal{G}_t, t \in (0,1]$ and $k \in \mathcal{F}$ the Gâteaux derivative of $\hat{g}_{1|t}(g)$ in the direction $h = C_0 k$ of the Cameron--Martin space satisfies
    \begin{equation}
        D_{h} \hat{g}_{1|t}(g) = \frac{t}{(\sigma_t)^2} \Sigma_{1|t}(g)[k].
    \end{equation}
    In particular, if $\hat{g}_{1|t}(g)$ is Fr\'echet differentiable at $g$, then
    \begin{equation}
        \Sigma_{1|t}(g) = \frac{(\sigma_t)^2}{t} D \hat{g}_{1|t}(g) C_0.
    \end{equation}
\end{lemma}
\begin{proof}
    By Lemma~\ref{lemma_11} 
    \begin{equation*}
        D_{h} \hat{g}_{1|t}(g) = \operatorname{Cov}_{\nu_t(\cdot \mid g)}(f, \beta^f_{h}(g)).
    \end{equation*}
    Replacing the expression for $\beta^f_{h}(g)$ of Lemma \ref{lemma_6} 
    \begin{equation*}
        D_{h}\hat g_{1|t}(g) = -\frac{1}{\sigma_t^2}\operatorname{Cov}_{f \sim \nu_t(\cdot \mid g)}\left(f,\langle g-tf,k\rangle\right).
    \end{equation*}
    As $g$ is fixed when taking the conditional covariance
    \begin{equation*}
        \operatorname{Cov}_{f \sim \nu_t(\cdot \mid g)}\left(f,\langle g,k\rangle\right) = 0.
    \end{equation*}
    Then,
    \begin{equation*}
        D_{h}\hat{g}_{1|t}(g) = \frac{t}{\sigma_t^2}\operatorname{Cov}_{f \sim \nu_t(\cdot \mid g)}\left(f,\langle f,k\rangle\right).
    \end{equation*}
    By definition of $\Sigma_{1|t}$, 
    \begin{equation*}
        \operatorname{Cov}_{f \sim \nu_t(\cdot \mid g)}\left(f,\langle f,k\rangle\right)=\Sigma_{1|t}(g)[k].
    \end{equation*}
    Thus, 
    \[
    D_{h}\hat g_{1|t}(g)=\frac{t}{\sigma_t^2}\Sigma_{1|t}(g)[k],
    \]
    for every $k\in \mathcal{F}$. Now, if $\hat g_{1|t}$ is Fr\'echet differentiable, then 
    \begin{equation*}
        D_{h}\hat g_{1|t}(g)= D\hat g_{1|t}(g)[h] = D\hat g_{1|t}(g)[C_0k].
    \end{equation*}
    Hence, 
    \begin{equation*}
        D\hat g_{1|t}(g)[C_0k]=\frac{t}{\sigma_t^2}\Sigma_{1|t}(g)[k].
    \end{equation*}
    Since this holds for every $k\in \mathcal{F}$, 
    \begin{equation*}
        D\hat g_{1|t}(g)C_0=\frac{t}{\sigma_t^2}\Sigma_{1|t}(g).
    \end{equation*}
    Finally, 
    \begin{equation*}
        \Sigma_{1|t}(g)=\frac{\sigma_t^2}{t}D\hat g_{1|t}(g)C_0.
    \end{equation*}
\end{proof}

\begin{theorem}[Infinite-dimensional covariance-based guidance]
    \label{thm:inf_dim_cov_guidance}
     Let $g \in \mathcal{G}_t$, suppose that $J$ is Fr\'echet differentiable at $\hat{g}_{1|t}(g)$ and $\hat{g}_{1|t}(g)$ is Fr\'echet differentiable at $g$. Then,
    \begin{equation}
        \gamma^{\text{cov-G}}_t (g) = - \frac{\sigma_t}{t}\Big( \sigma_t D v_t(g) + (1 - \sigma_{\min}) I \Big) C_0 [\nabla J(\hat{g}_{1|t}(g))].
    \end{equation}
\end{theorem}
\begin{proof}
    Recall that $\gamma^{\text{cov}}_t (g) = -\frac{1}{\sigma_t}  \Sigma_{1|t}(g)[\nabla J (\hat{g}_{1|t}(g))]$. Substituting the expression for $\Sigma_{1|t}$ of Lemma~\ref{lemma_12}, the localized guidance term can be written as
    \begin{equation*}
        \gamma^{\text{cov-G}}_t (g) = - \frac{\sigma_t}{t} D \hat{g}_{1|t}(g) C_0 [\nabla J (\hat{g}_{1|t}(g))].
    \end{equation*}
 By \ref{hat_g_1}, the Fr\'echet derivative $D \hat{g}_{1|t}(g)$ is given by
    \begin{equation*}
        D \hat{g}_{1|t}(g) = \sigma_t D v_t(g) + (1 - \sigma_{\min})I.
    \end{equation*}
    Thus, substituting into the $\gamma^{\text{cov-G}}_t$ expression, we conclude that
    \begin{equation*}
        \gamma^{\text{cov-G}}_t (g) = - \frac{\sigma_t}{t}\Big( \sigma_t D v_t(g) + (1 - \sigma_{\min}) I \Big) C_0 [\nabla J(\hat{g}_{1|t}(g))].
    \end{equation*}
\end{proof}

\section{Data Generation and Architecture details}
\label{app:data}
\noindent Ground-truth solutions of the KdV equation \eqref{eq:kdv} with $\mu=-1$ are computed with a Zabusky--Kruskal finite-difference scheme~\cite{zabusky1965interaction}. The time step $\Delta \tau$ and the spatial resolution are chosen to satisfy the stability condition of the scheme. Initial conditions are exact single- or multi-soliton profiles, with velocities $c$ and phases $x_0$ sampled uniformly from the ranges in Table~\ref{tab:solver}. From these solutions we build two datasets: (i) \emph{Trajectory}: the full field $u(\tau, x)$ on a space--time grid, with $20{,}000$ training and $256$ test samples. (ii) \emph{Joint}: the pair $(u_0, u_T)$ of initial condition and final-time solution, with $30{,}000$ training and $1{,024}$ test samples.

\begin{table}[ht]
\centering\small
\begin{tabular}{@{}lcc@{}}
\toprule
Parameter & Trajectory & Joint \\
\midrule
Solver time step $\Delta \tau$ & $3 \times10^{-5}$ & $1 \times10^{-5}$ \\
Spatial domain $[x_a,x_b]$ (1/2/3-soliton) & $[-15,15] / [-10, 15] / [-10,15]$ & $[-15,15] / [-10, 20] / [-10,20]$ \\
Time horizon $T$ & 2 & 2\\
Soliton velocity range $c$ (1/2/3-soliton) & $[0.3,4.0]/[0.5,4.0]/[0.5,4.0]$ & $[0.3,4.0]/[0.5,3.5]/[0.5,3.5]$\\
Soliton phase range $x_0$ (1/2/3-soliton) & $[-3.5,3.5]/[-2.5,2.5]/[-3.0,2.0]$ & $[-3.5,3.5]/[-2.5,2.5]/[-2.5,2.5]$\\
Saved time slices $\mathrm{shoots}$ & $128$ ($129$ considering the initial state) & $128$ ($129$ considering the initial state)\\
KdV nonlinearity sign $\mu$ & $-1$ & $-1$\\
\bottomrule
\end{tabular}
\caption{KdV solver and dataset parameters.}
\label{tab:solver}
\end{table}

The velocity field is a Fourier Neural Operator~\cite{li2021fourier} with the per-experiment configuration of Table \ref{tab:training}. Wall-clock times are on a single GPU.

\begin{table}[ht]
\centering\small
\begin{tabular}{@{}lcccccccc@{}}
\toprule
Model & Repr. & Matérn $\nu$ & Modes & Layers & Hidden & Ch. & Epochs & s/epoch\\
\midrule
1-sol & joint 1D ($N_x = 256$) & 0.5 & 16 & 4 & 256 & 2 & 100 & $\sim$37.5\\
2-sol & joint 1D ($N_x = 256$) & 0.5 & 16 & 4 & 256 & 2 & 100 & $\sim$46.6\\
3-sol & joint 1D ($N_x = 256$)  & 0.5 & 16 &  & 256 & 2 & 100 & $\sim$37.4\\
3-sol & joint 1D ($N_x = 256$) & 1.5 & 16 & 4 & 256 & 2 & 100 & $\sim$37.4\\
3-sol & joint 1D ($N_x = 256$) & 2.5 & 16 & 4 & 256 & 2 & 100 & $\sim$37.5\\
2-sol & traj 2D ($64\times64$) & 0.5 & 16 & 4 & 128  & 1 & 100 & $\sim$259.7\\
3-sol & traj 2D ($64\times64$) & 0.5 & 16 & 4 & 128  & 1 & 100 & $\sim$260.0\\
\bottomrule
\end{tabular}
\caption{FNO architectures and training budget per experiment. ``Ch.''\ is the
number of output channels ($2$ for the joint $(u_0,u_T)$ representation, $1$ for the
trajectory field). Times are measured wall-clock on a single GPU.}
\label{tab:training}
\end{table}

\section{Additional Qualitative Results}
\label{app:extra}
\begin{figure}[ht]
\centering
\includegraphics[width=0.95\linewidth]{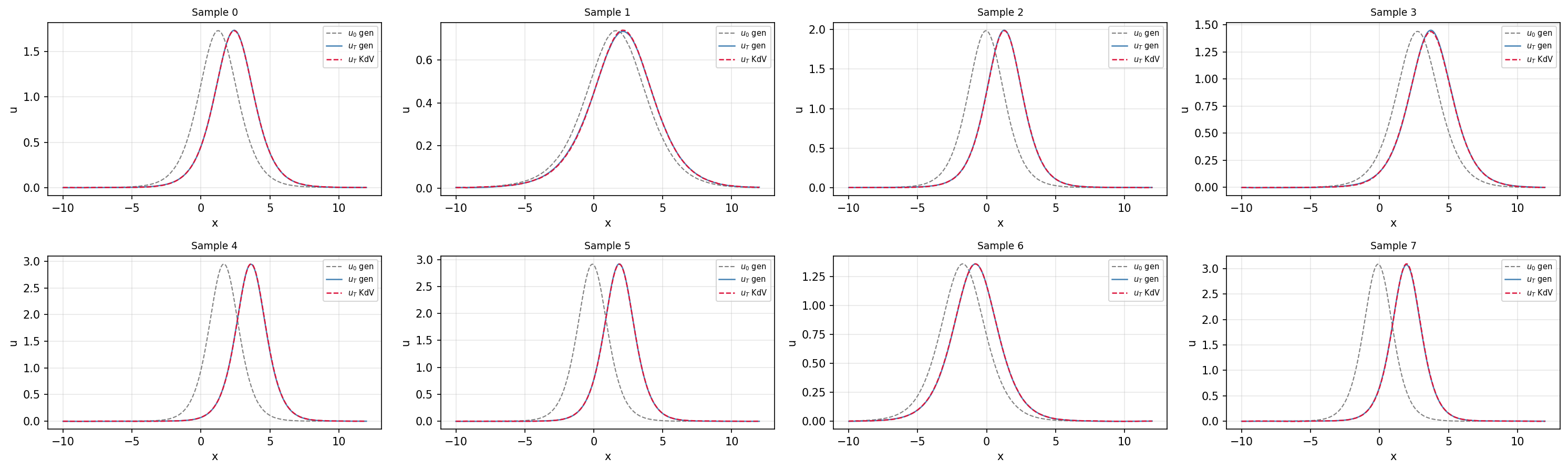}\hfill
\includegraphics[width=0.95\linewidth]{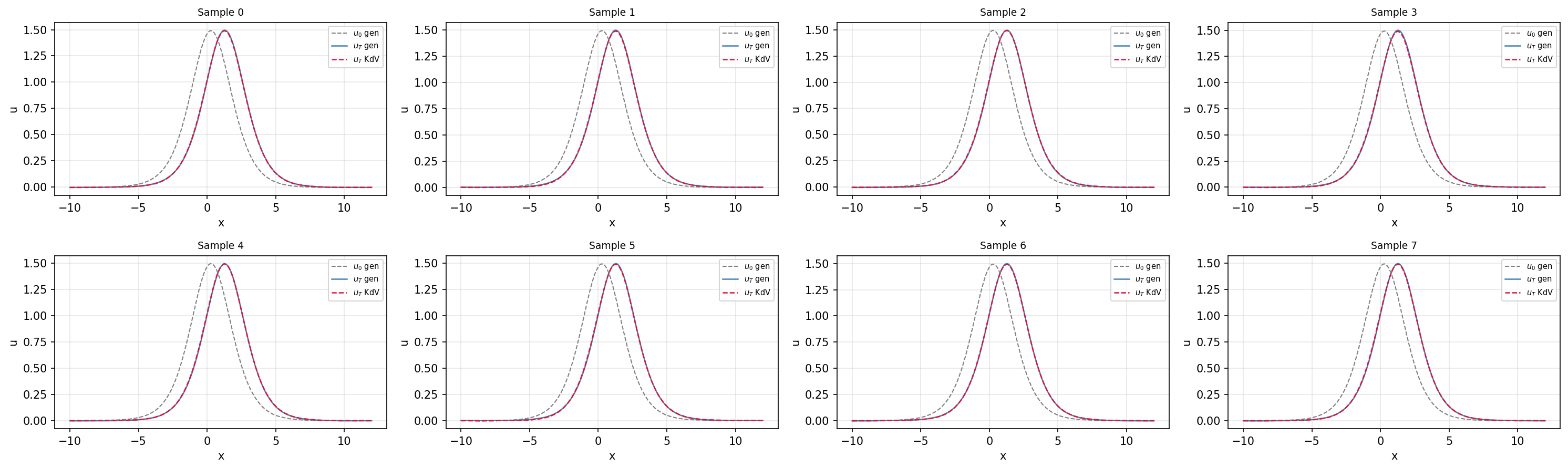}
\caption{Single-soliton generation \emph{without} guidance (first two rows) and \emph{with}
energy-guidance toward a target soliton (last two rows).}
\label{fig:app-guide}
\end{figure}

\noindent Figure \ref{fig:app-guide} contrasts unguided and guided single-soliton generation where unguided samples cover the data distribution, while guidance concentrates them on the prescribed target. 

\subsection{Unconditional full trajectory generation}
\begin{figure}[ht]
\centering
\includegraphics[width=0.94\linewidth]{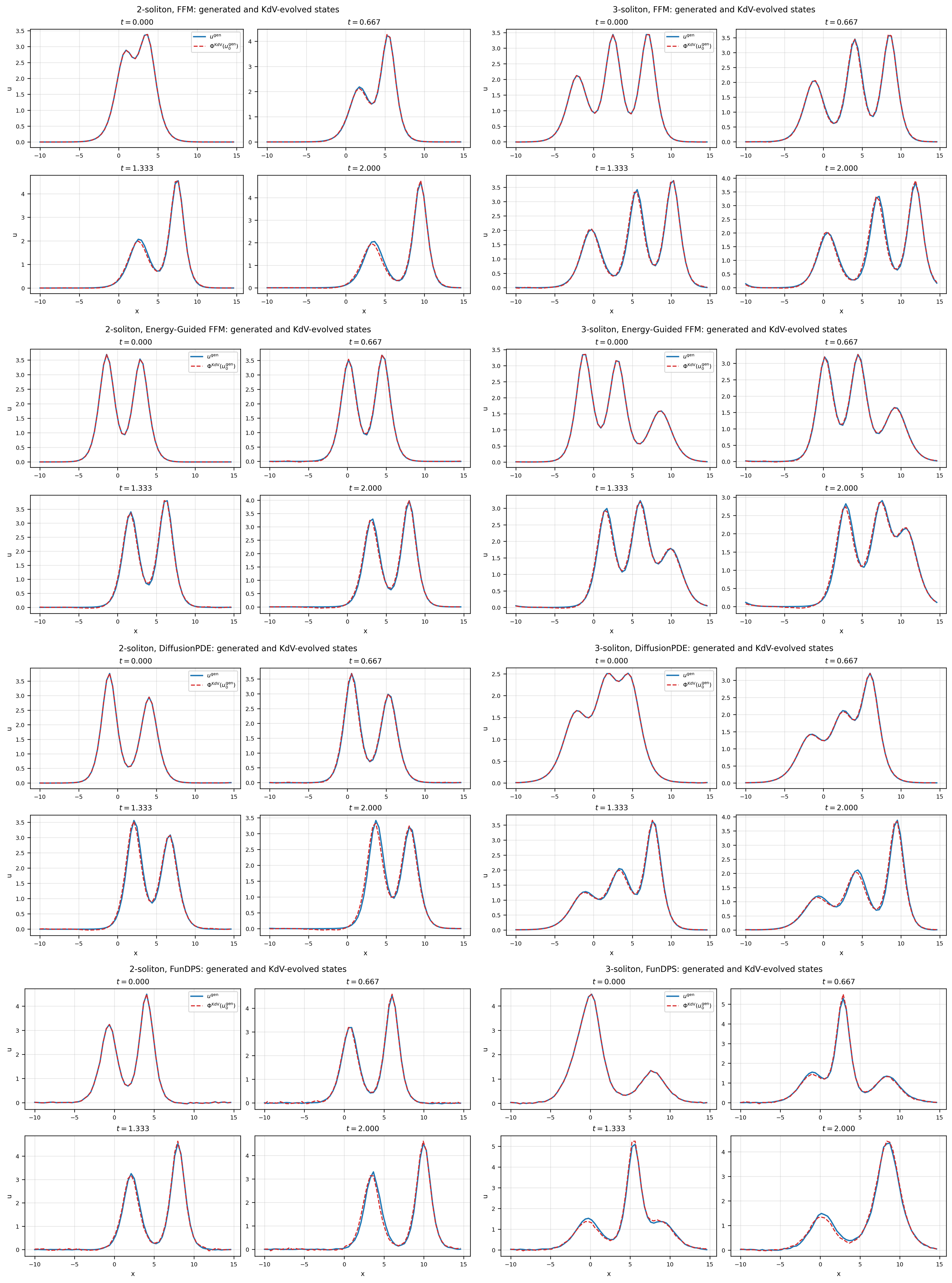}
\caption{Generation of two-soliton (first two columns) and three-solitons (last two columns) solutions at different time snapshots, using four models: FFM (first two rows) FFM + Energy-Guidance (third and fourth rows), DiffusionPDE (fifth and sixth rows) and FunDPS (last two rows).}
\label{fig:generation-snapshots}
\end{figure}

\begin{figure}[ht]
\centering
\includegraphics[width=0.95\linewidth]{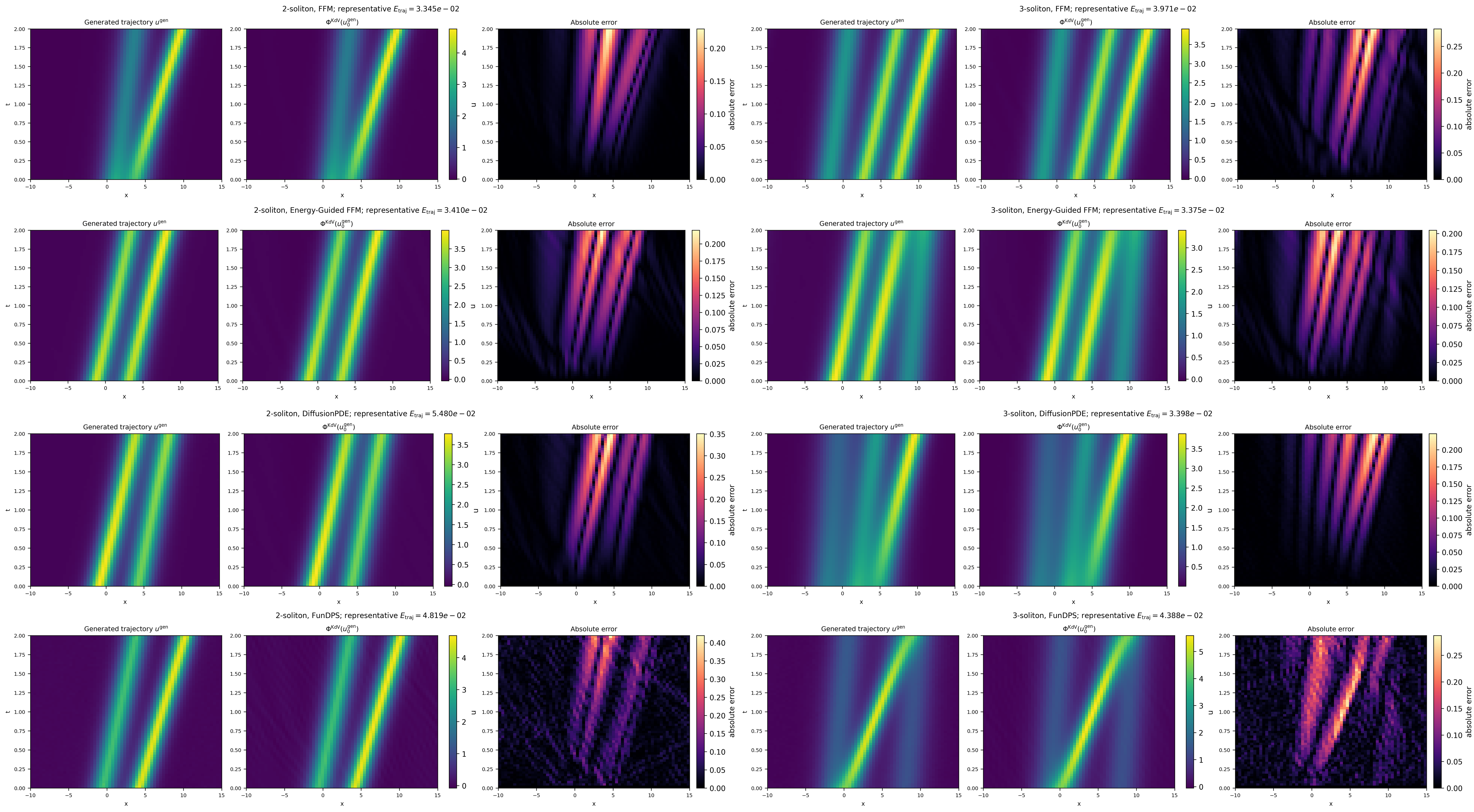}
\caption{Generation of two-soliton (first three columns) and three-solitons (last three columns) solutions for the whole trajectory, using four models: FFM (first row) FFM + Energy-Guidance (second row), DiffusionPDE (third row) and FunDPS (last row).}
\label{fig:generation-trajectory}
\end{figure}

Figures \ref{fig:generation-snapshots} and \ref{fig:generation-trajectory} provide additional unconditional sampling for the two- and three-soliton trajectory models. Figure \ref{fig:generation-snapshots} compares representative temporal snapshots generated by FFM, Energy-Guided FFM, DiffusionPDE and FunDPS, while Figure \ref{fig:generation-trajectory} shows the corresponding full space-time trajectories. These qualitative results complement the dynamical consistency metrics reported in Table \ref{tab:kdv-unconditional-comparison}.

\subsection{Trajectory denoising}
Denoising is evaluated separately from main experiments. In this task, each method receives a corrupted version of the complete trajectory. For FFM, the corrupted trajectory is sampled from its native interpolation,
\[
g_t = tf+\sigma_t Z, \qquad Z \sim \mathcal N(0,C_0),
\]
and the clean endpoint is estimated as
\[
\hat{g}_{1|t}(g_t) =\sigma_t u_t(g_t \mid \theta) + (1-\sigma_{\min})g_t.
\]
For DiffusionPDE and FunDPS, the clean trajectory $f$ is corrupted as
\[
g = f + \rho_s \, \varepsilon, \qquad \varepsilon \sim 
\begin{cases}
\mathcal{N}(0,I) & \text{(DiffusionPDE)},\\[2pt]
\mathcal{GP} (0, k_{\rm RBF}),\ k_{\rm RBF}(x,x) = 1
 & \text{(FunDPS)},
 \end{cases}
\]
and evaluated directly with the EDM denoiser. DiffusionPDE is corrupted with independent Gaussian noise, while FunDPS is corrupted with Gaussian process noise from its RBF kernel, rescaled to unit pointwise variance. The physical pointwise noise RMS $\rho_s$ is matched to that of the FFM corruption. We evaluate the flow times $s\in\{0.3,0.6,0.9\}$, corresponding to physical noise RMS values approximately equal to $0.738$, $0.211$, and $0.035$.

This experiment matches the pointwise noise amplitude, but not its covariance: FFM uses Gaussian process noise with covariance $C_0$, FunDPS Gaussian process noise with an RBF kernel, and DiffusionPDE uses independent Gaussian noise. No initial condition or invariant guidance is used in the denoising experiment. The results of this experiment are settled in Table \ref{tab:kdv-denoising-common}.

\begin{table*}[ht]
\centering
\resizebox{\textwidth}{!}{%
\begin{tabular}{llcccccccc}
\toprule
Method & Case & $s$ & Noise RMS & $E_{\rm traj}\downarrow$ & $E_{\rm final}\downarrow$ & $\|\mathcal{R}\|_{\rm RMS}\downarrow$ & $d^M(T)\downarrow$ & $d^P(T)\downarrow$ & $d^H(T)\downarrow$ \\
\midrule
Test data & 2S & --- & --- & --- & --- & $1.068\times10^{-1}$ & $8.853\times10^{-5}$ & $3.378\times10^{-4}$ & $1.400\times10^{-3}$ \\
Test data & 3S & --- & --- & --- & --- & $2.796\times10^{-1}$ & $9.353\times10^{-4}$ & $3.686\times10^{-4}$ & $2.273\times10^{-3}$ \\
\addlinespace

DiffusionPDE & 2S & 0.3 & $7.379\times10^{-1}$ & $1.766\times10^{-2}$ & $2.137\times10^{-2}$ & $6.010\times10^{-1}$ & $3.624\times10^{-3}$ & $4.429\times10^{-3}$ & $7.173\times10^{-3}$ \\
DiffusionPDE & 2S & 0.6 & $2.109\times10^{-1}$ & $6.442\times10^{-3}$ & $8.002\times10^{-3}$ & $3.061\times10^{-1}$ & $2.135\times10^{-3}$ & $3.352\times10^{-3}$ & $5.391\times10^{-3}$ \\
DiffusionPDE & 2S & 0.9 & $3.517\times10^{-2}$ & $1.986\times10^{-3}$ & $2.895\times10^{-3}$ & $2.826\times10^{-1}$ & $1.292\times10^{-3}$ & $2.019\times10^{-3}$ & $4.104\times10^{-3}$ \\
\addlinespace

DiffusionPDE & 3S & 0.3 & $7.379\times10^{-1}$ & $1.730\times10^{-2}$ & $1.968\times10^{-2}$ & $7.740\times10^{-1}$ & $3.984\times10^{-3}$ & $4.323\times10^{-3}$ & $5.322\times10^{-3}$ \\
DiffusionPDE & 3S & 0.6 & $2.109\times10^{-1}$ & $5.831\times10^{-3}$ & $7.200\times10^{-3}$ & $4.541\times10^{-1}$ & $3.424\times10^{-3}$ & $3.907\times10^{-3}$ & $5.812\times10^{-3}$ \\
DiffusionPDE & 3S & 0.9 & $3.517\times10^{-2}$ & $1.704\times10^{-3}$ & $2.641\times10^{-3}$ & $2.695\times10^{-1}$ & $2.120\times10^{-3}$ & $1.755\times10^{-3}$ & $2.878\times10^{-3}$ \\
\addlinespace

FunDPS & 2S & 0.3 & $7.379\times10^{-1}$ & $2.324\times10^{-2}$ & $3.325\times10^{-2}$ & $1.149\times10^{0}$ & $5.939\times10^{-3}$ & $1.528\times10^{-2}$ & $2.687\times10^{-2}$ \\
FunDPS & 2S & 0.6 & $2.109\times10^{-1}$ & $9.449\times10^{-3}$ & $1.833\times10^{-2}$ & $5.642\times10^{-1}$ & $3.389\times10^{-3}$ & $9.315\times10^{-3}$ & $1.642\times10^{-2}$ \\
FunDPS & 2S & 0.9 & $3.517\times10^{-2}$ & $3.798\times10^{-3}$ & $9.779\times10^{-3}$ & $3.833\times10^{-1}$ & $2.463\times10^{-3}$ & $3.789\times10^{-3}$ & $7.368\times10^{-3}$ \\
\addlinespace

FunDPS & 3S & 0.3 & $7.379\times10^{-1}$ & $2.321\times10^{-2}$ & $3.406\times10^{-2}$ & $1.258\times10^{0}$ & $6.325\times10^{-3}$ & $1.280\times10^{-2}$ & $2.276\times10^{-2}$ \\
FunDPS & 3S & 0.6 & $2.109\times10^{-1}$ & $9.563\times10^{-3}$ & $1.819\times10^{-2}$ & $6.604\times10^{-1}$ & $3.857\times10^{-3}$ & $9.756\times10^{-3}$ & $1.627\times10^{-2}$ \\
FunDPS & 3S & 0.9 & $3.517\times10^{-2}$ & $4.303\times10^{-3}$ & $9.995\times10^{-3}$ & $7.044\times10^{-1}$ & $2.786\times10^{-3}$ & $3.923\times10^{-3}$ & $7.218\times10^{-3}$ \\
\addlinespace

FFM & 2S & 0.3 & $7.379\times10^{-1}$ & $2.408\times10^{-2}$ & $2.910\times10^{-2}$ & $7.819\times10^{-1}$ & $4.089\times10^{-3}$ & $7.985\times10^{-3}$ & $1.402\times10^{-2}$ \\
FFM & 2S & 0.6 & $2.109\times10^{-1}$ & $7.944\times10^{-3}$ & $1.032\times10^{-2}$ & $3.896\times10^{-1}$ & $3.068\times10^{-3}$ & $5.217\times10^{-3}$ & $8.809\times10^{-3}$ \\
FFM & 2S & 0.9 & $3.517\times10^{-2}$ & $2.179\times10^{-3}$ & $3.467\times10^{-3}$ & $1.270\times10^{-1}$ & $1.679\times10^{-3}$ & $3.153\times10^{-3}$ & $5.684\times10^{-3}$ \\
\addlinespace

FFM & 3S & 0.3 & $7.379\times10^{-1}$ & $2.600\times10^{-2}$ & $2.975\times10^{-2}$ & $1.014\times10^{0}$ & $5.386\times10^{-3}$ & $8.582\times10^{-3}$ & $1.384\times10^{-2}$ \\
FFM & 3S & 0.6 & $2.109\times10^{-1}$ & $8.612\times10^{-3}$ & $1.129\times10^{-2}$ & $5.331\times10^{-1}$ & $3.990\times10^{-3}$ & $5.647\times10^{-3}$ & $9.136\times10^{-3}$ \\
FFM & 3S & 0.9 & $3.517\times10^{-2}$ & $2.418\times10^{-3}$ & $3.968\times10^{-3}$ & $2.050\times10^{-1}$ & $2.701\times10^{-3}$ & $2.776\times10^{-3}$ & $4.840\times10^{-3}$ \\
\bottomrule
\end{tabular}%
}
\caption{KdV trajectory denoising at matched pointwise physical noise RMS on $256$ test trajectories.}
\label{tab:kdv-denoising-common}
\end{table*}

\subsection{Spatial discretization consistency for joint FFM models} \label{app:joint-discretization}

For the joint experiments, Table~\ref{tab:joint-discretization-full} shows spatial-discretization consistency, with four different grids, $N_x \in \{64,128,256,512\}$.

\begin{table*}[ht]
\centering
\resizebox{\textwidth}{!}{%
\begin{tabular}{lccccccc}
\toprule
Model & $N_x$ & $E_{u_0}^{512}\downarrow$ & $E_{u_T}^{512}\downarrow$ & $E_T\downarrow$ & $d^M(T)\downarrow$ & $d^P(T)\downarrow$ & $d^H(T)\downarrow$ \\
\midrule
1S, $\nu=0.5$ & 64  & $2.7095\times10^{-1}$ & $2.8561\times10^{-1}$ & $8.7647\times10^{-2}$ & $2.7641\times10^{-3}$ & $3.9660\times10^{-3}$ & $6.6158\times10^{-3}$ \\
1S, $\nu=0.5$ & 128 & $1.3522\times10^{-1}$ & $1.2617\times10^{-1}$ & $1.6318\times10^{-2}$ & $2.6287\times10^{-3}$ & $4.1194\times10^{-3}$ & $6.8674\times10^{-3}$ \\
1S, $\nu=0.5$ & 256 & $5.0460\times10^{-2}$ & $5.1180\times10^{-2}$ & $7.3528\times10^{-3}$ & $2.5867\times10^{-3}$ & $3.7661\times10^{-3}$ & $6.2755\times10^{-3}$ \\
1S, $\nu=0.5$ & 512 & $0$                  & $0$                  & $7.3523\times10^{-3}$ & $2.5724\times10^{-3}$ & $3.7599\times10^{-3}$ & $6.3195\times10^{-3}$ \\
\addlinespace
2S, $\nu=0.5$ & 64  & $2.5605\times10^{-1}$ & $2.6944\times10^{-1}$ & $8.5323\times10^{-2}$ & $1.9512\times10^{-3}$ & $3.4155\times10^{-3}$ & $5.4896\times10^{-3}$ \\
2S, $\nu=0.5$ & 128 & $1.1330\times10^{-1}$ & $1.2110\times10^{-1}$ & $1.6488\times10^{-2}$ & $1.9226\times10^{-3}$ & $3.3030\times10^{-3}$ & $5.4448\times10^{-3}$ \\
2S, $\nu=0.5$ & 256 & $4.7021\times10^{-2}$ & $5.3776\times10^{-2}$ & $8.3141\times10^{-3}$ & $1.8905\times10^{-3}$ & $3.0556\times10^{-3}$ & $5.2185\times10^{-3}$ \\
2S, $\nu=0.5$ & 512 & $0$                  & $0$                  & $8.5209\times10^{-3}$ & $1.8356\times10^{-3}$ & $3.0270\times10^{-3}$ & $5.4441\times10^{-3}$ \\
\addlinespace
3S, $\nu=0.5$ & 64  & $2.4288\times10^{-1}$ & $2.6803\times10^{-1}$ & $8.1989\times10^{-2}$ & $1.6611\times10^{-3}$ & $3.5074\times10^{-3}$ & $5.5429\times10^{-3}$ \\
3S, $\nu=0.5$ & 128 & $1.2125\times10^{-1}$ & $1.2338\times10^{-1}$ & $1.6296\times10^{-2}$ & $1.4149\times10^{-3}$ & $2.8737\times10^{-3}$ & $4.3977\times10^{-3}$ \\
3S, $\nu=0.5$ & 256 & $5.3519\times10^{-2}$ & $5.1918\times10^{-2}$ & $7.8746\times10^{-3}$ & $1.3803\times10^{-3}$ & $2.5897\times10^{-3}$ & $3.9143\times10^{-3}$ \\
3S, $\nu=0.5$ & 512 & $0$                  & $0$                  & $8.3060\times10^{-3}$ & $1.3854\times10^{-3}$ & $2.4716\times10^{-3}$ & $3.9292\times10^{-3}$ \\
\addlinespace
3S, $\nu=1.5$ & 64  & $1.4155\times10^{-1}$ & $1.4181\times10^{-1}$ & $7.7415\times10^{-2}$ & $1.5349\times10^{-3}$ & $2.6829\times10^{-3}$ & $4.1000\times10^{-3}$ \\
3S, $\nu=1.5$ & 128 & $4.3283\times10^{-2}$ & $4.1428\times10^{-2}$ & $1.5791\times10^{-2}$ & $1.4878\times10^{-3}$ & $2.6930\times10^{-3}$ & $4.1524\times10^{-3}$ \\
3S, $\nu=1.5$ & 256 & $1.0957\times10^{-2}$ & $9.8119\times10^{-3}$ & $7.9472\times10^{-3}$ & $1.4997\times10^{-3}$ & $2.4764\times10^{-3}$ & $4.0281\times10^{-3}$ \\
3S, $\nu=1.5$ & 512 & $0$                  & $0$                  & $8.5189\times10^{-3}$ & $1.5410\times10^{-3}$ & $2.5582\times10^{-3}$ & $3.9326\times10^{-3}$ \\
\addlinespace
3S, $\nu=2.5$ & 64  & $1.1176\times10^{-1}$ & $1.0400\times10^{-1}$ & $8.2351\times10^{-2}$ & $1.6985\times10^{-3}$ & $2.8523\times10^{-3}$ & $4.4720\times10^{-3}$ \\
3S, $\nu=2.5$ & 128 & $2.7689\times10^{-2}$ & $2.3983\times10^{-2}$ & $1.8804\times10^{-2}$ & $1.5584\times10^{-3}$ & $2.6483\times10^{-3}$ & $4.4222\times10^{-3}$ \\
3S, $\nu=2.5$ & 256 & $8.2067\times10^{-3}$ & $6.2967\times10^{-3}$ & $8.8164\times10^{-3}$ & $1.4928\times10^{-3}$ & $2.7269\times10^{-3}$ & $4.4729\times10^{-3}$ \\
3S, $\nu=2.5$ & 512 & $0$                  & $0$                  & $8.1987\times10^{-3}$ & $1.4723\times10^{-3}$ & $2.7421\times10^{-3}$ & $4.4741\times10^{-3}$ \\
\bottomrule
\end{tabular}%
}
\caption{Spatial-discretization consistency of the joint FFM models. $E_{u_0}^{512}$ and $E_{u_T}^{512}$ compare each output with the coupled $N_x=512$ output. $E_T$ compares the generated terminal channel with the independent KdV evolution of its generated initial channel. Entries are sample medians over $256$ unconditional realizations.}
    \label{tab:joint-discretization-full}
\end{table*}
\section{Evaluation Metrics}
\label{app:metrics}

\noindent We employed several metrics to compare the generated trajectories with the reference test data and with the baseline methods. In this section, we describe their numerical computation. Unless we say the opposite, all the tables entries correspond to the median value over all the sampling.

\subsection{Relative \texorpdfstring{$L^2$}{L2} errors}
In the case of unconditional sampling, we obtain either complete trajectories \newline $\{u_\ell^{\rm gen}(\tau_j,x_k)\}_{j,k=0}^{N_\tau-1,N_x-1}$, or the joint distribution $(u_{\ell,0}^{\rm gen},u_{\ell,T}^{\rm gen})$ at a sample $\ell$. For both experiments we are able to obtain the generated initial condition $u_{\ell,0}^{\rm gen}$, and therefore evolve this initial data with a KdV solver (The Zabusky-Kruskal method in our experiments), obtaining the complete trajectory $\Phi_{\tau}^{\rm KdV}(u_{\ell,0}^{\rm gen})$, or the final state $\Phi_{T}^{\rm KdV}(u_{\ell,0}^{\rm gen})$. Then, it is natural to compute the $L^2$-relative error between the generated trajectories (or final states), with the solver evolution. For this, we introduce the two metrics:
\[
E_{{\rm dyn},\ell} := \frac{\|u_\ell^{\rm gen}-\Phi_{(\cdot)}^{\rm KdV}(u_{\ell,0}^{\rm gen})\|_{\ell^{2}_{\tau,x}}}{\|\Phi_{(\cdot)}^{\rm KdV}(u_{\ell,0}^{\rm gen})\|_{\ell^2_{\tau,x}}},
\]
and
\[
E_{T,\ell} := \frac{\|u_{\ell,T}^{\rm gen}-\Phi_{T}^{\rm KdV}(u_{\ell,0}^{\rm gen})\|_{\ell^{2}_{x}}}{\|\Phi_{T}^{\rm KdV}(u_{\ell,0}^{\rm gen})\|_{\ell^2_{x}}}.
\]

On the other hand, for the forecasting experiments we conditioned the sampling to the initial datum $u_{\ell,0}^{\rm ref}$ from the test data. Therefore we can compare the generated trajectory $u_\ell^{\mathrm{gen}}$ (conditioned on $u_{\ell,0}^{\rm ref}$),  with the corresponding reference test trajectory $
\left\{
u_\ell^{\mathrm{ref}}(\tau_j,x_k)
\right\}_{j,k=0}^{N_\tau-1,N_x-1}$. Thus we have the $L^2$ relative errors
\begin{equation}
\label{eq:traj-L2rel}
E_{{\rm traj},\ell} := \frac{\|u_\ell^{\rm gen}-u_{\ell}^{\rm ref}\|_{\ell^{2}_{\tau,x}}}{\|u_{\ell}^{\rm ref}\|_{\ell^2_{\tau,x}}},
\end{equation}
and
\begin{equation}
\label{eq:final-L2rel}
E_{{\rm final},\ell} := \frac{\|u_{\ell,T}^{\rm gen}-u_{\ell,T}^{\rm ref}\|_{\ell^{2}_{x}}}{\|u_{\ell,T}^{\rm ref}\|_{\ell^2_{x}}}.
\end{equation}

\subsection{Root Mean Square error}
In the main tables we have provided the root mean square (RMS) error for the residual of KdV. More precisely, for each sample $\ell$, we compute the residual term as
\[
\mathcal R_\ell(\tau_j,x_k) = \partial_\tau u_{\ell}(\tau_j,x_k) + \partial_{xxx} u_\ell(\tau_j,x_k) + 2u_\ell(\tau_j,x_k) \partial_xu_\ell(\tau_j,x_k),
\]
and
\[
\|\mathcal R_\ell\|_{\rm RMS} = \left(\frac{1}{(N_\tau-2)N_x}\sum_{j=1}^{N_\tau-2}\sum_{k=0}^{N_x-1}|\mathcal R_\ell(\tau_j,x_k)|^2\right)^{1/2}.
\]
The indexes $j=1,\ldots,N_\tau-2$ were chosen given the approximation of the temporal derivative via centered finite differences:
\[
\partial_\tau u_\ell(\tau_j,x_k) \approx \frac{u_\ell(\tau_{j+1},x_k)-u_\ell(\tau_{j-1},x_k)}{2\Delta \tau},
\]
while the spatial points were taken from all the indexes by assuming periodicity.
\subsection{Invariants}

The invariants in \eqref{eq:invariants} are evaluated numerically at
every time step. For each sample $\ell$ and each field
$X\in\{\mathrm{ref},\mathrm{gen}\}$, we compute
\[
M_\ell^{X}(\tau_j)\approx
\Delta x
\sum_{k=0}^{N_x-1}
u_\ell^{X}(\tau_j,x_k),
\quad
P_\ell^{X}(\tau_j)
\approx
\Delta x
\sum_{k=0}^{N_x-1}
\left(
u_\ell^{X}(\tau_j,x_k)
\right)^2.
\]
To evaluate $H$, the spatial derivative is computed
spectrally. In particular,
\[
\left(D_xu_\ell^{X}\right)(\tau_j,x_k)
=
\left[
\mathcal{F}^{-1}_{\xi\to x}
\left(
i\xi\,
\mathcal{F}_{x\to\xi}
\left[
u_\ell^{X}(\tau_j,\cdot)
\right](\xi)
\right)
\right](x_k),
\]
where
\[
\xi_m
=
2\pi\,
\operatorname{fftfreq}(N_x,\Delta x)_m
\]
is the angular wave-number grid associated with the periodic spatial grid. For the KdV parametrization considered in this work, the energy is approximated in physical space as
\[
H_\ell^{X}(\tau_j)
\approx
\Delta x
\sum_{k=0}^{N_x-1}
\left[
\frac{1}{3}
\left(
u_\ell^{X}(\tau_j,x_k)
\right)^3-
\frac{1}{2}
\left(
D_xu_\ell^{X}(\tau_j,x_k)
\right)^2
\right].
\]
For each invariant $I\in\{M,P,H\}$, its absolute relative defect is
computed for each sample $\ell$ as
\[
d_{\ell,X}^{I}(\tau_j)
=
\frac{
\left|
I_\ell^{X}(\tau_j)-I_\ell^{X}(0)
\right|
}{
\left|
I_\ell^{X}(0)
\right|
}.
\]
The same computation is performed independently across all the experiments.
\section{Protocol for the Diffusion Head-to-Head}
\label{app:diffusion}
\noindent The baseline is an EDM denoiser~\cite{karras2022elucidating} with a U-Net backbone trained on the same soliton dataset and grid, using a white noise prior and the second-order (Heun) sampler. For PDE-conditioned generation we follow the observation-plus-residual guidance of DiffusionPDE~\cite{huang2024diffusionpde} ($\zeta_{\mathrm{obs}}$, $\zeta_{\mathrm{pde}}$). DiffusionPDE represents each complete space-time trajectory as a two-dimensional field. In our implementation, the spatial and temporal coordinates play the role of the two image coordinates, whereas the solution value $u(\tau,x)$ is represented by a single channel.

Let $U \in \R^{N_\tau\times N_x}$ denote a clean trajectory. The diffusion model is trained as an EDM preconditioned denoiser $D_\theta$, using corrupted trajectories of the form
\[
U_\sigma = U + \sigma \varepsilon, \qquad \varepsilon \sim \mathcal N(0,I),
\]
and the weighted denoising objective
\[
\mathcal L_{\rm EDM}(\theta) = \mathbb E_{U,\sigma,\varepsilon} \left[\lambda(\sigma)\|D_\theta(U_\sigma;\sigma)-U\|_{L^2}^2\right].
\]
The denoiser uses the EDM preconditioning wrapper around a SongUNet. The same architecture is used for the two- and three-soliton datasets, and only the training data, normalization statistics, and resulting checkpoints differ. Its complete configuration is summarized in Table \ref{tab:diffusion}.
\begin{table}[ht]
\centering\small
\begin{tabular}{@{}ll@{}}
\toprule
Component & Configuration\\
\midrule
Backbone & EDMPrecond/SongUNet. Standard encoder and decoder \\
Input/output and levels & one channel; $64\times64 \to 32\times32 \to 16\times 16 \to 8 \times8$\\
Channel widths & $32 \to 64 \to 128 \to 128$ \\
Residual blocks/attention & 2 per resolution (encoder), 3 (decoder)/ one head at $16\times16$ and at the $8\times8$ bottleneck.\\
Noise embedding & positional, 32 noise/128 mapped channels \\
Resampling/dropout & filter $[1,1]$/ probability $0.13$ \\
Trainable parameters & $6{,}861{,}857$\\
\bottomrule
\end{tabular}
\caption{DiffusionPDE architecture used for both KdV baselines. The channel schedule uses 32 model channels and channel mult. $[1,2,4,4]$.}
\label{tab:diffusion}
\end{table}

We use $\sigma_{\rm data}=0.5$. The model is trained for 100 epochs with batch size 8, Adam learning rate of $10^{-4}$ a linear ramp-up over the first 1000 kimg, and an exponential moving average of the weights whose half-life is $\min(500\text{ kimg}, 0.05 \times \text{images seen})$. Gradients are clipped at norm 10. Inference uses the EMA weights of the last iteration, without checkpoint selection. Before training, the data are normalized through an affine transformation computed exclusively from the training trajectories. The normalization parameters are $(0.68465,2.20860)$ for the two soliton dataset and $(1.01804,2.40705)$ for the three soliton dataset, where the first value is the offset and the second one is the scale.

At inference, the reverse diffusion dynamics are integrated with the second-order EDM/Heun sampler using 100 steps, $\sigma_{\min}=0.002$, $\sigma_{\max}=80$, and $\rho=7$. Forecasting from an initial state $u_0$ is obtained by introducing the observation functional
\[
\mathcal J_{\rm obs}(U)=\|U(0,\cdot)-u_0\|_{L^2}^2.
\]
Its gradient is used to guide the reverse diffusion process, and the initial temporal row is projected onto the observation at the end of sampling. Following the common protocol, the first 8 of the 256 test trajectories are used to calibrate the observation guidance and the remaining 248 are used for evaluation. The resulting weights are $\zeta_{\rm obs}=300$ for two solitons and three solitons. Positive values of the PDE-residual guidance $\zeta_{\rm PDE}$ were also tested. However, the validation error was minimized at $\zeta_{\rm PDE}=0$ in both cases. Therefore, the reported DiffusionPDE forecasts use initial condition guidance but no PDE guidance.

\section{Protocol for the FunDPS Baseline}
\label{app:fundps}

\noindent We adapt FunDPS~\cite{yao2026guided} to model complete KdV trajectories. Each sample is a space-time field $u(\tau,x)$: time and space form the two grid coordinates, and the solution value occupies one channel. Separate unconditional diffusion priors are trained for the two- and three-soliton datasets.

Let $U\in\R^{N_\tau\times N_x}$ denote a clean trajectory, resampled to a $64\times64$ grid. Before training, we normalize it as
\[
Z=\frac{0.5}{s_{\rm train}}(U-\mu_{\rm train}),
\]
where $\mu_{\rm train}$ and $s_{\rm train}$ are computed after resampling, using only the training trajectories. Each soliton dataset has its own statistics, $(\mu_{\rm train},s_{\rm train})=(0.6848,1.1046)$ for two solitons and $(1.0181,1.2038)$ for three solitons, which are applied unchanged to its test trajectories.

FunDPS trains an EDM-preconditioned denoiser $D_\theta$ using Gaussian random-field noise. A corrupted trajectory has the form
\[
Z_\sigma=Z+\sigma\xi,
\qquad
\xi\sim\mathcal N(0,C_{\rm RBF}),
\]
where $C_{\rm RBF}$ is the covariance produced by the implementation's RBFKernel sampler. The training objective is
\[
\mathcal L_{\rm FunDPS}(\theta)
=
\mathbb E_{Z,\sigma,\xi}
\left[
\lambda(\sigma)
\|D_\theta(Z_\sigma;\sigma)-Z\|_{L^2}^{2}
\right],
\qquad
\lambda(\sigma)=
\frac{\sigma^2+\sigma_{\rm data}^{2}}
     {(\sigma\sigma_{\rm data})^{2}}.
\]
We use $\sigma_{\rm data}=0.5$ and $\log\sigma\sim\mathcal N(-1.2,1.2^2)$. The denoiser consists of the EDMPrecond wrapper around a SongUNO neural operator. The architecture is the same for both soliton datasets; their training data, normalization statistics, and checkpoints are separate. Its configuration is summarized in Table~\ref{tab:fundps}.

\begin{table}[ht]
\centering\small
\begin{tabular}{@{}ll@{}}
\toprule
Component & Configuration\\
\midrule
Backbone & EDMPrecond/SongUNO (\texttt{ddpmpp-uno})\\
Input/output and levels & one channel; $64^2\to32^2\to16^2\to8^2$\\
Channel widths & $32\to64\to128\to128$\\
Operator blocks & two encoder and three decoder blocks per resolution\\
Attention & one head at $8\times8$\\
Noise embedding & positional, 32 noise/128 mapped channels\\
Operator settings & Fourier-mode fraction $0.5$; rank $0.1$\\
Resampling/dropout & filter $[1,1]$/probability $0.13$\\
Gaussian-field sampler & RBFKernel, scale $0.05$\\
Trainable parameters & $8{,}830{,}515$\\
\bottomrule
\end{tabular}
\caption{SongUNO architecture for the $64\times64$ KdV
experiments. Channel widths correspond to 32 base channels and multipliers $[1,2,4,4]$.}
\label{tab:fundps}
\end{table}

The model is trained for $100$ epochs on the $20{,}000$ training trajectories with Adam and a global batch size of $8$, i.e., $250{,}000$ optimization updates and $2 \times 10^{6}$ trajectory presentations. The learning rate is $10^{-4}$, linearly ramped up from zero over the first $1000$ kimg ($50$ epochs), and no gradient clipping is applied. An exponential moving average of the network weights, with half-life $\min(500 \text{ kimg}, \, 0.05\times \text{images seen})$, provides the denoiser used at inference. After each epoch, the EMA denoising loss is evaluated on the first $64$ test trajectories, and the checkpoint with the lowest value is retained.

At inference, sampling begins from a Gaussian random field generated with the same covariance sampler used for training. The reverse dynamics use the second-order EDM/Heun integrator with $100$ steps, $\sigma_{\min}=0.002$, $\sigma_{\max}=80$, and $\rho=7$. Forecasting from an initial state $u_0$ combines two guidance terms. The observation functional is
\[
\mathcal J_{\rm obs}(U)
=
\frac{1}{N_x}\sum_{j=0}^{N_x-1}
\left[
\frac{0.5}{s_{\rm train}}
\bigl(U(0,x_j)-u_0(x_j)\bigr)
\right]^2,
\]
and the PDE functional is the mean Huber loss ($\delta=1$) of the KdV residual,
\[
\mathcal J_{\rm pde}(U)=\frac{1}{|\mathcal I|}\sum_{(\tau_i,x_j)\in\mathcal I} \ell_\delta\bigl(\mathcal R(U)(\tau_i,x_j)\bigr), \qquad \mathcal R(U)=\partial_\tau u+\partial_x^3u+2u\,\partial_xu,
\]evaluated in physical units with second-order central finite differences on the interior points of the grid.

Diffusion posterior sampling (DPS) differentiates each loss through the denoised trajectory estimate and applies the resulting guidance during reverse sampling. At noise level $\sigma$, the observation guidance is weighted by $\zeta_{\rm obs} \min\{1,\sigma\}$ and the PDE guidance by $\zeta_{\rm pde}\, \sigma \, \mathbbm{1}_{\{\sigma \le 1\}}$, with $\zeta_{\rm obs} = 1000$ and $\zeta_{\rm pde} = 1$ for both soliton datasets. The observation weight was calibrated on the $8$ test trajectories reserved for this purpose in the three-soliton dataset. The value $1000$ is used for both datasets. Evaluation uses the remaining $248$ test trajectories.

Forecasting uses the complete initial temporal row as the observation. The initial condition is imposed only through guidance, without a final hard projection: the median relative error of the generated initial row is $5.5\times 10^{-3}$ for two solitons and $4.9\times10^{-3}$ for three solitons.
\end{document}